\documentclass[11pt]{amsart}

\usepackage[T1]{fontenc}
\usepackage[utf8]{inputenc}
\usepackage[a4paper,margin=28mm]{geometry}
\usepackage{amsmath,amssymb,amsthm}
\usepackage{xcolor}
\usepackage{tikz}
\usepackage{tikz-cd}
\usepackage[hidelinks]{hyperref}
\usepackage{cleveref}

\newcommand{\Z}{\mathbb{Z}}
\newcommand{\C}{\mathbb{C}}
\newcommand{\Q}{\mathbb{Q}}

\newtheorem{theorem}{Theorem}[section]
\newtheorem{lemma}[theorem]{Lemma}
\newtheorem{proposition}[theorem]{Proposition}
\newtheorem{corollary}[theorem]{Corollary}
\newtheorem*{intromain}{Theorem~\ref{thm:br-skein}}
\newtheorem*{introbasechange}{Theorem}
\newtheorem*{introcor}{Corollary~\ref{cor:extension-of-representations}}

\definecolor{uncertain}{RGB}{163,88,0}

\allowdisplaybreaks[1]

\newcommand{\draftonecycle}{%
\begin{tikzpicture}[x=.016cm,y=-.016cm,line width=.65pt,
  line cap=round,line join=round,baseline=(current bounding box.center)]
  \draw (225,45)
    .. controls (205,44) and (189,40) .. (179,39)
    .. controls (151,24) and (111,10) .. (82,18)
    .. controls (49,24) and (30,51) .. (16,76)
    .. controls (10,88) and (12,113) .. (25,123)
    .. controls (49,145) and (87,143) .. (114,134)
    .. controls (151,123) and (179,90) .. (212,89);
  \draw (225,45)
    .. controls (217,51) and (207,77) .. (212,89)
    .. controls (224,94) and (242,67) .. (225,45);
  \draw (72,80)
    .. controls (71,85) and (75,93) .. (80,94)
    .. controls (101,99) and (121,89) .. (134,77)
    .. controls (136,75) and (138,73) .. (139,72);
  \draw (80,94)
    .. controls (78,91) and (79,82) .. (80,78)
    .. controls (99,59) and (112,51) .. (134,77);
  \draw (16,76)
    .. controls (33,59) and (59,54) .. (80,78);
  \draw[dash pattern=on 4pt off 3pt] (80,78)
    .. controls (72,102) and (50,111) .. (35,98)
    .. controls (22,90) and (17,85) .. (16,76);
  \draw (66,77)
    .. controls (64,57) and (88,44) .. (111,43)
    .. controls (137,40) and (157,62) .. (156,81)
    .. controls (154,103) and (128,109) .. (107,111)
    .. controls (84,110) and (66,96) .. (66,77);
  \node[inner sep=1pt] at (48,56) {$e$};
  \node[inner sep=1pt] at (126,36) {$\gamma$};
  \node[inner sep=1pt] at (242,36) {$f$};
\end{tikzpicture}%
}

\newcommand{\lcPants}[1]{%
\begin{tikzpicture}[scale=.61,baseline=(current bounding box.center),
 line cap=round,line join=round,line width=.55pt]
 \draw[black!45] (-1.5,1.6)..controls(-1.25,.72)and(-.4,.05)..(-.36,-.75);
 \draw[black!45] (1.5,1.6)..controls(1.25,.72)and(.4,.05)..(.36,-.75);
 \draw[black!45] (-.8,1.6)..controls(-.48,1.05)and(.48,1.05)..(.8,1.6);
 \draw[black!45] (-1.15,1.6) ellipse[x radius=.35,y radius=.23];
 \draw[black!45] (1.15,1.6) ellipse[x radius=.35,y radius=.23];
 \draw[black!45] (-.36,-.75) arc[start angle=180,end angle=360,x radius=.36,y radius=.14];
 \draw[black!45,dashed] (.36,-.75) arc[start angle=0,end angle=180,x radius=.36,y radius=.14];
 \draw[lc cable] (-1.15,1.6)--(0,.5)--(1.15,1.6);
 \draw[lc cable] (0,.5)--(0,-.75);
 \ifcase#1
 \or
  \draw[lc wire] (-1.34,1.44)..controls(-1.08,.74)and(-.17,.06)..(-.17,-.75);
 \or
  \draw[lc wire] (-.99,1.50)..controls(-.43,.83)and(.43,.83)..(.99,1.50);
 \or
  \draw[lc wire] (1.34,1.44)..controls(1.08,.74)and(.17,.06)..(.17,-.75);
 \fi
\end{tikzpicture}%
}
\newcommand{\lcPantsConfigurations}{%
 \lcPants{1}\qquad\lcPants{2}\qquad\lcPants{3}\qquad\lcPants{0}%
}
\newcommand{\lcCylinderOutline}{%
 \draw[black!45] (-.58,.08)--(-.58,2.72);
 \draw[black!45] (.58,.08)--(.58,2.72);
 \draw[black!45] (0,2.72) ellipse[x radius=.58,y radius=.19];
 \draw[black!45] (-.58,.08) arc[start angle=180,end angle=360,x radius=.58,y radius=.19];
 \draw[black!45,dashed] (.58,.08) arc[start angle=0,end angle=180,x radius=.58,y radius=.19];
}
\newcommand{\lcLocalBox}[4]{%
 \draw[fill=white] ({#1-#3/2},{#2-.15}) rectangle ({#1+#3/2},{#2+.15});
 \node[font=\scriptsize,inner sep=0pt] at (#1,#2) {$f_{#4}$};
}
\newcommand{\lcCylinder}[1]{%
\begin{tikzpicture}[scale=.77,baseline=(current bounding box.center),
 line width=.6pt,line cap=round,line join=round]
 \lcCylinderOutline
 \draw[lc cable] (-.12,.08)--(-.12,2.72);
 \draw[lc cable] (.12,.08)--(.12,2.72);
 \draw[lc wire,densely dotted] (0,.08)--(0,2.72);
 \ifcase#1
 \or \draw[lc wire] (.38,.08)--(.38,2.72);
 \or \draw[lc wire] (-.38,.08)--(-.38,2.72);
 \or
  \draw[lc wire] (.38,.08)--(.38,1.64)
    ..controls(.38,2.02)and(-.38,2.22)..(-.38,2.72);
  \foreach \d in {-.12,.12}{
   \draw[lc cable,preaction={draw=white,line width=2.5pt}] (\d,1.64)--(\d,2.72);
  }
 \or
  \draw[white,line width=2.5pt] (-.38,.08)--(-.38,1.64)
    ..controls(-.38,2.02)and(.38,2.22)..(.38,2.72);
  \draw[lc wire] (-.38,.08)--(-.38,1.64)
    ..controls(-.38,2.02)and(.38,2.22)..(.38,2.72);
 \fi
 \lcLocalBox{0}{1.16}{.48}{n}
\end{tikzpicture}%
}
\newcommand{\lcCylinderConfigurations}{%
 \lcCylinder{1}\qquad\lcCylinder{2}\qquad
 \lcCylinder{3}\qquad\lcCylinder{4}\qquad\lcCylinder{0}%
}
\newcommand{\lcFusedCylinder}[1]{%
\begin{tikzpicture}[scale=.77,baseline=(current bounding box.center),
 line width=.6pt,line cap=round,line join=round]
 \lcCylinderOutline
 \ifodd#1\def\lcside{-1}\else\def\lcside{1}\fi
 \foreach \d in {-.11,.11}{
  \draw[lc cable] ({.16*\lcside+\d},.08)--({.16*\lcside+\d},2.72);
 }
 \draw[lc wire,densely dotted] ({.16*\lcside},.08)--({.16*\lcside},2.72);
 \ifnum#1<3
  \draw[lc wire] ({-.36*\lcside},.08)--({-.36*\lcside},2.72);
 \else
  \draw[lc wire,preaction={draw=white,line width=2.5pt}]
    ({-.36*\lcside},.08)--({-.36*\lcside},1.45)
    ..controls({-.36*\lcside},1.7)and({.48*\lcside},1.83)
    ..({.48*\lcside},2.18)--({.48*\lcside},2.72);
  \ifnum#1=3
   \foreach \d in {-.11,.11}{
    \draw[lc cable,preaction={draw=white,line width=2.5pt}]
      ({.16*\lcside+\d},1.45)--({.16*\lcside+\d},2.2);
   }
  \fi
 \fi
 \lcLocalBox{.16*\lcside}{.56}{.48}{n}
 \lcLocalBox{.16*\lcside}{2.4}{.48}{n}
 \lcLocalBox{0}{1.32}{.93}{n+1}
\end{tikzpicture}%
}
\newcommand{\lcFusedConfigurations}{%
 \lcFusedCylinder{1}\qquad\lcFusedCylinder{2}\qquad
 \lcFusedCylinder{3}\qquad\lcFusedCylinder{4}%
}

\newcommand{\lcReducedCylinder}[1]{%
\begin{tikzpicture}[scale=.77,baseline=(current bounding box.center),
 line width=.6pt,line cap=round,line join=round]
 \lcCylinderOutline
 \ifnum#1=1\def\lcside{1}\else\def\lcside{-1}\fi
 \foreach \d in {-.11,.11}{
  \draw[lc cable] ({.16*\lcside+\d},1.47)--({.16*\lcside+\d},2.72);
  \draw[lc cable] ({-.16*\lcside+\d},.08)--({-.16*\lcside+\d},1.17);
 }
 \draw[lc wire,densely dotted] ({.16*\lcside},1.47)--({.16*\lcside},2.72);
 \draw[lc wire,densely dotted] ({-.16*\lcside},.08)--({-.16*\lcside},1.17);
 \draw[lc wire] ({-.36*\lcside},1.47)--({-.36*\lcside},2.72);
 \draw[lc wire] ({.36*\lcside},.08)--({.36*\lcside},1.17);
 \lcLocalBox{.16*\lcside}{2.4}{.48}{n}
 \lcLocalBox{-.16*\lcside}{.56}{.48}{n}
 \lcLocalBox{0}{1.32}{.93}{n+1}
 \node[above,font=\scriptsize,inner sep=1pt] at ({-.36*\lcside},3.02) {$1$};
 \node[above,font=\scriptsize,inner sep=1pt] at ({.16*\lcside},3.02) {$n$};
 \node[below,font=\scriptsize,inner sep=1pt] at ({-.16*\lcside},-.15) {$n$};
 \node[below,font=\scriptsize,inner sep=1pt] at ({.36*\lcside},-.15) {$1$};
\end{tikzpicture}%
}

\tikzset{
 lc wire/.style={draw=black,line width=.35pt,line cap=round},
 lc cable/.style={draw=black,line width=.95pt,line cap=round},
 lc over/.style={preaction={draw=white,line width=2.5pt}},
 lc projector/.style={draw=black,fill=white,line width=.55pt},
 lc figure/.style={every node/.style={font=\footnotesize,inner sep=1.5pt}}
}
\newcommand{\lcBox}[4]{%
 \draw[lc projector] ({#1-#3/2},{#2-.22}) rectangle ({#1+#3/2},{#2+.22});
 \node at (#1,#2) {$f_{#4}$};}
\newcommand{\lcBundle}[3]{%
 \foreach \lcD in {-.15,.15}{
  \draw[lc cable] ({#1+\lcD},#2)--({#1+\lcD},#3);}
 \draw[lc wire,densely dotted] (#1,#2)--(#1,#3);}
\newcommand{\lcFusionLeft}{%
 \lcBundle{-.45}{-.2}{3.3}
 \draw[lc wire] (.75,-.2)--(.75,3.3);
 \lcBox{-.45}{1.55}{1.05}{n}
 \node[above] at (-.45,3.3) {$n$};
 \node[above] at (.75,3.3) {$1$};}
\newcommand{\lcFusionUpper}{%
 \lcBundle{-.45}{-.2}{3.3}
 \draw[lc wire] (.75,-.2)--(.75,3.3);
 \lcBox{0}{1.55}{2}{n+1}
 \node[above] at (-.45,3.3) {$n$};
 \node[above] at (.75,3.3) {$1$};}
\newcommand{\lcFusionLower}{%
 \lcBundle{-.6}{-.2}{3.3}
 \draw[lc wire] (.1,-.2)--(.1,.95)
  ..controls(.1,1.4)and(.9,1.4)..(.9,.95)--(.9,-.2);
 \draw[lc wire] (.1,3.3)--(.1,2.15)
  ..controls(.1,1.7)and(.9,1.7)..(.9,2.15)--(.9,3.3);
 \lcBox{-.3}{.4}{1.35}{n}
 \lcBox{-.3}{2.7}{1.35}{n}
 \lcBox{-.6}{1.55}{1}{n-1}
 \node[above] at (.9,3.3) {$1$};
 \node[below] at (.9,-.2) {$1$};}
\newcommand{\lcFusionRule}{%
 \begin{tikzpicture}[lc figure,scale=.76,baseline=(current bounding box.center)]
 \lcFusionLeft
 \node at (2,1.55) {$=$};
 \begin{scope}[xshift=3.8cm]\lcFusionUpper\end{scope}
 \node at (6.4,1.55) {$-\displaystyle\frac{\{n\}}{\{n+1\}}$};
 \begin{scope}[xshift=9.2cm]\lcFusionLower\end{scope}
 \end{tikzpicture}}
\newcommand{\lcVertexCore}[4]{%
 \foreach \lcD in {-.12,.12}{
  \draw[lc cable] ({-.4+\lcD},2.78)
   ..controls({-.4+\lcD},{1.75+.4*(#4)})and({-1.75+\lcD},{1.75+.4*(#4)})
   ..({-1.75+\lcD},{#4+.22});
  \draw[lc cable] ({.4-\lcD},2.78)
   ..controls({.4-\lcD},{1.75+.4*(#4)})and({1.75-\lcD},{1.75+.4*(#4)})
   ..({1.75-\lcD},{#4+.22});
  \draw[lc cable] ({-.95+\lcD},{#4+.22})
   ..controls({-.95+\lcD},{1.4+.5*(#4)-\lcD})and({.95-\lcD},{1.4+.5*(#4)-\lcD})
   ..({.95-\lcD},{#4+.22});}
 \draw[lc wire,densely dotted] (-.4,2.78)
  ..controls(-.4,{1.75+.4*(#4)})and(-1.75,{1.75+.4*(#4)})..(-1.75,{#4+.22});
 \draw[lc wire,densely dotted] (.4,2.78)
  ..controls(.4,{1.75+.4*(#4)})and(1.75,{1.75+.4*(#4)})..(1.75,{#4+.22});
 \draw[lc wire,densely dotted] (-.95,{#4+.22})
  ..controls(-.95,{1.4+.5*(#4)})and(.95,{1.4+.5*(#4)})..(.95,{#4+.22});
 \lcBox{0}{3}{1.6}{#1}
 \lcBox{-1.35}{#4}{1.6}{#2}
 \lcBox{1.35}{#4}{1.6}{#3}}
\newcommand{\lcVertexPlusLeft}{%
 \lcVertexCore{c}{a}{b}{0}
 \lcBundle{-1.7}{-1.58}{-.22}
 \lcBundle{1.7}{-1.58}{-.22}
 \draw[lc wire] (-.9,-1.58)..controls(-.9,-.85)and(.9,-.85)..(.9,-1.58);
 \node at (0,-.83) {$1$};
 \node[left] at (-2,-.9) {$a$};
 \node[right] at (2,-.9) {$b$};
 \lcBox{-1.35}{-1.8}{1.6}{a+1}
 \lcBox{1.35}{-1.8}{1.6}{b+1}
 \lcBundle{0}{3.22}{3.85}
 \lcBundle{-1.35}{-2.6}{-2.02}
 \lcBundle{1.35}{-2.6}{-2.02}}
\newcommand{\lcVertexPlusRight}{%
 \lcVertexCore{c}{a+1}{b+1}{-1.8}
 \lcBundle{0}{3.22}{3.85}
 \lcBundle{-1.35}{-2.6}{-2.02}
 \lcBundle{1.35}{-2.6}{-2.02}}
\newcommand{\lcVertexPlusRule}{%
 \begin{tikzpicture}[lc figure,scale=.67,baseline=(current bounding box.center)]
 \begin{scope}[yscale=-1]\lcVertexPlusLeft\end{scope}
 \node at (3.25,-.6) {$=$};
 \begin{scope}[xshift=6.5cm,yscale=-1]\lcVertexPlusRight\end{scope}
 \end{tikzpicture}}
\newcommand{\lcPassageCable}[1]{%
 \foreach \lcD in {-.15,.15}{
  \draw[lc cable,#1] ({-.4+\lcD},-.45)--({-.4+\lcD},.75)
   ..controls({-.4+\lcD},1.55)and({.4+\lcD},1.55)
   ..({.4+\lcD},2.35)--({.4+\lcD},3.3);}
 \draw[lc wire,#1,densely dotted] (-.4,-.45)--(-.4,.75)
  ..controls(-.4,1.55)and(.4,1.55)..(.4,2.35)--(.4,3.3);}
\newcommand{\lcPassageSingle}[1]{%
 \draw[lc wire,#1] (.85,-.45)--(.85,.75)
  ..controls(.85,1.55)and(-.85,1.55)..(-.85,2.35)--(-.85,3.3);}
\newcommand{\lcPassageCrossed}[1]{%
 \ifnum#1=0
  \lcPassageSingle{}\lcPassageCable{lc over}
 \else
  \lcPassageCable{}\lcPassageSingle{lc over}
 \fi
 \lcBox{.15}{0}{2.1}{n+1}
 \lcBox{.4}{2.75}{1.15}{n}
 \node[above] at (.4,3.3) {$n$};
 \node[above] at (-.85,3.3) {$1$};}
\newcommand{\lcPassageStraight}{%
 \draw[lc wire] (-.85,-.45)--(-.85,3.3);
 \lcBundle{.4}{-.45}{3.3}
 \lcBox{-.1}{0}{2.1}{n+1}
 \lcBox{.4}{2.75}{1.15}{n}
 \node[above] at (.4,3.3) {$n$};
 \node[above] at (-.85,3.3) {$1$};}
\newcommand{\lcPassageRule}{%
 \begin{tikzpicture}[lc figure,scale=.74,baseline=(current bounding box.center)]
 \lcPassageCrossed{0}\node at (2.6,1.45) {$=A^n$};
 \begin{scope}[xshift=5.2cm]\lcPassageStraight\end{scope}
 \end{tikzpicture}}

\newcommand{\lcAbsorptionLeft}{%
 \lcBundle{-.4}{-.25}{3.45}
 \draw[lc wire] (.7,-.25)--(.7,3.45);
 \lcBox{0}{.3}{1.9}{n+1}\lcBox{-.4}{1.6}{1}{n}\lcBox{0}{2.9}{1.9}{n+1}
 \node[above] at (-.4,3.45) {$n$};\node[above] at (.7,3.45) {$1$};}
\newcommand{\lcAbsorptionRight}{%
 \lcBundle{.4}{-.25}{3.45}
 \draw[lc wire] (-.7,-.25)--(-.7,3.45);
 \lcBox{0}{.3}{1.9}{n+1}\lcBox{.4}{1.6}{1}{n}\lcBox{0}{2.9}{1.9}{n+1}
 \node[above] at (.4,3.45) {$n$};\node[above] at (-.7,3.45) {$1$};}
\newcommand{\lcAbsorptionResult}{%
 \lcBundle{0}{-.25}{3.45}\lcBox{0}{1.6}{1.55}{n+1}
 \node[above] at (0,3.45) {$n+1$};}
\newcommand{\lcAbsorptionRule}{%
 \begin{tikzpicture}[lc figure,scale=.73,baseline=(current bounding box.center)]
 \lcAbsorptionLeft\node at (2.05,1.6) {$=$};
 \begin{scope}[xshift=4.1cm]\lcAbsorptionRight\end{scope}
 \node at (6.15,1.6) {$=$};
 \begin{scope}[xshift=8.2cm]\lcAbsorptionResult\end{scope}
 \end{tikzpicture}}

\begin{document}
\raggedbottom
\title[The Brauer class of the skein algebra]{The Brauer class of the Kauffman bracket skein algebra and the $K_2$ of the character variety}
\author[Ronghan Yuan]{Ronghan Yuan}
\date{}
\begin{abstract}
  Let $\Sigma$ be a closed oriented surface of genus at least two and let
$F$ be the function field of its complex $\mathrm{SL}_2$-character variety.
The generic character induces an intrinsic
class $\eta_\Sigma\in K_2(F)$. The logarithmic differential of $\eta_\Sigma/2$
is the Goldman's symplectic form for the trace pairing.
For each odd integer $p>1$ and each
primitive $2p$-th root of unity $\xi$, we show that the generic Brauer
class of the Kauffman bracket skein algebra has order $p$ and corresponds
to $\eta_\Sigma/2$ modulo $p$ under the norm residue isomorphism
normalized by $\xi^4$.
The proof uses the embedding of the skein algebra into the localised quantum torus of Detcherry and Santharoubane,
a variation formula for the surface class under the twist flow, and
calculations of tame symbols over a rational function field.
\end{abstract}
\maketitle
% Introduction transcribed from introduction.pdf, manuscript p. 1.
\section*{Introduction}
Let $\Sigma$ be a closed oriented surface of genus $g\geq 2$, and fix
a primitive $2p$-th root of unity $\xi$, with $p>1$ odd. We can
consider the Kauffman bracket skein algebra of $\Sigma$ at $\xi$,
denoted by $S_\xi(\Sigma)$. This is a noncommutative algebra, but
it was proved by Frohman, Kania-Bartoszy\'nska and
L\^e~\cite[Theorem~5.1]{FKBL19} that it is finitely generated as a
module over its center. Furthermore, the center is identified with
the skein algebra at $-1$, $S_{-1}(\Sigma)$, via the Chebyshev
homomorphism
\[
 \operatorname{Ch}_p\colon S_{-1}(\Sigma)\longrightarrow S_\xi(\Sigma)
\]
by the work of Bonahon and Wong~\cite[Theorems~10 and~12]{intro-BW}
and Frohman, Kania-Bartoszy\'nska and
L\^e~\cite[Theorems~3.8 and~4.1]{FKBL19}.
It is also well known (see, for example,~\cite{PS00}
and~\cite[\S3.2]{FKBL19}) that $S_{-1}(\Sigma)$ is isomorphic to
the coordinate ring of the $\mathrm{SL}_2(\C)$-character variety
$X(\Sigma)$ of $\Sigma$, defined by the GIT quotient
\[
 X(\Sigma)=\operatorname{Hom}\bigl(\pi_1(\Sigma,x_0),\mathrm{SL}_2(\C)\bigr)
 \mathbin{/\mkern-5mu/}\mathrm{SL}_2(\C).
\]

Thus $S_\xi(\Sigma)$ can be regarded as a sheaf of algebras over
$X(\Sigma)$. It was shown in~\cite[Theorems~2.6 and~5.1]{FKBL19}
and~\cite[Theorem~6.1]{br-FKL} that over a nonempty Zariski open
set in $X(\Sigma)$, all the fibers of $S_\xi(\Sigma)$ at complex
points are isomorphic to the matrix algebra $M_{p^{3g-3}}(\C)$.
Ganev, Jordan and Safronov~\cite[Theorem~1.2]{intro-GJS} then showed
that this property holds over the locus of all irreducible
representations for roots of unity of odd order
(see~\cite[Corollary~2.25]{br-KK} for the convention used here).
Karuo and Korinman~\cite[Theorem~1.2]{br-KK} further extended this
result to the locus of all noncentral characters. Geometrically,
this says that the skein algebra $S_\xi(\Sigma)$ is an algebraic family
of matrix algebras over the character variety, with the only exceptions
% Manuscript p. 2.
at the central characters. Such algebraic families of matrix
algebras (or, more generally, central simple algebras) over the
spectrum of the center are called Azumaya algebras when they are
\'etale locally matrix algebras~\cite[\S59.62]{Stacks}.

There is a particularly simple way to construct Azumaya algebras over
a variety $X$. Fix an algebraic vector bundle $\mathcal V$ of positive
rank over $X$. Then the sheaf
$\operatorname{End}_{\mathcal O_X}(\mathcal V)$ is always an Azumaya
algebra. Azumaya algebras of this kind are considered to be trivial.
There is an invariant, called the Brauer class, which gives the
obstruction to an Azumaya algebra being Morita equivalent to an
algebra of the form $\operatorname{End}_{\mathcal O_X}(\mathcal V)$.

Since the skein algebra $S_\xi(\Sigma)$ is an Azumaya algebra over
an open subset of $X(\Sigma)$, a natural question is whether it is
trivial. In terms of the Brauer class, this amounts to asking whether
its Brauer class is zero. If it is nonzero, can we give an explicit
expression for this Brauer class?

In this paper, we will show that the class is nonzero and give an
expression for the Brauer class of the skein algebra $S_\xi(\Sigma)$.

% Manuscript p. 3.
Before stating the main result, we start by specifying where these
classes live. Denote by $F=\C(X(\Sigma))$ the field of rational
functions on the character variety. Then, by pulling back along
$\operatorname{Spec} F\to X(\Sigma)$, we obtain
\[
 S_\xi(\Sigma)\otimes_{\C[X(\Sigma)]}F,
\]
a central simple algebra over $F$. We can consider its Brauer class
in the Brauer group $\operatorname{Br}(F)$ of $F$. We denote this class by
$[S'_\xi(\Sigma)]$, as in Section~\ref{sec:brauer-skein}, using the same notation for the restriction defined
below and its generic fiber. In Proposition~\ref{prop:br-period}, we will
prove that this element is $p$-torsion, i.e.,
\[
 p[S'_\xi(\Sigma)]=0\quad\text{in }\operatorname{Br}(F).
\]

Denote by $\operatorname{Br}(F)[p]$ the subgroup of $p$-torsion
elements. Fix a primitive $p$-th root of unity $\omega=\xi^4$.
Then the Merkurjev--Suslin theorem~\cite{br-MS} gives us an
isomorphism
\[
 \operatorname{Br}(F)[p]\simeq K_2(F)/p.
\]
Here $K_2(F)$ is the Milnor $K_2$-group of $F$, and it admits an
explicit presentation in terms of Steinberg symbols
(see~\cite[III, Theorem~6.1]{Weibel} and Section~\ref{dec-group-homology}).
\[
 K_2(F)=
 \frac{F^\times\otimes_{\Z}F^\times}
 {\langle x\otimes(1-x)\mid x\in F\setminus\{0,1\}\rangle},
 \qquad
 \{x,y\}=\text{the class of }x\otimes y.
\]
The Merkurjev--Suslin isomorphism depends on the choice of the primitive $p$-th
root of unity $\omega$~\cite[Proposition~4.7.1]{br-GS}.
Under this isomorphism, can we find an intrinsic class in $K_2(F)$
that gives the Brauer class $[S'_\xi(\Sigma)]$ after reduction
modulo $p$? In Section~\ref{sec:brauer-skein}, we will construct
a class $\eta_\Sigma$ in $K_2(F)$ such that the following result
holds. The construction of a $K_2$-class from the fundamental class
of the surface already appears in the work of Fock and
Goncharov~\cite[p.~197, discussion preceding Definition~15.1]{intro-FG}.

% Manuscript p. 4. The statement below repeats the theorem from Section 4.
\begin{intromain}
For every odd $p > 1$ and every primitive $2p$-th root of unity $\xi$,
under the identification
\[
 \operatorname{Br}(F)[p]\simeq K_2(F)/pK_2(F)
\]
induced by the primitive $p$-th root of unity $\omega=\xi^4$,
the Brauer class of the skein algebra is given by
\[
 [S'_\xi(\Sigma)]=\frac12\eta_\Sigma.
\]
Here multiplication by $2$ is invertible on $K_2(F)/pK_2(F)$
since $p$ is odd.
\end{intromain}

This class in $K_2(F)$ is also related to Goldman's symplectic form.
For the $\mathrm{SL}_2(\C)$-character variety, Goldman~\cite{intro-Goldman84}
constructed a holomorphic symplectic form on the smooth locus.
Its algebraic expression at the generic point can be regarded as an
element of the space of K\"ahler differentials
$\Omega^2_{\C(X(\Sigma))/\C}$. We use
$\omega_{\mathrm{SL}_2,\operatorname{Tr}}$ to denote this form.
For further details on the construction, we refer to
Section~\ref{dec-subsec-dlog-unit} of this paper.

There is also a $\mathrm d\log$ map from $K_2(F)$ to $\Omega^2_{F/\C}$,
defined by its action on the Steinberg symbols,
\[
 \mathrm d\log\{x,y\}=\frac{\mathrm dx}{x}\wedge\frac{\mathrm dy}{y}.
\]
The relation between the class $\eta_\Sigma$ and
$\omega_{\mathrm{SL}_2,\operatorname{Tr}}$ is
\[
 \frac12\,\mathrm d\log\eta_\Sigma=\omega_{\mathrm{SL}_2,\operatorname{Tr}}.
\]
This comparison is based on the calculation in the paper of
Pappas~\cite[Proposition~2.3.1, (2.4.1) and Remark~2.4.2]{dec-Pappas}.
In our paper, we verify this identification after pulling back to a
finite cover, i.e., after passing to a finite field extension $K$ of
% Manuscript p. 5.
$F$ in the algebraic formulation
(see Proposition~\ref{prop:br-descent} and
Section~\ref{dec-subsec-dlog-unit}).

This implies that there is a class
$\frac12\eta_\Sigma\in K_2(F)\otimes_{\Z}\Z[1/2]$
that governs both the Goldman symplectic form and the Brauer classes
of the skein algebras $S_\xi(\Sigma)$ via the $\mathrm d\log$ map
and reduction modulo $p$, respectively.

Why can we give an explicit expression for the Brauer class? In fact,
by reformulating the embedding of the skein algebra into the
localized quantum torus of Detcherry and Santharoubane~\cite{DS22},
we obtain an explicit description of the pullback of the skein
algebra along a certain chart. This allows us to compute the
Brauer class by naturality.

Fix a pants decomposition $\mathcal P$ whose dual trivalent graph
$\Gamma$ is planar. In their work~\cite[Theorem~1.1]{DS22},
Detcherry and Santharoubane constructed an embedding of the skein
algebra over $\Z[A^{\pm1}]$ into a localized quantum torus.
With the notation of Section~\ref{sec:embedding}, the image lies in
$\mathcal A^0(\Gamma)$ by Lemma~\ref{lem:parity-image}.
Denote this injection by
\[
 \sigma_A\colon S_A(\Sigma)\longrightarrow\mathcal A^0(\Gamma).
\]
By specializing at $A=\xi$, $\xi\in\C$, we obtain the map
\[
 \sigma_\xi\colon S_\xi(\Sigma)\longrightarrow\mathcal A^0_\xi(\Gamma).
\]

Let $U_{\mathcal P}$ be the open set in $X(\Sigma)$ where the
holonomy of each pants curve has distinct eigenvalues and the
restriction to
% Manuscript p. 6.
each pair of pants is irreducible. Set $Z'=\C[U_{\mathcal P}]$
and let
\[
 S'_\xi(\Sigma)=S_\xi(\Sigma)\otimes_{\C[X(\Sigma)]}Z'
\]
be the restriction of the skein algebra to this open set.
We will also define a further localization of the quantum torus in
Section~\ref{sec:embedding}, denoted by
$\mathcal A^{0\prime}_\xi(\Gamma)$, with center $C'$.
Then the homomorphism $\sigma_\xi$ maps $Z'$ into $C'$
(see Lemma~\ref{lem:center-image} and Theorem~\ref{thm:chebyshev-frobenius}),
and we have the following result, which is a combination of
Theorems~\ref{thm:chebyshev-frobenius} and~\ref{thm:central-base-change2}
and Lemma~\ref{lem:br-cover}.

\begin{introbasechange}
The homomorphism $\sigma_\xi$ intertwines the Chebyshev and Frobenius
homomorphisms,
\[
 \sigma_\xi\circ\operatorname{Ch}_p
 =\operatorname{Fr}_p\circ\sigma_{-1}.
\]
Under the identifications of the centers, the map
\[
 \operatorname{Spec}\sigma_{-1}\colon\operatorname{Spec} C'
 \longrightarrow U_{\mathcal P}
\]
is a finite \'etale cover whose degree is a power of $2$.
Moreover, the homomorphism $\sigma_\xi$ induces an isomorphism
of $C'$-algebras
\[
 S'_\xi(\Sigma)\otimes_{Z',\,\sigma_\xi|_{Z'}} C'
 \xrightarrow{\ \sim\ }\mathcal A^{0\prime}_\xi(\Gamma).
\]
That is,
\[
 (\operatorname{Spec}\sigma_{-1})^*S'_\xi(\Sigma)
 \simeq\mathcal A^{0\prime}_\xi(\Gamma)
\]
if we regard the two algebras as sheaves over $\operatorname{Spec}Z'$
and $\operatorname{Spec}C'$, respectively.
\end{introbasechange}

This identification of $\mathcal A^{0\prime}_\xi(\Gamma)$ as the
tensor product of $S'_\xi(\Sigma)$ and $C'$ over the center $Z'$
allows us to extend the theorem of Detcherry and
Santharoubane~\cite[Theorem~1.3 and Figure~4]{DS22} to all pants
decompositions $\mathcal P$ with planar dual graph $\Gamma$, removing
the technical constraint that $\mathcal P$ be of sausage type.

% Manuscript p. 7. The statement below repeats the corollary from Section 3.
\begin{introcor}
Let
$\rho:S_\xi(\Sigma)\to\operatorname{End}_{\C}(V)$
be an irreducible finite-dimensional representation whose classical
shadow belongs to $U_{\mathcal P}$. Then there exists a representation
\[
\widetilde\rho:\mathcal A^0_\xi(\Gamma)
\longrightarrow\operatorname{End}_{\C}(V)
\]
such that $\widetilde\rho\circ\sigma_\xi=\rho$.
Moreover, $\widetilde\rho$ is irreducible.
\end{introcor}

The formula
\[
 \mathcal A^{0\prime}_\xi(\Gamma)
 \simeq(\operatorname{Spec}\sigma_{-1})^*S'_\xi(\Sigma)
\]
allows us to compute the Brauer class of the skein algebra
$S_\xi(\Sigma)$, because the generic fiber of
$\mathcal A^{0\prime}_\xi(\Gamma)$ is a tensor product of cyclic
algebras. Since the Brauer classes of cyclic algebras are mapped
to Steinberg symbols under the Merkurjev--Suslin isomorphism,
we obtain an explicit expression for the Brauer class of
$\mathcal A^{0\prime}_\xi(\Gamma)$.

Denote by $K=\operatorname{Frac} C'$ the field of fractions of $C'$.
Then the Brauer class
\[
 [\mathcal A^{0\prime}_\xi(\Gamma)]
 =(\operatorname{Spec}\sigma_{-1})^*[S'_\xi(\Sigma)]
 \quad\text{in }\operatorname{Br}(K)
\]
is $p$-torsion and is given by the reduction of the sum of symbols
\[
 \sum_{i=1}^{n}\{Q_i^2,E_i^2\}\in K_2(K),\qquad n=3g-3,
\]
under the isomorphism between $\operatorname{Br}(K)[p]$ and
$K_2(K)/p$ with the choice of $\xi^4$ as the primitive $p$-th root
of unity (Proposition~\ref{prop:br-period}).

Using the fact that $K/F$ is a finite extension whose degree is
a power of $2$, we can show that
$\operatorname{Br}(F)[p]\hookrightarrow\operatorname{Br}(K)[p]$
(Lemma~\ref{lem:br-cover}). Thus, in order to verify that
$\frac12\eta_\Sigma$ gives the Brauer class $[S'_\xi(\Sigma)]$, we
only need to verify that the image of $\frac12\eta_\Sigma$ equals
the image of $\sum_{i=1}^n\{Q_i^2,E_i^2\}$ in $K_2(K)/p$ for every
odd $p$. We will justify this in
Sections~\ref{sec:brauer-skein}--\ref{dec-sec-annihilation}.

The image of $\frac12\eta_\Sigma$ in $K_2(K)\otimes_{\Z}\Z[1/2]$
is the image of the class $\eta_{\mathrm{taut}}$ associated to
the tautological representation
$\rho_{\mathrm{taut}}\colon\pi_1(\Sigma,x_0)\to\mathrm{SL}_2(K)$
(Proposition~\ref{prop:br-descent}).

% Manuscript p. 8.
We will prove in Corollary~\ref{dec-taut-twice} that, after passing
to $L=\C(Q_1,\ldots,Q_n,E_1,\ldots,E_n)$,
\[
 2\eta_{\mathrm{taut}}
 =\sum_{i=1}^{n}2\{Q_i^2,E_i^2\}\quad\text{in }K_2(L).
\]

The strategy for proving this is to use the twist flow construction
of Section~\ref{dec-twist} (Proposition~\ref{dec-twist-trace}) to obtain another representation
$\rho_{\mathrm{unit}}$ and its associated class
$\eta_{\mathrm{unit}}$. By establishing a result on how the class
changes under the twist flow (Lemma~\ref{dec-twist-variation}),
we obtain, in Corollary~\ref{dec-cor-twist-difference},
\[
 \eta_{\mathrm{taut}}-\eta_{\mathrm{unit}}
 =\sum_{i=1}^{n}\{Q_i^2,E_i^2\}.
\]
Then we will prove that $2\eta_{\mathrm{unit}}=0$, which is the
goal of Section~\ref{dec-sec-annihilation}
(Theorem~\ref{dec-unit-two-torsion}). The class $\eta_{\mathrm{unit}}$
is associated to the representation $\rho_{\mathrm{unit}}$.
This is a representation with all its traces contained in the ring
\[
 \Z[Q_1^{\pm1},\ldots,Q_n^{\pm1}]
 \bigl[(Q_i^4-1)^{-1}\mid i=1,\ldots,n\bigr]
\]
and is conjugate to a representation into
$\mathrm{SL}_2(\Q(Q_1,\ldots,Q_n))$ (see~\eqref{dec-integral-traces}
and the end of Section~\ref{dec-twist}).
Thus it gives a class in $K_2(\Q(Q_1,\ldots,Q_n))$.

In Section~\ref{dec-sec-annihilation}, by combining the integrality
of the traces with computations of the residues at the poles of
$Q_i^{-1}$, $(Q_i\pm1)^{-1}$ and $(Q_i^2+1)^{-1}$, we will conclude
that the class actually comes from
$K_2(\Z)\subset K_2(\Q(Q_1,\ldots,Q_n))$ up to $2$-torsion
(Lemma~\ref{dec-residues} and Propositions~\ref{dec-rational}
and~\ref{dec-integral}). We can then conclude that
$2\eta_{\mathrm{unit}}=0$ from the fact that
$K_2(\Z)\simeq\Z/2\Z$~\cite[III, Example~5.2.2]{Weibel}.
% End of introduction.pdf.

\par\smallskip\noindent\textbf{Related work.}\enspace
While finishing this paper, the author became aware of the
work of Jun Peng~\cite{Peng26}. The results of the present
paper were obtained independently of his work.

There are several similarities between the results of the
two papers. In fact, in~\cite[Theorem~C(ii)]{Peng26}, Peng
computes the order of the Brauer class and the Schur index
of quantized character varieties for simply connected
semisimple complex algebraic groups, under certain conditions
on the order of the root of unity. In particular, when
$G=\mathrm{SL}_2$, we obtain the same result concerning
the order of the Brauer class in
Proposition~\ref{prop:br-period}, taking into account the
different conventions for the quantum parameter.

Moreover, in~\cite[Lemma~3.4]{Peng26}, Peng also constructs
a class in the integral Betti cohomology of a certain open
subset, which is independent of the order of the root of
unity. After reduction modulo the order of the root of unity,
this class gives a certain multiple of the corresponding
Brauer class. It is also related to the symplectic form
on this open subset. This is quite similar to what we
obtain in this paper for the class
$\frac12\eta_\Sigma\in K_2(F)\otimes_{\Z}\Z[1/2]$.

However, the methods used in the two papers are quite
different. In the work of Peng, the computation is based
on quantum Hamiltonian reduction, Morita equivalence and
cohomological arguments. In our case, we start with the
embedding of the skein algebra into a localized quantum
torus constructed by Detcherry and Santharoubane~\cite{DS22}.
We then use the twist flow and explicit computations in
the group homology of $\mathrm{SL}_2$, together with
computations of tame symbols in $K_2$.

\par\smallskip\noindent\textbf{Acknowledgments.}\enspace This paper forms part of the PhD thesis of the author.
The author thanks his advisors, J. Marché and G. Masbaum, for their guidance throughout this project, their help in writing this paper, and many fruitful discussions.
\par\smallskip\noindent\textbf{AI disclosure.}\enspace The author began this project in 2025 while working on his master's thesis.
Using the embedding of Detcherry and Santharoubane~\cite{DS22}, the author
could identify the pullback of the localized skein algebra with the localized quantum torus, which is the Theorem~\ref{thm:central-base-change2} here. This enable the author to compute the
Brauer classes by functoriality, but the author did not find a single
$K_2$-class whose reductions modulo $p$ would give all of them.

In August 2026, ChatGPT suggested using Fock and Goncharov's
$K_2$-invariant~\cite[Definition~15.1]{intro-FG}. It then carried out
explicit computations for $S_{1,1}$, $S_{0,4}$, and $S_2$.

The strategie used in Sections~\ref{dec-group-homology}
and~\ref{dec-sec-annihilation} to compute $\eta_{\mathrm{taut}}$ by
comparing $\eta_{\mathrm{taut}}$ and $\eta_{\mathrm{unit}}$, and proving that
$2\eta_{\mathrm{unit}}=0$ is original and due to author. ChatGPT suggested using the Moore cocycle to
evaluate the chains explicitly. It performed many of the computations in
the bar complex in Section~\ref{dec-group-homology} and generated the
calculation of the residue $\partial_{Q_i}\eta_{\mathrm{unit}}$ in
Lemma~\ref{dec-residues}. The author also used AI to develop the proofs
of Lemmas~\ref{lem:parity-image} and~\ref{lem:dehn-twist-extension}. AI tools also assisted in the identification of references.

The author has verified all derivations and assumes full responsibility for the article.
%\clearpage
\section{The definition of the embedding}
\label{sec:embedding}

% Manuscript page 1
We start with the definition of the embedding of the skein algebra into a localized quantum torus defined in the work of Detcherry--Santharoubane~\cite{DS22}.
Fix a closed connected oriented surface \(\Sigma\) of genus \(g\geq2\)
and a pants decomposition \(\mathcal P\) with planar dual graph \(\Gamma\).
Choose a planar ribbon neighbourhood \(R\) of \(\Gamma\) and identify
\(\Sigma\) with the boundary of \(H=R\times[0,1]\) so that the pants
curves are the meridians of the edges. Write \(\mathcal E\) for the set
of edges and \(v(\Gamma)\) for the set of vertices. Here
\(\mathcal U=\varnothing\), \(\mathcal E'=\mathcal E\) under the notations in ~\cite{DS22}. 
We set \(n=|\mathcal E|=3g-3\). 

Detcherry and Santharoubane~\cite[Theorem~1.1]{DS22} construct an injective homomorphism of $\Z[A^{\pm1}]$-algebras:
\[
\sigma_A:S_A(\Sigma)\hookrightarrow\mathcal A(\Gamma).
\]
Here $\mathcal A(\Gamma)$ is obtained by localizing the algebra
\[
\begin{gathered}
\Z[A^{\pm1}]
 [Q_1^{\pm1},\ldots,Q_n^{\pm1},E_1^{\pm1},\ldots,E_n^{\pm1}],
n=\#\mathcal E
\end{gathered}
\]
by adding inverses of $A^mQ_j^2-A^{-m}Q_j^{-2}$.
The generators satisfy the commutation relations
\[
E_iE_j=E_jE_i,\qquad
Q_iQ_j=Q_jQ_i,\qquad
Q_iE_j=A^{\delta_{ij}}E_jQ_i
\qquad (1\leq i,j\leq n),
\]
where $\delta_{ij}$ is the Kronecker delta. The parameter $A$ is central.

The map $\sigma_A$ is defined by the action of the skein algebra on the skein module of the handlebody and the calculus via the fusion rules.

In fact, the image of this embedding is contained in a smaller subalgebra. Before specifying this subalgebra, we introduce several notations.
Denote
\[
\Lambda=\left\{\vec k\in\Z^{\mathcal E}\ \middle|\
\begin{array}{l}
\text{for every }v\in v(\Gamma)\text{ and }e_1,e_2,e_3\\
\text{three edges incident to }v,\text{ we have}\\
k_{e_1}+k_{e_2}+k_{e_3}\equiv0\pmod2
\end{array}\right\}
\]
and $L_Q$ the lattice dual to it:
\[
L_Q=\{\vec\ell\in\Z^{\mathcal E'}\mid
\vec\ell\cdot\vec k\in2\Z,\ \forall\vec k\in\Lambda\}.
\]

% Manuscript page 2
In particular, $2\Z^{\mathcal E}\subseteq\Lambda$ and $2\Z^{\mathcal E}\subset L_Q$.
Define
\[
\mathcal A^0(\Gamma):=\bigoplus_{\vec k\in\Lambda}E^{\vec k}R_A,
\]
where
\[
R_A=\Z[A^{\pm1}][q^{L_Q}]
 [(A^jQ_e^2-A^{-j}Q_e^{-2})^{-1}],
\]
with $A$ denoting this formal variable, $e\in\mathcal E$, $j\in\Z$, and
\[
q^\ell=\prod_{e\in\mathcal E}Q_e^{\ell_e}.
\]

\begin{lemma}\label{lem:parity-image}
The image of $\sigma_A:S_A(\Sigma)\longrightarrow\mathcal A(\Gamma)$ lies in $\mathcal A^0(\Gamma)$.
\end{lemma}
\begin{proof}
The skein module $S_A(H)$ of $H=R\times[0,1]$ has a basis given by colored trivalent graphs
$\varphi_c$ over $\Q(A)$. We can define an action
$J$ on $S_A(H)$ by sending $A$ to $-A$ and leaving invariant every skein
element $\delta$ whose projection to $\Gamma$ has no crossings.

By the definition of the Jones--Wenzl projector, it can always be written
as a combination of diagrams without crossings, with coefficients in
$\Q(A^2)$. Thus these colored trivalent graphs are invariant under the
action of $J$.

If $\mu$ is a multicurve in $H$ whose projection to $R$ has $N$
crossings, then, by writing $\mu$ as a linear combination of $2^N$
diagrams obtained by resolving each crossing using the skein relation,
we find that
\[
J(\mu)=(-1)^N\mu.
\]
Now we consider the action of $J$ on $T^\gamma\varphi_c$, where $\gamma$
is a multicurve on $\Sigma$ acting as a curve operator. Since we can
always write
\[
\varphi_c=\sum_\delta a_\delta\delta,
\qquad a_\delta\in\Q(A^2),
\]
where $\delta$ has no crossings, we have
\[
J(T^\gamma\varphi_c)=\sum_\delta a_\delta J(T^\gamma\delta).
\]
Denote by $N$ the number of crossings of $T^\gamma\delta$, as seen in
its projection to $\Gamma$. This is the sum of the self-crossings of
$\gamma$ and the crossings between $\gamma$ and $\delta$, since $\delta$
has no crossings.

The multicurve $\delta$ lies on $R$, a thickened planar graph.
Thus every component of $\delta$ is a separating curve in $R$,
and the number of crossings between $\delta$ and $\gamma$ is even.
Denote by $n_\gamma$ the self-intersection number of $\gamma$ in a fixed blackboard-framed
diagram of the push-off of \(\gamma\) projected to \(R\). We have
\[
J(T^\gamma\delta)
=(-1)^N T^\gamma\delta
=(-1)^{n_\gamma}T^\gamma\delta.
\]
Since the factor $(-1)^{n_\gamma}$ is the same for every $\delta$, we conclude
that
\[
J(T^\gamma\varphi_c)=(-1)^{n_\gamma}T^\gamma\varphi_c
\qquad\text{for every }\varphi_c.
\]

Since the embedding $\sigma_A$ is defined using the action of the skein
algebra on the skein module,
\[
T^\gamma\varphi_c
=\sum_{\vec k}
F^\gamma_{\vec k}(A,A^{c_1},\ldots,A^{c_n})
\varphi_{\vec c+\vec k}
\]
for $\vec c$ sufficiently far from the boundary of the polyhedron of
admissible colors.

Recall that $\Lambda$ is the lattice of admissible colorings, and denote
\[
G=\Lambda/2\Z^{\mathcal E}.
\]
Fix a class $\eta\in G$. Then, for all admissible colourings \(\vec c\) in this class sufficiently
far from the walls of the admissible cone, we have
\[
\begin{aligned}
(-1)^{n_\gamma}T^\gamma\varphi_c
&=J(T^\gamma\varphi_c)\\
&=\sum_{\vec k}
F^\gamma_{\vec k}
\bigl(-A,(-1)^{\eta_1}A^{c_1},\ldots,(-1)^{\eta_n}A^{c_n}\bigr)
\varphi_{\vec c+\vec k}.
\end{aligned}
\]
Comparing each term, we obtain
\[
\begin{aligned}
&(-1)^{n_\gamma}
F^\gamma_{\vec k}(A,A^{c_1},\ldots,A^{c_n})\\
&\qquad=
F^\gamma_{\vec k}
\bigl(-A,(-1)^{\eta_1}A^{c_1},\ldots,(-1)^{\eta_n}A^{c_n}\bigr)
\end{aligned}
\]
for all $\vec c$ with $[\vec c]=\eta$. This implies
\[
(-1)^{n_\gamma}F^\gamma_{\vec k}(A,Q_1,\ldots,Q_n)
=
F^\gamma_{\vec k}
\bigl(-A,(-1)^{\eta_1}Q_1,\ldots,(-1)^{\eta_n}Q_n\bigr).
\]
Since this argument works for every $\eta$, we obtain
\[
F^\gamma_{\vec k}(-A,Q_1,\ldots,Q_n)
=
F^\gamma_{\vec k}
\bigl(-A,(-1)^{\eta_1}Q_1,\ldots,(-1)^{\eta_n}Q_n\bigr).
\]
Thus we conclude that
\[
F^\gamma_{\vec k}(A,Q_1,\ldots,Q_n)
=
F^\gamma_{\vec k}
\bigl(A,(-1)^{\eta_1}Q_1,\ldots,(-1)^{\eta_n}Q_n\bigr).
\]

The denominators on both sides are products of factors of the form
\[
A^nQ_e^2-A^{-n}Q_e^{-2},
\]
which are invariant under the change $Q_e\mapsto(-1)^{\eta_e}Q_e$.
Thus the numerator is also invariant under this change. But the elements
of $\Z[A^{\pm1}][Q_e^{\pm1}]$ invariant under all actions of the form
\[
Q_e\longmapsto(-1)^{\eta_e}Q_e
\]
are exactly the elements of
\[
\Z[A^{\pm1}][Q^{\vec\ell}],
\qquad \vec\ell\in L,
\]
where $L_Q$ is the exponent lattice of $\Lambda$ defined above. Thus
\[
F^\gamma_{\vec k}(A,Q_1,\ldots,Q_n)
\in R_A.
\]
This concludes the proof of the lemma.
\end{proof}

We now specialize $A$ to a primitive $2p$-th root of unity $\xi$, where $p>1$ is odd. Denote
\[
\begin{gathered}
S_\xi(\Sigma)=S_A(\Sigma)\otimes_{\Z[A^{\pm1}],\,A=\xi}\C,
\\
\mathcal A^0_\xi(\Gamma)
 =\mathcal A^0(\Gamma)\otimes_{\Z[A^{\pm1}],\,A=\xi}\C,
\end{gathered}
\]
and $\sigma_\xi$ the corresponding map
$\sigma_\xi:S_\xi(\Gamma)\longrightarrow\mathcal A^0_\xi(\Gamma)$. 
We do not assume the injectivity of $\sigma_\xi$ in later arguments.
We will deduce this injectivity in Corollary~\ref{cor:specialized-injectivity}.

By results of Frohman--L\^e--Kania-Bartoszy\'nska~\cite[Theorems~3.8 and~4.1]{FKBL19}, the center of $S_\xi(\Sigma)$ can be identified with $S_{-1}(\Sigma)$, with the identification given by the Chebyshev homomorphism

% Manuscript page 3
\[
\operatorname{Ch}_p:S_{-1}(\Sigma)\longrightarrow S_\xi(\Sigma).
\]
The center of $\mathcal A^0_\xi(\Gamma)$ can be identified with
\[
Z(\mathcal A^0_\xi(\Gamma))
 =\C[E^{p\vec k}Q^{p\vec\ell}\mid\vec k\in\Lambda,\ \vec\ell\in L_Q]
 [(Q_i^{2p}-Q_i^{-2p})^{-1}_{i=1,\ldots,n}],
\]
which is then isomorphic to $\mathcal A^0_{-1}(\Gamma)$.
We denote
\[
\operatorname{Fr}_p:\mathcal A^0_{-1}(\Gamma)
 \xrightarrow{\cong} Z(\mathcal A^0_\xi(\Gamma)).
\]
We call this map the Frobenius map, because it sends these $E^{\vec k},Q^{\vec l}$ in $\mathcal A^0_{-1}(\Gamma)$ to $E^{p\vec k}$ and $Q^{p\vec l}$ in $\mathcal A^0_\xi(\Gamma)$.

Elements $E^{p\vec k}$ and $Q^{p\vec l}$ are in the center, because $\vec k\cdot\vec\ell\in2\Z$ and thus $p\vec k\cdot p\vec\ell\in2p\Z$:
\[
E^{p\vec k}\cdot Q^{\vec\ell}
 =\xi^{p\vec\ell\cdot\vec k}Q^{\vec\ell}\cdot E^{p\vec k}
 =Q^{\vec\ell}\cdot E^{p\vec k},
\]
due to $\xi$ being a $2p$-th root of unity. This implies that $E^{p\vec k}$ is in the center. Same arguement shows that $Q^{p\vec\ell}$ are also in the center.
One can also easily verify that these elements generate the center, and the $\operatorname{Fr}_p$ here is indeed an isomorphism.

Each vertex of the trivalent graph $\Gamma$ corresponds to a pair of pants. Denote $a,b,c$ three curves that are the boundary of the pair of pants. We use $x,y,z$ to denote respectively three elements in $S_{-1}(\Sigma)$ corresponding to $a,b,c$. Then denote
\[
\Delta(a,b,c)=x^2+y^2+z^2+xyz-4.
\]

% Manuscript page 4
By the isomorphism $S_{-1}(\Sigma)\cong\C[X(\Sigma_g)]$ in ~\cite{PS00},
\[
x\longleftrightarrow-\operatorname{tr}_a,\qquad
 y\longleftrightarrow-\operatorname{tr}_b,\qquad
 z\longleftrightarrow-\operatorname{tr}_c,
\]
the condition $x^2+y^2+z^2+xyz-4\ne0$ can be interpreted as the trace
$\operatorname{tr}(aba^{-1}b^{-1})\ne2$. This is equivalent to the irreducibility on the pair of pants.

We can treat $S_\xi(\Sigma)$ and $\mathcal A^0_\xi(\Gamma)$ as modules over its center, thus also as sheaves over the $\operatorname{Spec}$ of its center. When localizing some elements in the center, we can understand it as restricting the sheaf to some Zariski open set. We use the following open set,
\[
\begin{aligned}
U_{\mathcal P}
 &=\left\{[\rho]\in X(\Sigma_g)\ \middle|\
 \begin{array}{l}
 \operatorname{tr}\rho(a)\ne\pm2\quad\forall a\in\mathcal P,\\
 \Delta(a,b,c)([\rho])\ne0\\
 \quad\forall a,b,c\text{ three edges of a pair of pants}
 \end{array}\right\}\\
 &=\operatorname{Spec}\left(
 \begin{gathered}
 S_{-1}(\Sigma)\bigl[(a\pm2)^{-1},\ a\in\mathcal P,\\
 \Delta(a,b,c)^{-1},\ a,b,c\text{ three edges of the pair of pants}\bigr]
 \end{gathered}
 \right).
\end{aligned}
\]
With the identification $Z=Z(S_\xi(\Sigma))\cong S_{-1}(\Sigma)$, we denote $Z'$ to be this localization.
Denote
\[
S'_\xi(\Sigma)=S_\xi(\Sigma)\otimes_Z Z'.
\]

% The one-cycle expansion is placed at the handwritten insertion arrow.
We now recall some useful local computations done in~\cite{DS22}.
These are some local computations, and boundary curves in the following cases can be identical.

The first one is the one-cycle case. Consider the following picture.
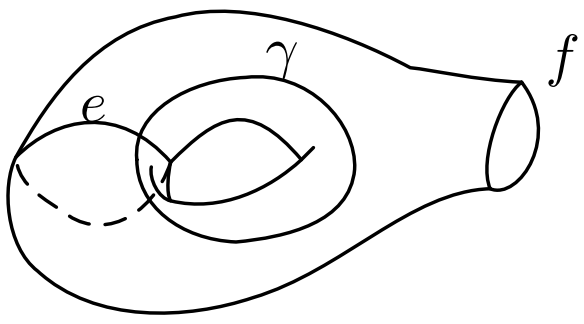
\begin{center}
\draftonecycle
\end{center}
Here $e,f,\gamma$ are three curves on the once-punctured torus,with boundary $f$.
We can in fact express the $E$-variable $E_e$ and its inverse $E_e^{-1}$
in terms of the skein elements $\sigma_A(e)$, $\sigma_A(\gamma)$,
$\sigma_A(f)$ and some coefficients in the $Q$-variables in
$\mathcal A_A^{0\prime}(\Gamma)$.

For a multicurve $\mu$, we simply write $\mu$ to denote its image
$\sigma_A(\mu)$ in the localized quantum torus, and we write $t_e(\gamma)$
for the Dehn twist of $\gamma$ along $e$. We will use the notation $U(z)=z-z^{-1}$.

We use the local markings in \cite[Figures~6(a), 6(c) and~7]{DS22}.
The recovery identities are initially read over the fraction field of
the commutative coefficient ring, with coefficients on the right.
Lemmas~\ref{lem:cyclic-product} and~\ref{lem:pant-elements} below
justify the required inversions at the specified roots of unity.

\begin{lemma}\label{lem:local-one-cycle-expansion}
\[
\sigma_A(\gamma)=E_e+E_e^{-1}F,
\]
with
\[
F=U(A^2Q_e^2Q_f)U(Q_e^2Q_f^{-1})
  U(A^2Q_e^2)^{-1}U(Q_e^2)^{-1}.
\]
\end{lemma}

\begin{lemma}\label{lem:local-one-cycle-recovery}
We have
\[
\begin{aligned}
E_e
 &=-\bigl(t_e(\gamma)+A^{-1}\gamma Q_e^{-2}\bigr)
     A^{-1}U(A^2Q_e^2)^{-1},\\
E_e^{-1}
 &=\bigl(A^3\gamma Q_e^2+t_e(\gamma)\bigr)
     A^{-1}U(A^2Q_e^2)^{-1}F^{-1},
\end{aligned}
\]
with
\[
F=U(A^2Q_e^2Q_f)U(Q_e^2Q_f^{-1})
  U(A^2Q_e^2)^{-1}U(Q_e^2)^{-1}.
\]
\end{lemma}

Computations like this enable us to express $E_e$ and $E_e^{-1}$
in terms of skein elements and some coefficients that contain only
$Q$-variables.

% Addition, manuscript page 2.

% Addition, manuscript page 3.
The second case is an edge \(c\) joining two distinct vertices.
After cutting along the other pants curves, the component containing
\(c\) is a four-holed sphere. Its boundary incidences are denoted by
\(d_1,d_4\) on one side of \(c\) and \(d_2,d_3\) on the other.
Some of these incidences may represent the same edge of \(\Gamma\).
We choose the identification with the marked model before regluing.
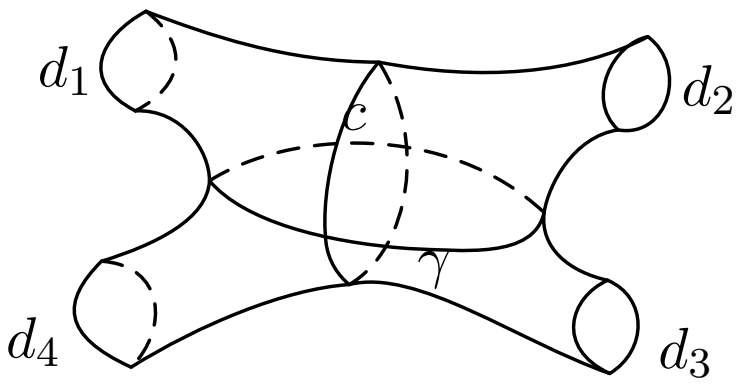
\begin{center}
\begin{tikzpicture}[x=.014cm,y=-.014cm,line width=.65pt,
  line cap=round,line join=round,baseline=(current bounding box.center)]
  % The four-holed sphere as a thickened separating edge.
  \draw (88,10)
    .. controls (117,21) and (154,34) .. (198,34)
    .. controls (245,43) and (291,40) .. (325,22);
  \draw (83,57)
    .. controls (105,56) and (118,76) .. (118,90)
    .. controls (117,108) and (93,120) .. (67,128);
  \draw (311,66)
    .. controls (290,69) and (278,92) .. (276,105)
    .. controls (274,122) and (288,133) .. (306,137);
  \draw (81,178)
    .. controls (113,158) and (154,141) .. (184,139)
    .. controls (216,131) and (264,166) .. (307,181);
  % Left-hand openings: their rear sides are hidden.
  \draw (88,10) .. controls (66,22) and (56,43) .. (83,57);
  \draw[dash pattern=on 4pt off 3pt]
    (88,10) .. controls (109,26) and (106,45) .. (83,57);
  \draw (67,128) .. controls (48,147) and (48,163) .. (81,178);
  \draw[dash pattern=on 4pt off 3pt]
    (67,128) .. controls (97,130) and (99,160) .. (81,178);
  % Right-hand openings remain visible.
  \draw (325,22)
    .. controls (309,25) and (295,51) .. (311,66)
    .. controls (335,70) and (344,36) .. (325,22);
  \draw (306,137)
    .. controls (288,145) and (281,169) .. (307,181)
    .. controls (325,170) and (325,145) .. (306,137);
  % Meridian c, front and rear.
  \draw (198,34)
    .. controls (180,54) and (170,93) .. (173,119)
    .. controls (174,128) and (179,135) .. (184,139);
  \draw[dash pattern=on 4pt off 3pt] (184,139)
    .. controls (213,122) and (221,70) .. (198,34);
  % Gamma: the upper arc passes behind the separating tube.
  \draw[dash pattern=on 4pt off 3pt] (118,90)
    .. controls (156,66) and (230,62) .. (276,105);
  \draw (276,105)
    .. controls (271,127) and (238,123) .. (212,122)
    .. controls (172,119) and (134,109) .. (118,90);
  \node[inner sep=1pt] at (50,38) {$d_1$};
  \node[inner sep=1pt] at (354,47) {$d_2$};
  \node[inner sep=1pt] at (343,171) {$d_3$};
  \node[inner sep=1pt] at (35,166) {$d_4$};
  \node[inner sep=1pt] at (186,60) {$c$};
  \node[inner sep=1pt] at (224,132) {$\gamma$};
\end{tikzpicture}
\end{center}

\begin{lemma}\label{lem:local-separating-expansion}
\[
\sigma_A(\gamma)=E_c^2G_2+G_0+E_c^{-2}G_{-2},
\]
with
\[
\begin{aligned}
G_0
 &=\frac{(d_1d_3+d_2d_4)c+(A^2+A^{-2})(d_1d_2+d_3d_4)}
         {U(Q_c^2)U(A^4Q_c^2)},\\
G_{-2}
 &=-\frac{U(A^2Q_{d_1}Q_{d_4}Q_c)
           U(Q_{d_1}Q_cQ_{d_4}^{-1})U(Q_{d_4}Q_cQ_{d_1}^{-1})}
          {U(A^{-2}Q_c^2)U(Q_c^2)^2U(A^2Q_c^2)}\\
 &\qquad\times U(A^2Q_{d_2}Q_{d_3}Q_c)
           U(Q_{d_2}Q_cQ_{d_3}^{-1})U(Q_{d_3}Q_cQ_{d_2}^{-1}),\\
G_2
 &=-U(Q_{d_1}Q_{d_4}Q_c^{-1})U(Q_{d_2}Q_{d_3}Q_c^{-1}).
\end{aligned}
\]
\end{lemma}

\begin{lemma}\label{lem:local-separating-recovery}
We have
\[
\begin{aligned}
E_c^2
 &=-\left[\gamma Q_c^{-2}+\tau
     -\frac{A^{-2}\delta_1Q_c^{-2}-A^2\delta_2}{U(A^4Q_c^2)}\right]\\
 &\qquad\times A^{-2}U(A^2Q_c^2)^{-1}G_2^{-1},\\[3pt]
E_c^{-2}
 &=\left[\gamma A^2Q_c^2+A^{-2}\tau
     +\frac{\delta_1Q_c^2-\delta_2}{U(Q_c^2)}\right]\\
 &\qquad\times U(A^2Q_c^2)^{-1}G_{-2}^{-1},
\end{aligned}
\]
with $\delta_1=d_1d_3+d_2d_4$, $\delta_2=d_1d_2+d_3d_4$,
and $\tau$ the following curve.
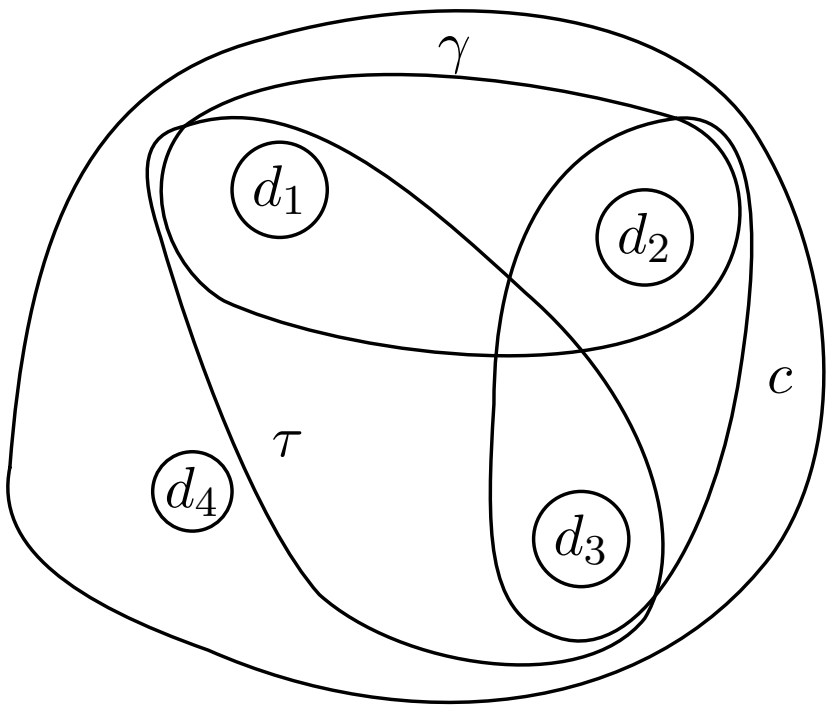
\begin{center}
\begin{tikzpicture}[x=.0105cm,y=-.0105cm,line width=.65pt,
  line cap=round,line join=round,baseline=(current bounding box.center)]
  % The sphere, with its four boundary circles.
  \draw (90,350)
    .. controls (100,220) and (130,110) .. (250,80)
    .. controls (370,45) and (510,60) .. (560,140)
    .. controls (610,220) and (620,335) .. (570,405)
    .. controls (490,510) and (340,520) .. (215,465)
    .. controls (130,435) and (80,400) .. (90,350);
  \draw (260,175) circle [radius=30];
  \draw (490,205) circle [radius=30];
  \draw (450,395) circle [radius=30];
  \draw (205,365) circle [radius=25];
  % Gamma surrounds d_1 and d_2.
  \draw (200,135)
    .. controls (265,85) and (410,100) .. (510,130)
    .. controls (565,150) and (560,225) .. (515,255)
    .. controls (445,300) and (290,275) .. (225,245)
    .. controls (190,225) and (170,170) .. (200,135);
  % The meridian c surrounds d_2 and d_3.
  \draw (510,130)
    .. controls (430,140) and (395,215) .. (395,310)
    .. controls (390,390) and (390,440) .. (430,455)
    .. controls (485,480) and (535,390) .. (550,290)
    .. controls (565,195) and (560,125) .. (510,130);
  % Tau surrounds d_1 and d_3, as in the handwritten sketch.
  \draw (200,135)
    .. controls (270,110) and (345,175) .. (415,240)
    .. controls (490,305) and (520,395) .. (490,445)
    .. controls (450,495) and (335,475) .. (285,430)
    .. controls (245,385) and (205,275) .. (185,205)
    .. controls (170,160) and (175,140) .. (200,135);
  \node[inner sep=1pt] at (260,175) {$d_1$};
  \node[inner sep=1pt] at (490,205) {$d_2$};
  \node[inner sep=1pt] at (450,395) {$d_3$};
  \node[inner sep=1pt] at (205,365) {$d_4$};
  \node[inner sep=1pt] at (370,90) {$\gamma$};
  \node[inner sep=1pt] at (575,295) {$c$};
  \node[inner sep=1pt] at (265,335) {$\tau$};
\end{tikzpicture}
\end{center}
\end{lemma}

To fix the choice of \(\tau\), we take
\(\tau\) to be the curve in \cite[Figure~7]{DS22} for which
\[
 A^2c\gamma-A^{-2}\gamma c
   =(A^4-A^{-4})\tau+(A^2-A^{-2})(d_1d_3+d_2d_4)
\]
in the generic skein algebra of the four-holed sphere, as in the
proof of \cite[Proposition~3.4]{DS22}.
% Addition, manuscript page 4.
In these expressions, we need to take the inverses of
$F$ and $G_{\pm2}$, which are not invertible
a priori. But we can show, as in~\cite{DS22}, that at the specialisation $A = \xi$, they are all invertible
if we adjoin the inverses of the factors associated with pairs of pants,
i.e., they are invertible in $\mathcal A_\xi^{0\prime}(\Gamma)$.
This is due to the following computation.

\begin{lemma}\label{lem:cyclic-product}
Note $U(z)=z-z^{-1}$. Then for every $b\in\Z$ and every even integer $s$ coprime to $p$, we have
\[
\prod_{j=0}^{p-1}U(\xi^{b+sj}z)=(-1)^bU(z^p).
\]
\end{lemma}
\begin{proof}
% Transcribed from "CamScanner+30-10-2026+09.59.pdf", page 1.
This is a straightforward computation:
\[
\prod_{j=0}^{p-1}U(\xi^{b+sj}z)
=\prod_{j=0}^{p-1}
 \xi^{sj}(\xi^bz)^{-1}\bigl((\xi^bz)^2-\xi^{-2sj}\bigr).
\]
Since $s$ is even and coprime to $p$, and $\xi$ is a primitive $2p$-th
root of unity, we know that $\xi^{-2sj}$ runs through all the $p$-th
roots of unity. Thus we can conclude that
\begin{align*}
\prod_{j=0}^{p-1}U(\xi^{b+sj}z)
&=\xi^{sp(p-1)/2}\xi^{bp}z^{-p}
  \bigl((\xi^bz)^{2p}-1\bigr)\\
&=(-1)^b(z^p-z^{-p})\\
&=(-1)^bU(z^p).\qedhere
\end{align*}
\end{proof}

This lemma implies that if $U(z^p)$ is invertible, then all the terms of
the form $U(\xi^bz)$ are invertible.

In the explicit formulas above, we only need to take inverses of the
factors of the form $U(\xi^nQ_e^2)$ and
$U(\xi^mQ_{e_1}^{\pm1}Q_{e_2}^{\pm1}Q_{e_3}^{\pm1})$, with
$\alpha_{e_1},\alpha_{e_2},\alpha_{e_3}$ the three boundary curves of a
pair of pants. Note that we might have repeated curves among
$e_1,e_2,e_3$. The terms $U(\xi^nQ_e^2)$ are already invertible by the
definition of $\mathcal A_\xi^0(\Gamma)$. To make these factors for pairs
of pants invertible, we only need to adjoin the inverses of
\[
U(Q_{e_1}^pQ_{e_2}^{\pm p}Q_{e_3}^{\pm p}).
\]

\begin{lemma}[{cf.~\cite[Lemma~4.2]{DS22}}]\label{lem:pant-elements}
For $e_1,e_2,e_3$ the three boundary curves of the same pair of pants,
we have
\[
\prod_{\delta_2,\delta_3\in\{-1,1\}}
U\bigl(Q_{e_1}^pQ_{e_2}^{\delta_2p}Q_{e_3}^{\delta_3p}\bigr)
=\sigma_\xi\bigl(\Delta(e_1,e_2,e_3)\bigr).
\]
Here $\Delta(e_1,e_2,e_3)\in S_{-1}(\Sigma)$ is identified with an
element of $Z(S_\xi(\Sigma))$ using
\[
\operatorname{Ch}_p:S_{-1}(\Sigma)\xrightarrow{\cong}Z(S_\xi(\Sigma)).
\]
\end{lemma}
\begin{proof}
% Transcribed from "CamScanner+30-10-2026+09.59.pdf", page 2.
By expanding the left-hand side, we get
\[
\begin{aligned}
&\prod_{\delta_2,\delta_3\in\{-1,1\}}
 U\bigl(Q_{e_1}^pQ_{e_2}^{\delta_2p}Q_{e_3}^{\delta_3p}\bigr)\\
&\quad=\sum_{k=1}^3\bigl(Q_{e_k}^{4p}+Q_{e_k}^{-4p}\bigr)
 -\prod_{k=1}^3\bigl(Q_{e_k}^{2p}+Q_{e_k}^{-2p}\bigr)+2\\
&\quad=\sum_{k=1}^3\bigl(Q_{e_k}^{2p}+Q_{e_k}^{-2p}\bigr)^2
 -\prod_{k=1}^3\bigl(Q_{e_k}^{2p}+Q_{e_k}^{-2p}\bigr)-4\\
&\quad=\sum_{k=1}^3\bigl(\sigma_\xi(T_p(\alpha_{e_k}))\bigr)^2
 -\prod_{k=1}^3\sigma_\xi(T_p(-\alpha_{e_k}))-4\\
&\quad=\sigma_\xi\bigl(\Delta(e_1,e_2,e_3)\bigr).
\end{aligned}
\]
Here we use the identification $S_{-1}(\Sigma)\cong\C[X(\Sigma)]$
that sends a simple closed curve $\gamma$ to $-\operatorname{Tr}_\gamma$,
the negative of the trace function of $\gamma$.
\end{proof}

Thus we have seen that, after adjoining the inverse of
$\sigma_\xi(\Delta(e_1,e_2,e_3))$, all
$U(Q_{e_1}^pQ_{e_2}^{\pm p}Q_{e_3}^{\pm p})$ are invertible, and then
all factors $U(\xi^bQ_{e_1}^{\pm1}Q_{e_2}^{\pm1}Q_{e_3}^{\pm1})$
become invertible. This implies that, after adjoining the inverse of
$\sigma_\xi(\Delta(e_1,e_2,e_3))$, we can always express the above
$E_e^{\pm1}$ and $E_c^{\pm2}$ in terms of combinations of polynomials
in $Q$ and images of skein elements under $\sigma_\xi$.

For later purposes, we also need to compute $E^{\vec k}$, with
$\vec k\in\Lambda$ and $k_e\in\{0,1\}$.
Since \(\vec k\in\Lambda\), we can find a multicurve \(\gamma\) satisfying
\[
i(\gamma,\alpha_e)=k_e\qquad\forall e\in\mathcal E,
\]
where \(\alpha_e\) is the curve corresponding to \(e\in\mathcal E\).
We take \(\gamma\) to be the curve with all twist coordinates of
Dehn--Thurston coordinate
equal \(0\). That means it is parallel to our thickened trivalent graph,
instead of winding around it. Such \(\gamma\) has a nice property.

\begin{lemma}\label{lem:leading-coefficient}
We have
\[
\sigma_A(\gamma)=\sum_{\mu\in I_\mu}
E^{k_\mu}F^\gamma_{k_\mu}(A,Q_1,\ldots,Q_n),
\]
where \((k_\mu)_e=k_e\mu_e\) and \(I_\mu\) consists of all
\(\mu\in\{\pm1\}^n\) with \(\mu_e=1\) whenever \(k_e=0\).
We allow coefficients indexed by this set to vanish.
Writing \(\mu_0=(1,\ldots,1)\), we also have that
\(F^\gamma_{k_{\mu_0}}\) is a product of powers of the \(Q\)-variables
and a power of \(A\). In particular, this coefficient is invertible.
\end{lemma}
% Proof transcribed from "lem+leading+coefficients+simple+circle+29+oct.pdf".
% Crossed-out text and drawings are omitted; notation I_mu is retained.
\begin{proof}
A necessary condition for \(F^\gamma_{\ell}\ne0\) is that
\[
|\ell_e|\le i(\gamma,\alpha_e),
\qquad
\ell_e\equiv i(\gamma,\alpha_e)\pmod2.
\]
Thus we immediately obtain that the only coefficients that can be nonzero
are \(F^\gamma_{k_\mu}\), for \(\mu\in I_\mu\). This gives
\[
\sigma_A(\gamma)=\sum_{\mu\in I_\mu}
E^{k_\mu}F^\gamma_{k_\mu}(A,Q_1,\ldots,Q_n).
\]

To compute the leading term corresponding to \(k_{\mu_0}\), whose entries
are all \(0\) or \(1\), we use the fusion rules. The map \(\sigma_A\)
is defined using the action of the curve operator \(T^\gamma\) on the
skein module of the handlebody.

Consider the coloured trivalent graph \(\varphi_c\), and let
\(T^\gamma\varphi_c\) be the skein in the handlebody obtained by placing
the curve \(\gamma\) on its boundary. By our choice,
\(i(\gamma,\alpha_e)\in\{0,1\}\), and all twist coordinates of
\(\gamma\) are zero. Thus, locally in each pair of pants,
\(T^\gamma\varphi_c\) has one of the following forms:
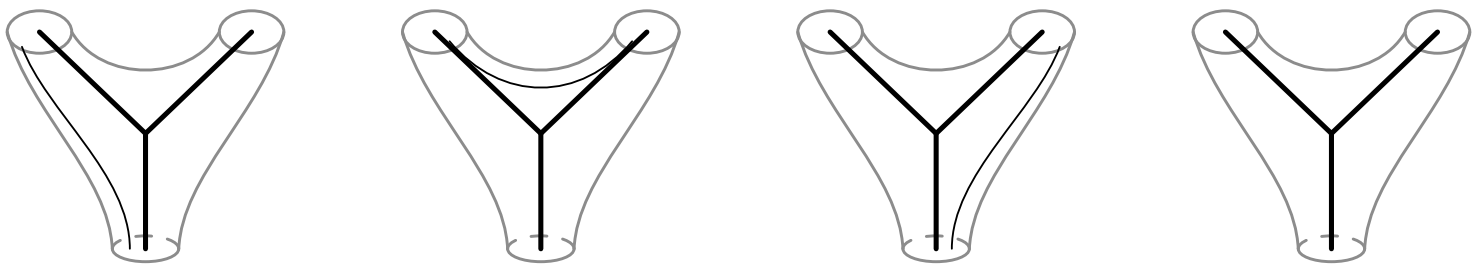
\[
\lcPantsConfigurations
\]
The thin arc is the strand coming from \(\gamma\); the thick lines
inside the pair of pants indicate the coloured graph.
In each cylindrical region around a pants curve, it has one of the
following forms:
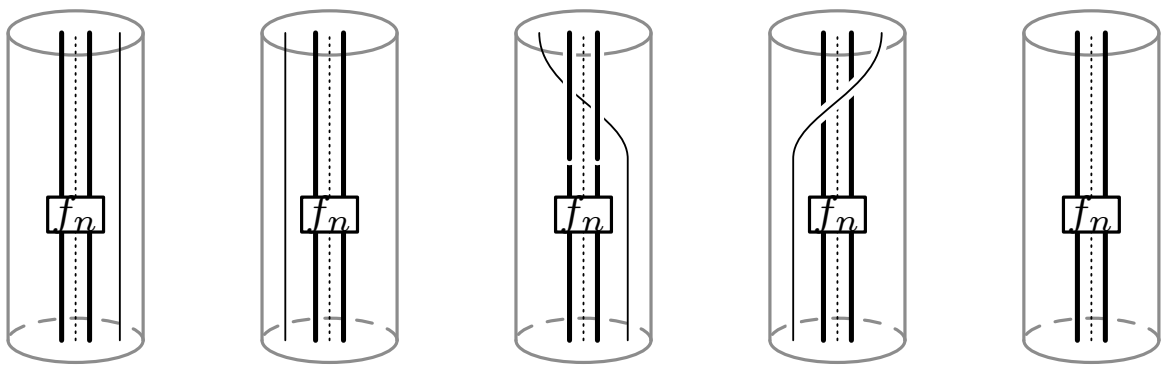
\[
\lcCylinderConfigurations
\]
Here and below, a box \(f_n\) denotes the Jones--Wenzl projector on
\(n\) strands, and dotted bundles stand for the indicated number of
parallel strands.

In order to write \(T^\gamma\varphi_c\) as a linear combination of
the \(\varphi_{c+k_\mu}\), we use the fusion rule and its reflected
version:
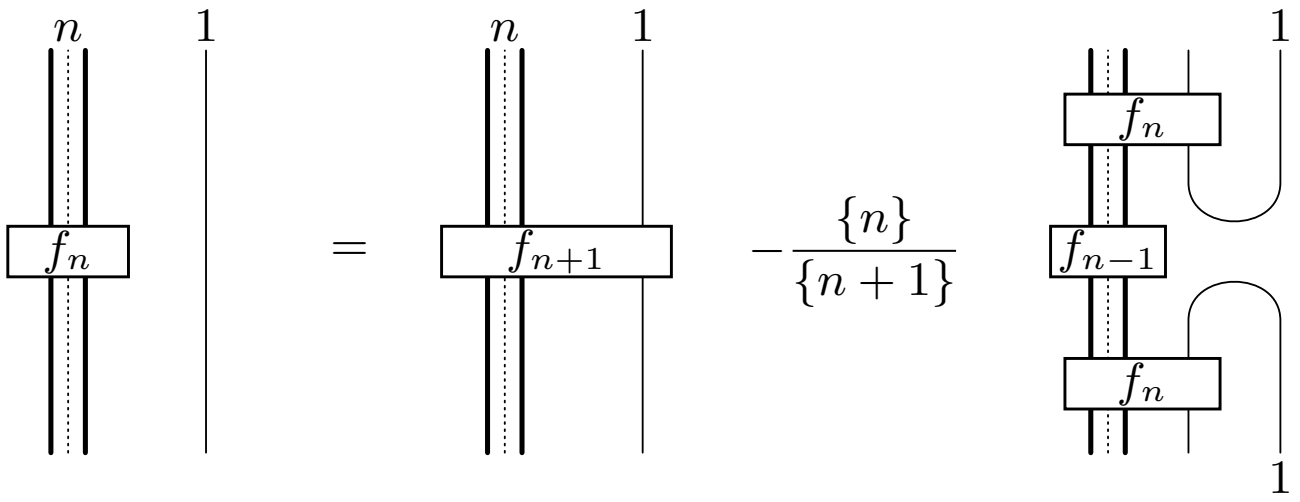
\[
\lcFusionRule
\]
Here \(\{r\}=A^{2r}-A^{-2r}\). We can fuse the single strand coming
from \(\gamma\) with the Jones--Wenzl projector in \(\varphi_c\).
Since we are only concerned with the coefficient of
\(\varphi_{c+k_{\mu_0}}\), we can discard the second term on the
right-hand side.

In a pair of pants that meets \(\gamma\), applying this fusion rule
gives the following skein, up to rotation. The next fusion rule allows
us to fuse the remaining strand:
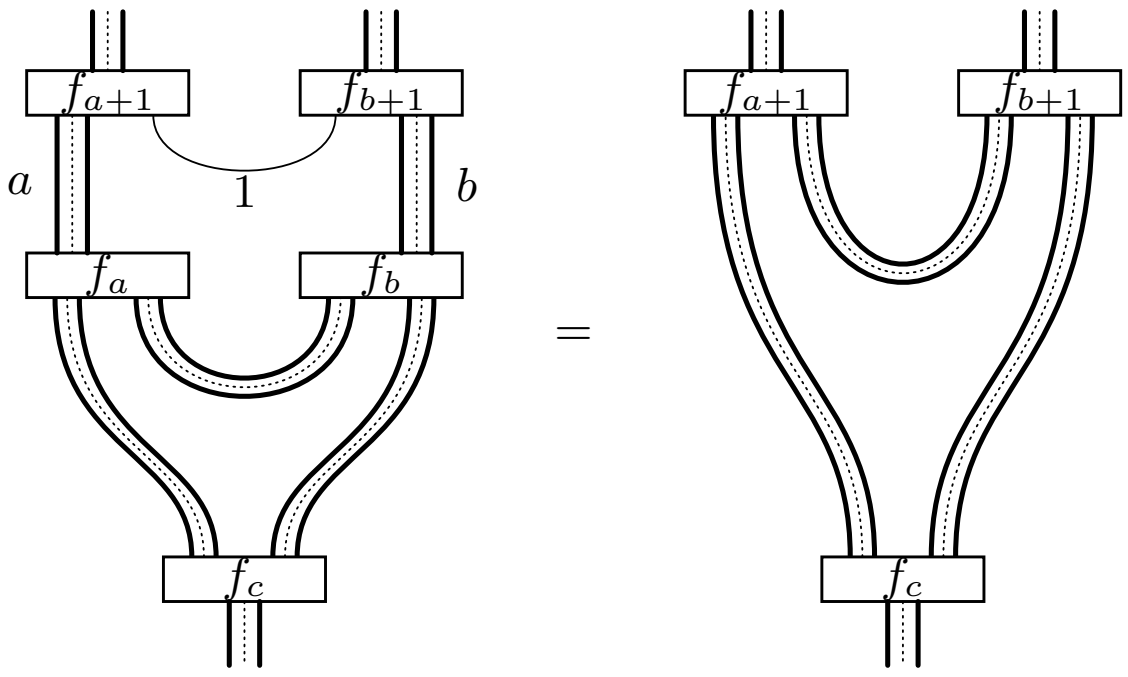
\[
\lcVertexPlusRule
\]

For the skeins in the cylinders, we also use the first fusion rule at
the two ends of each cylinder. We only retain the first term, since
the second decreases the number of strands crossing the meridian disk
bounded by \(\alpha_e\). We obtain the following local configurations:
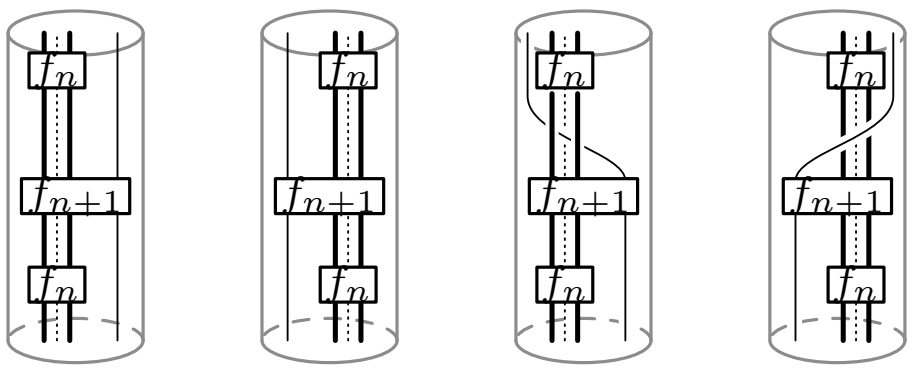
\[
\lcFusedConfigurations
\]
We have the passage rule
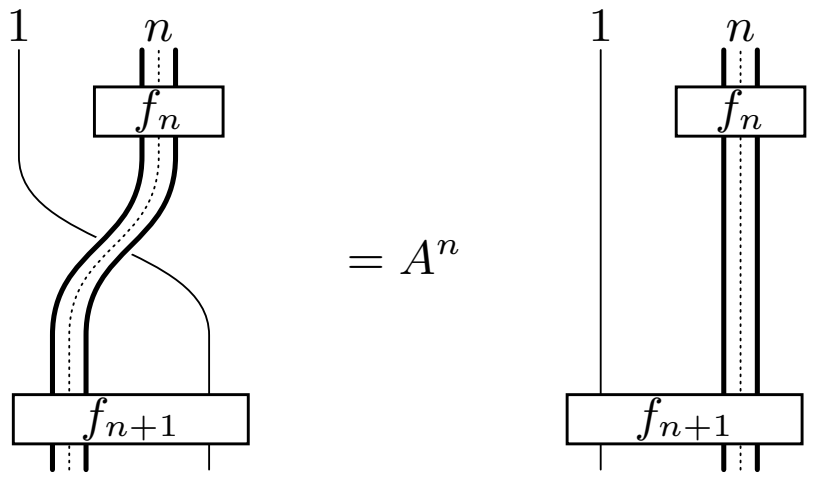
\[
\lcPassageRule
\]
Using this rule, its reflected version, and the version with every
overcrossing replaced by an undercrossing, we can reduce the last two
cases to
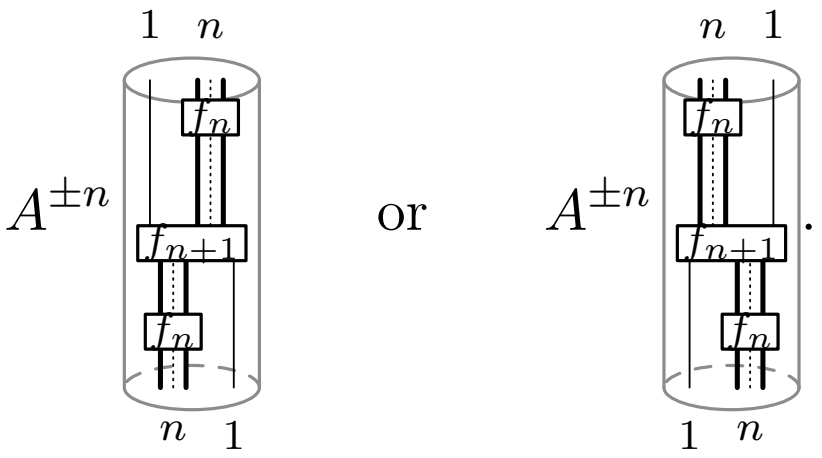
\[
A^{\pm n}\,\lcReducedCylinder{1}
\qquad\text{or}\qquad
A^{\pm n}\,\lcReducedCylinder{2}.
\]

After these calculations, all that remains is to glue the pieces
together, using the following absorption rule:
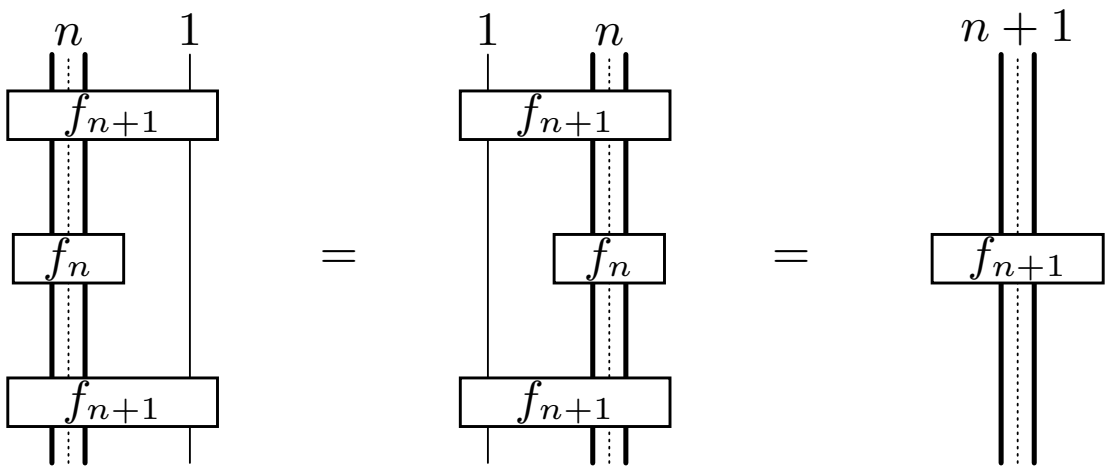
\[
\lcAbsorptionRule
\]
We also use the idempotence of the Jones--Wenzl projectors.
The resulting skein is exactly \(\varphi_{c+k_{\mu_0}}\) multiplied
by a power of \(A\). Thus the coefficient of
\(\varphi_{c+k_{\mu_0}}\) in \(T^\gamma\varphi_c\) is a power
of \(A\).

By the definition of \(\sigma_A\), \(A^{c_e}\) is interpreted as
\(Q_e\). Hence \(F^\gamma_{k_{\mu_0}}(A,Q_1,\ldots,Q_n)\) is
a product of powers of the \(Q\)-variables and a power of \(A\).
It is therefore invertible.
\end{proof}

Denote \(I_\varepsilon\) to be all the \(\varepsilon\in\{0,1\}^n\)
satisfying \(\varepsilon_e=0\) if \(i(\gamma,\alpha_e)=0\), we write
\(\gamma^\varepsilon\) to be the multicurve obtained from \(\gamma\) by
applying a positive Dehn twist along curve \(\alpha_e\) to \(\gamma\)
for all \(\varepsilon_e=1\).
Set \(\varepsilon_0=(0,\ldots,0)\), \(\gamma^{\varepsilon_0}=\gamma\).

% Manuscript page 11
By the lemma in~\cite{DS22},
\begin{lemma}[{\cite[Lemma~2.7]{DS22}}]\label{lem:extremal-dehn-twist}
Let $\gamma$ be a multicurve. Let $k\colon\mathcal E\to\Z$.
We assume that $|k_j|=\mu k_j=i(\gamma,\alpha_j)\ne0$ with $\mu=\pm1$ and $i(\gamma,\alpha_j)=1$.
Let $\gamma_+$ be the multicurve obtained from $\gamma$ by applying a positive Dehn twist along $\alpha_j$. Then
\[
F_k^{\gamma_+}=-A^{2\mu+|k_j|}Q_j^{2\mu}F_k^\gamma.
\]
\end{lemma}
By applying the lemma on $\gamma^\varepsilon$, we have
\[
F_{k_\mu}^{\gamma^\varepsilon}
=\prod_{1\le i\le n}
\bigl(-A^{2\mu_i+k_i}Q_i^{2\mu_i}\bigr)^{\varepsilon_i}
F_{k_\mu}^\gamma.
\]
Substituting this expression into the equations,
\[
\begin{aligned}
\sigma_A(\gamma^\varepsilon)
&=\sum_{\mu\in I_\mu}E^{k_\mu}F_{k_\mu}^{\gamma^\varepsilon}\\
&=\sum_{\mu\in I_\mu}E^{k_\mu}
\prod_{1\le i\le n}
\bigl(-A^{2\mu_i+k_i}Q_i^{2\mu_i}\bigr)^{\varepsilon_i}
F_{k_\mu}^\gamma.
\end{aligned}
\]
Note $d=\#\{e\mid i(\gamma,\alpha_e)\ne0\}$; then
$\#I_\varepsilon=\#I_\mu=2^d$. The unknowns in these \(2^d\) equations are
\(E^{k_\mu}F^\gamma_{k_\mu}\), with coefficients acting on the right.
We can write this as
\[
\begin{aligned}
&\bigl(
\underbrace{E^{k_{\mu_0}}F_{k_{\mu_0}}^\gamma}_{=E^{\vec k}A^mQ^l},
E^{k_{\mu_1}}F_{k_{\mu_1}}^\gamma,\ldots,
E^{k_{\mu_{2^d-1}}}F_{k_{\mu_{2^d-1}}}^\gamma
\bigr)M\\
&\qquad=
\bigl(\underbrace{\sigma_A(\gamma^{\varepsilon_0})}_{=\sigma_A(\gamma)},
\sigma_A(\gamma^{\varepsilon_1}),\ldots,
\sigma_A(\gamma^{\varepsilon_{2^d-1}})\bigr).
\end{aligned}
\]

% Manuscript page 12
Here the matrix $M$ is the tensor product of matrices of the form
\[
\begin{pmatrix}
1&-A^{2+k_i}Q_i^2\\
1&-A^{-2+k_i}Q_i^{-2}
\end{pmatrix}
\]
according to the proof of~\cite[Proposition~2.9]{DS22}. Each displayed factor has determinant \(A^{k_i}U(A^2Q_i^2)\).
In the tensor-product ordering, for \(d>0\) we obtain
\[\begingroup
  \det M=\prod_{i, k_i=1}
  \bigl(A^{k_i}U(A^2Q_i^2)\bigr)^{2^{d-1}} .
\endgroup\]
This is a unit already in \(R_A\), and remains a unit after
the specialization at \(A=-1\) or \(A=\xi\). If \(d=0\), then the matrix is simply
\((1)\).
After taking the inverse, we have the following expression
\[
\begin{aligned}
&\bigl(E^{k_{\mu_0}}F_{k_{\mu_0}}^\gamma,
E^{k_{\mu_1}}F_{k_{\mu_1}}^\gamma,\ldots,
E^{k_{\mu_{2^d-1}}}F_{k_{\mu_{2^d-1}}}^\gamma\bigr)\\
&\qquad=
\bigl(\sigma_A(\gamma^{\varepsilon_0}),\ldots,
\sigma_A(\gamma^{\varepsilon_{2^d-1}})\bigr)M^{-1}.
\end{aligned}
\]
In particular, using the computation of $F_{k_{\mu_0}}^\gamma$ in Lemma~\ref{lem:leading-coefficient}, we see that for such a $k$, we can always write $E^k$
as linear combinations of images of skein elements with coefficients in the $Q$ part of $A^{0}_\xi(\Gamma)$. We conclude this as the following lemma.

\begin{lemma}\label{lem:linearcomb_simplecycle}
In $\mathcal A^{0}_\xi(\Gamma)$, for such kind of $E^k$, it can always be written as
a linear combination of the image of skein elements with coefficients only consisting of
$Q$-variables.
\end{lemma}

Denote
\[
\begin{aligned}
C&=Z\bigl(\C[E^{\vec k}Q^{\vec\ell}\mid\vec k\in\Lambda,\ \vec\ell\in L_Q]\bigr)\\
 &=\C[E^{p\vec k}Q^{p\vec\ell}\mid\vec k\in\Lambda,\ \vec\ell\in L_Q].
\end{aligned}
\]
Then we take
\[
\begin{aligned}
C'={}&\C[E^{p\vec k}Q^{p\vec\ell}\mid\vec k\in\Lambda,\ \vec\ell\in L_Q]\\
 &\quad[(Q_i^{2p}-Q_i^{-2p})^{-1}_{i=1,\ldots,n},\
 \sigma_\xi(\Delta(a,b,c))^{-1},\ \text{for all pairs of pants}].
\end{aligned}
\]
Denote
\[
\mathcal A^{0\prime}_\xi(\Gamma)
 =\mathcal A^0_\xi(\Gamma)\otimes_{Z(\mathcal A^0_\xi(\Gamma))}C'.
\]

This localization makes the denominators in the recovery formulas before invertible.

% Transcribed from "CamScanner+30-10-2026+22.45.pdf", page 2.
\begin{lemma}\label{lem:q-square-recovery}
For $e\in\mathcal E$, let $T_n$ be the $n$-th Chebyshev polynomial,
and denote by $\alpha_e$ the image of the curve $\alpha_e$ under
$\sigma_\xi$. We have
\[
\begin{aligned}
Q_e^2
 &=-\xi^{-2}\frac{Q_e^{2p}\alpha_e+T_{p-1}(\alpha_e)}
                       {Q_e^{2p}-Q_e^{-2p}},\\
Q_e^{-2}
 &=\xi^2\frac{Q_e^{-2p}\alpha_e+T_{p-1}(\alpha_e)}
                    {Q_e^{2p}-Q_e^{-2p}}.
\end{aligned}
\]
\end{lemma}
\begin{proof}
Using the property that $T_n(z+z^{-1})=z^n+z^{-n}$ and
\[
\sigma_\xi(\alpha_e)=-(\xi^2Q_e^2+\xi^{-2}Q_e^{-2}),
\]
we have
\[
\begin{aligned}
&-\xi^{-2}\frac{Q_e^{2p}\alpha_e+T_{p-1}(\alpha_e)}
                    {Q_e^{2p}-Q_e^{-2p}}\\
&\qquad=-\xi^{-2}
\frac{Q_e^{2p}(-\xi^2Q_e^2-\xi^{-2}Q_e^{-2})
      +\xi^{2(p-1)}Q_e^{2(p-1)}
      +\xi^{-2(p-1)}Q_e^{-2(p-1)}}
     {Q_e^{2p}-Q_e^{-2p}}\\
&\qquad=Q_e^2.
\end{aligned}
\]
The proof for $Q_e^{-2}$ is similar.
\end{proof}

For the morphism $\sigma_\xi$, we have the following property.

\begin{lemma}\label{lem:center-image}
The image of $Z(S_\xi(\Sigma))$ under $\sigma_\xi$ is still in the center
$Z(\mathcal A_\xi^0(\Gamma))$.
\end{lemma}

\begin{proof}
% Transcribed from "CamScanner+30-10-2026+09.59.pdf", pages 3--4.
Since $\mathcal A_\xi^0(\Gamma)$ has no zero divisors, it embeds in the
localization $\mathcal A_\xi^{0\prime}(\Gamma)$. Without loss of
generality, we only need to show that
\[
\sigma_\xi\bigl(Z(S_\xi(\Sigma))\bigr)
\subseteq Z\bigl(\mathcal A_\xi^{0\prime}(\Gamma)\bigr).
\]
Because $\mathcal A_\xi^{0\prime}(\Gamma)$ is generated by these
$Q^{\vec\ell}$ and $E^{\vec k}$, we will check that, for any
$x\in Z(S_\xi(\Sigma))$, $\sigma_\xi(x)$ commutes with
$Q^{\vec\ell}$ and $E^{\vec k}$.

For $Q^L_Q$, since the lattice $L_Q$ is generated by $pL_Q$ and
$2\Z^{\mathcal E}$, and elements of the form $Q^{p\vec\ell}$ are in
the center of $\mathcal A_\xi^{0\prime}(\Gamma)$, we only need to
verify that $\sigma_\xi(x)$ commutes with $Q_e^2$ for every
$e\in\mathcal E$. By Lemma~\ref{lem:q-square-recovery},
\[
Q_e^2=-\xi^{-2}
\frac{Q_e^{2p}\alpha_e+T_{p-1}(\alpha_e)}
     {Q_e^{2p}-Q_e^{-2p}},
\]
and $\sigma_\xi(x)$ commutes with everything on the right-hand side,
so it commutes with $Q_e^2$.

For the $E^\Lambda$ terms, using the explicit expressions in
Lemmas~\ref{lem:local-one-cycle-recovery} and~\ref{lem:local-separating-recovery}
for $E_e^{\pm1}$ for a loop edge $e$ and $E_c^{\pm2}$ for a non-loop
edge $c$, they can be written as combinations of elements commuting
with $\sigma_\xi(x)$, so they commute with $\sigma_\xi(x)$.
For $E^{\vec k}$, with $\vec k\in\Lambda$ and $k_e\in\{0,1\}$,
by Lemmas~\ref{lem:leading-coefficient} and~\ref{lem:extremal-dehn-twist} and the
expressions following them, it can be expressed as a linear combination
of images of skein elements with coefficients that are rational
functions of $Q$, so it also commutes with $\sigma_\xi(x)$.

These $E_e^{\pm1}$, $E_c^{\pm2}$ and $E^{\vec k}$ generate $E^\Lambda$,
so $\sigma_\xi(x)$ commutes with $E^\Lambda$.
\end{proof}

The above localization of $\mathcal A^0_\xi(\Gamma)$ can also be interpreted as a localization of the center, thanks to Lemma~\ref{lem:cyclic-product}.

Recall that we have defined the localisation 
\[
\begin{aligned}
C'={}&\C[E^{p\vec k}Q^{p\vec\ell}\mid\vec k\in\Lambda,\ \vec\ell\in L_Q]\\
 &\quad[(Q_i^{2p}-Q_i^{-2p})^{-1}_{i=1,\ldots,n},\
 \sigma_\xi(\Delta(a,b,c))^{-1},\ \text{for all pairs of pants}].
\end{aligned}
\]
before, and another localisation $A^{0\prime}_\xi(\Gamma)$, defined by 

\[
\mathcal A^{0\prime}_\xi(\Gamma)
 =\mathcal A^0_\xi(\Gamma)\otimes_{Z(\mathcal A^0_\xi(\Gamma))}C'.
\]

The restriction of $\sigma_\xi$ to the center makes $C'$ a $Z'$-algebra.
In Theorem~\ref{thm:central-base-change2} we will prove that the induced map
\[\begingroup
 S'_\xi(\Sigma)\otimes_{Z',\,\sigma_\xi|_{Z'}} C'
 \longrightarrow\mathcal A^{0\prime}_\xi(\Gamma)
\endgroup\]
is an isomorphism.

\section{the restriction of \texorpdfstring{$\sigma_\xi$}{sigma xi} to the center.}
\label{sec:identification-on-center}
The centers of $S'_\xi(\Sigma)$ and $\mathcal A^{0'}_\xi(\Gamma)$
can be identified with $S'_{-1}(\Sigma)$ and
$\mathcal A^{0'}_{-1}(\Gamma)$ respectively.
Thus aside from
$\sigma_\xi|_{Z(S'_\xi(\Sigma))}$,
we also have $\sigma_{-1}$ naturally defined on the center. In this section, we will show
that these maps are compatible.
\begin{theorem}\label{thm:chebyshev-frobenius}
With notations as before, the following diagram commutes.
\[
\begin{array}{ccc}
S'_{-1}(\Sigma)&\xrightarrow{\sigma_{-1}}&\mathcal A^{0'}_{-1}(\Gamma)\\
{\scriptstyle\operatorname{Ch}_p}\downarrow&&\downarrow{\scriptstyle\operatorname{Fr}_p}\\
S'_\xi(\Sigma)&\xrightarrow{\sigma_\xi}&\mathcal A^{0'}_\xi(\Gamma).
\end{array}
\]
\end{theorem}

% Manuscript page 13
Our strategy of proof is to extend $\sigma_\xi\circ\operatorname{Ch}_p$
to $\mathcal A^{0'}_{-1}(\Gamma)$ via $\sigma_{-1}$.
Because the structure of $\mathcal A^{0'}_{-1}(\Gamma)$ is very simple,
we can then verify the commutativity for generators of
$\mathcal A^{0'}_{-1}(\Gamma)$.

Define
\[
\begin{aligned}
C_{\mathcal P}={}&\C[\alpha_e,e\in\mathcal E]
\bigl[(\alpha_e^2-4)^{-1},\Delta(a,b,c)^{-1}\\
&\qquad\text{with }a,b,c\text{ three edges adjacent to one vertex}\bigr]
\end{aligned}
\]
and
\[
R_{-1}=\C[q^{\vec\ell}\mid\vec\ell\in L_Q]
\bigl[(Q_i^2-Q_i^{-2})^{-1},
\sigma_{-1}(\Delta(a,b,c))^{-1}\bigr].
\]
Using $\sigma_{-1}|_{C_{\mathcal P}}$, we can define
$S'_{-1}(\Sigma)\otimes_{C_{\mathcal P}}R_{-1}$.
We have
\[
\sigma_\xi\circ\operatorname{Ch}_p\colon
S'_{-1}(\Sigma)\longrightarrow\mathcal A^{0'}_\xi(\Gamma)
\]
and
\[
\operatorname{Fr}_p\colon R_{-1}\longrightarrow\mathcal A^{0'}_\xi(\Gamma).
\]
Moreover, on $C_{\mathcal P}$, $\sigma_\xi\circ\operatorname{Ch}_p
=\operatorname{Fr}_p\circ\sigma_{-1}$ holds.
This can be easily verified for each $\alpha_e$,
\[
\sigma_\xi\circ\operatorname{Ch}_p(\alpha_e)
=\operatorname{Fr}_p\circ\sigma_{-1}(\alpha_e)
=-Q_e^{2p}-Q_e^{-2p}.
\]
This follows from the Chebyshev identity
\[
T_p(z+z^{-1})=z^p+z^{-p}.
\]
Since they are compatible on $C_{\mathcal P}$, we can define
\[
\alpha\colon S'_{-1}(\Sigma)\otimes_{C_{\mathcal P}}R_{-1}
\longrightarrow\mathcal A^{0'}_\xi(\Gamma).
\]
On the other hand, we have
$\sigma_{-1}\colon S'_{-1}(\Sigma)\to\mathcal A^{0'}_{-1}(\Gamma)$,
thus we can define
\[
\mu\colon S'_{-1}(\Sigma)\otimes_{C_{\mathcal P}}R_{-1}
\longrightarrow\mathcal A^{0'}_{-1}(\Gamma).
\]
% Manuscript: CamScanner 31-10-2026 23.38, pages 1--2
\begin{lemma}\label{lem:spectral-etale}
The inclusion of algebras
\[
C_{\mathcal P}\longrightarrow R_{-1},
\qquad
\alpha_e\longmapsto-(Q_e^2+Q_e^{-2}),
\]
is \'etale, and the induced morphism
$\operatorname{Spec}R_{-1}\longrightarrow\operatorname{Spec}C_{\mathcal P}$
is surjective.
\end{lemma}
\begin{proof}
Consider the subring
\[
R'=\C[Q_e^{\pm2}\mid e\in\mathcal E]
\bigl[(Q_e^2-Q_e^{-2})^{-1},
      \sigma_{-1}(\Delta(a,b,c))^{-1}\bigr]
\]
of $R_{-1}$, with the same edge and pants indices as in the definition
of $R_{-1}$.
The inclusion $2\Z^{\mathcal E}\subset L_Q$ has finite index, so the
extension
$\C[Q^{2\Z^{\mathcal E}}]\subset\C[Q^L_Q]$
is finite \'etale: in bases given by Smith normal form, it is obtained
by adjoining square roots of invertible Laurent variables.
After the same localization, $R_{-1}$ is therefore finite \'etale over
$R'$. Since the composition of \'etale morphisms is still \'etale,
we only need to show that $R'$ is \'etale over $C_{\mathcal P}$.

We can write
\begin{equation}\tag{*}\label{eq:spectral-quadratic-presentation}
R'\cong C_{\mathcal P}[X_1,\ldots,X_n]/(f_1,\ldots,f_n),
\qquad n=|\mathcal E|,
\end{equation}
where $f_e=X_e^2+\alpha_eX_e+1$, with the isomorphism identifying
$X_e$ and $Q_e^2$.
Indeed, $X_e^{-1}=-X_e-\alpha_e$ in this quotient, and
$(X_e-X_e^{-1})^2=\alpha_e^2-4$, so the inverses in the definition
of $R'$ are already present.
Then the Jacobian determinant is
\[
\det\left(\frac{\partial f_i}{\partial X_j}\right)_{1\leq i,j\leq n}
=\prod_{i=1}^n\frac{\partial f_i}{\partial X_i}
=\prod_{i=1}^n(2X_i+\alpha_i).
\]
For each factor, in the ring $R'$,
\[
\begin{aligned}
(2X_e+\alpha_e)^2
 &=\alpha_e^2+4X_e\alpha_e+4X_e^2\\
 &=\alpha_e^2-4X_e(X_e+X_e^{-1})+4X_e^2\\
 &=\alpha_e^2-4.
\end{aligned}
\]
This is invertible in $C_{\mathcal P}$, so the Jacobian determinant
is invertible in $R'$. By the Jacobian criterion for \'etale
morphisms, $R'$ is \'etale over $C_{\mathcal P}$; see
\cite[Proposition~59.26.2(3), (5)]{Stacks}.

Also, by the monic presentation~\eqref{eq:spectral-quadratic-presentation},
$R'$ is an integral extension of $C_{\mathcal P}$.
Thus, by the lying-over theorem, the induced map
$\operatorname{Spec}R'\longrightarrow\operatorname{Spec}C_{\mathcal P}$
is surjective. But
$\operatorname{Spec}R_{-1}\longrightarrow\operatorname{Spec}R'$
is also surjective for the same reason, since $R_{-1}$ is integral
over $R'$. We conclude that
$\operatorname{Spec}R_{-1}\longrightarrow\operatorname{Spec}C_{\mathcal P}$
is \'etale and surjective.
\end{proof}

\begin{lemma}\label{lem:classical-base-change}
$\mu$ is an isomorphism.
\end{lemma}
\begin{proof}
Surjectivity. 
For the $Q$-part of $\mathcal A^{0'}_\xi(\Gamma)$, it is exactly $R_{-1}$. It is contained in the image of $\mu$
by construction.

It remains to prove the surjectivity for the $E$-part. We will do this by showing that sufficiently many elements
in $E^\Lambda$ are in the image by explicit calculations.
We start with two local configurations introduced in the previous section.

The first case is the one-cycle, which can be drawn as follows.
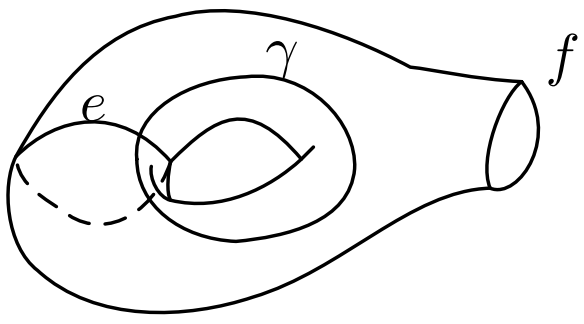
\begin{center}
\draftonecycle
\end{center}
In the localization above, we can solve for $E_e$ and $E_e^{-1}$,
and consequently for $E_e^2$ and $E_e^{-2}$, in terms of skein elements
and $Q$-variables. By~\cite[Proposition~3.4, equation~(6)]{DS22},
\[
\begin{aligned}
E_e
  &=-\bigl(t_e(\gamma)+A^{-1}\gamma Q_e^{-2}\bigr)
       A^{-1}U(A^2Q_e^2)^{-1},\\
E_e^{-1}
  &=\bigl(A^3\gamma Q_e^2+t_e(\gamma)\bigr)
       A^{-1}U(A^2Q_e^2)^{-1}F^{-1},
\end{aligned}
\]
with
\[
F=\frac{U(A^2Q_e^2Q_f)U(Q_e^2Q_f^{-1})}
          {U(A^2Q_e^2)U(Q_e^2)}.
\]
By Lemmas~\ref{lem:cyclic-product} and~\ref{lem:pant-elements}, all these inverses exist
in the corresponding localization. After specializing at $A=-1$, the
right-hand sides are in the image of $\mu$: the curves, viewed as elements
of $\operatorname{Im}\sigma_{-1}$, and these expressions in the
$Q$-variables are in the image. Thus $E_e$ and $E_e^{-1}$, and in
particular $E_e^2$ and $E_e^{-2}$, are in the image.

The second case is an edge joining distinct vertices. By
Lemma~\ref{lem:local-separating-recovery}, we have
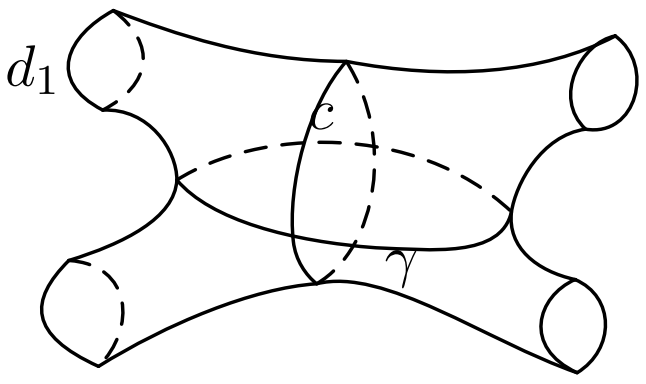
\begin{center}
\begin{tikzpicture}[x=.014cm,y=-.014cm,line width=.65pt,
  line cap=round,line join=round,baseline=(current bounding box.center)]
  % The four-holed sphere as a thickened separating edge.
  \draw (88,10)
    .. controls (117,21) and (154,34) .. (198,34)
    .. controls (245,43) and (291,40) .. (325,22);
  \draw (83,57)
    .. controls (105,56) and (118,76) .. (118,90)
    .. controls (117,108) and (93,120) .. (67,128);
  \draw (311,66)
    .. controls (290,69) and (278,92) .. (276,105)
    .. controls (274,122) and (288,133) .. (306,137);
  \draw (81,178)
    .. controls (113,158) and (154,141) .. (184,139)
    .. controls (216,131) and (264,166) .. (307,181);
  % Left-hand openings: their rear sides are hidden.
  \draw (88,10) .. controls (66,22) and (56,43) .. (83,57);
  \draw[dash pattern=on 4pt off 3pt]
    (88,10) .. controls (109,26) and (106,45) .. (83,57);
  \draw (67,128) .. controls (48,147) and (48,163) .. (81,178);
  \draw[dash pattern=on 4pt off 3pt]
    (67,128) .. controls (97,130) and (99,160) .. (81,178);
  % Right-hand openings remain visible.
  \draw (325,22)
    .. controls (309,25) and (295,51) .. (311,66)
    .. controls (335,70) and (344,36) .. (325,22);
  \draw (306,137)
    .. controls (288,145) and (281,169) .. (307,181)
    .. controls (325,170) and (325,145) .. (306,137);
  % Meridian e, front and rear.
  \draw (198,34)
    .. controls (180,54) and (170,93) .. (173,119)
    .. controls (174,128) and (179,135) .. (184,139);
  \draw[dash pattern=on 4pt off 3pt] (184,139)
    .. controls (213,122) and (221,70) .. (198,34);
  % Gamma: the upper arc passes behind the separating tube.
  \draw[dash pattern=on 4pt off 3pt] (118,90)
    .. controls (156,66) and (230,62) .. (276,105);
  \draw (276,105)
    .. controls (271,127) and (238,123) .. (212,122)
    .. controls (172,119) and (134,109) .. (118,90);
  \node[inner sep=1pt] at (50,38) {$d_1$};
  \node[inner sep=1pt] at (186,60) {$c$};
  \node[inner sep=1pt] at (224,132) {$\gamma$};
\end{tikzpicture}
\end{center}

\[
\begin{aligned}
E_c^2
  &=-\left[\gamma Q_c^{-2}+\tau
       -\frac{A^{-2}\delta_1Q_c^{-2}-A^2\delta_2}{U(A^4Q_c^2)}\right]\\
  &\qquad\times A^{-2}U(A^2Q_c^2)^{-1}G_2^{-1},\\[3pt]
E_c^{-2}
  &=\left[\gamma A^2Q_c^2+A^{-2}\tau
       +\frac{\delta_1Q_c^2-\delta_2}{U(Q_c^2)}\right]\\
  &\qquad\times U(A^2Q_c^2)^{-1}G_{-2}^{-1},
\end{aligned}
\]
For the same reason as before, after specializing at $A=-1$,
$E_c^2$ and $E_c^{-2}$ are in the image.

These two types of elements generate, under multiplication,
a subgroup of $E^\Lambda$ containing $E^{2\Z^{\mathcal E}}$.
Thus it only remains to verify that the elements of the form
\[
E^{\vec k},\qquad k_e\in\{0,1\},\quad k\in\Lambda,
\]
are in the image.

% Manuscript page 14
But by Lemma~\ref{lem:linearcomb_simplecycle}, this element $E^k$ can also be expressed in terms of elements in the image.
Thus we have proved $E^{\vec k}\in\operatorname{Im}(\mu)$ for
$\vec k\in\Lambda$ and all entries $0$ or $1$.
Combine this with the result $E^{2\Z^{\mathcal E}}\subseteq\operatorname{Im}\mu$,
we have proved that $E^\Lambda\subseteq\operatorname{Im}\mu$.

% Manuscript: CamScanner 31-10-2026 23.38, pages 2--3
For the injectivity of $\mu$, we will show that it induces a
surjective map
\[
\operatorname{Spec}\bigl(\mathcal A^{0'}_{-1}(\Gamma)\bigr)
\longrightarrow
\operatorname{Spec}\bigl(S'_{-1}(\Sigma)
                 \otimes_{C_{\mathcal P}}R_{-1}\bigr).
\]
By~\cite[Theorem~2]{PS19}, $S_{-1}(\Sigma)$ is reduced, so after
localization $S'_{-1}(\Sigma)$ is also reduced.
Since $S'_{-1}(\Sigma)\otimes_{C_{\mathcal P}}R_{-1}$ is obtained
by base change from the \'etale morphism
$C_{\mathcal P}\longrightarrow R_{-1}$ of
Lemma~\ref{lem:spectral-etale}, it is also reduced by
\cite[Proposition~59.26.2(4), (8)]{Stacks}.
Denote
\[
X=\operatorname{Spec}\bigl(S'_{-1}(\Sigma)
                   \otimes_{C_{\mathcal P}}R_{-1}\bigr),
\qquad
Y=\operatorname{Spec}\bigl(\mathcal A^{0'}_{-1}(\Gamma)\bigr).
\]

For any closed point $q\in\operatorname{Spec}R_{-1}$, let
$p\in\operatorname{Spec}C_{\mathcal P}$ be its image.
The point $p$ is closed, and their residue fields are both $\C$.
Then $\mu$ also induces a morphism between the coordinate rings
of the fibers over $q$, which is still surjective:
\[
S'_{-1}(\Sigma)\otimes_{C_{\mathcal P}}R_{-1}
             \otimes_{R_{-1}}\C_q
\twoheadrightarrow
\mathcal A^{0'}_{-1}(\Gamma)\otimes_{R_{-1}}\C_q,
\]
where $\C_q=R_{-1}/\mathfrak m_q$, with $\mathfrak m_q$ the maximal
ideal corresponding to $q$.
Here, by the definition of $\mathcal A^{0'}_{-1}(\Gamma)$,
\[
\mathcal A^{0'}_{-1}(\Gamma)\otimes_{R_{-1}}\C_q
\cong\C[E^\Lambda],
\]
and
\[
S'_{-1}(\Sigma)\otimes_{C_{\mathcal P}}R_{-1}
             \otimes_{R_{-1}}\C_q
\cong S'_{-1}(\Sigma)\otimes_{C_{\mathcal P}}\C_p.
\]
The spectrum of the latter ring is the fiber of the character
variety over the point $p$ of the base
$\operatorname{Spec}C_{\mathcal P}$.

The surjectivity at the algebra level implies that, for
\[
\begin{aligned}
Y_q
 &=\operatorname{Spec}\bigl(
      \mathcal A^{0'}_{-1}(\Gamma)\otimes_{R_{-1}}\C_q\bigr)
   \cong\operatorname{Spec}\bigl(\C[E^\Lambda]\bigr)
   \cong(\C^\times)^n,\\
X_p
 &=\operatorname{Spec}\bigl(
      S'_{-1}(\Sigma)\otimes_{C_{\mathcal P}}\C_p\bigr),
\end{aligned}
\]
where $n=|\mathcal E|=\operatorname{rank}\Lambda$, we have a closed
embedding $Y_q\hookrightarrow X_p$.
For all representations giving characters in the fiber $X_p$,
the nondegeneracy conditions imposed by the localization used in
$C_{\mathcal P}$ hold:
\[
\begin{aligned}
\bigl(\operatorname{tr}\rho(\alpha_e)\bigr)^2-4&\ne0
&&\text{for every }e\in\mathcal E,\\
\sum_{i=1}^3\bigl(\operatorname{tr}\rho(\alpha_{e_i})\bigr)^2
-\prod_{i=1}^3\operatorname{tr}\rho(\alpha_{e_i})-4&\ne0
&&\text{for every pair of pants}.
\end{aligned}
\]
In the second line, $\alpha_{e_1},\alpha_{e_2},\alpha_{e_3}$
are the three boundary curves of that pair of pants.
These conditions make $X_p$ a perfect fiber in the sense of
\cite[Definition~3.1 and Lemma~3.3]{Whang20}.
Thus, by~\cite[Proposition~4.3]{Whang20}, there is a morphism
\[
(\C^\times)^n\longrightarrow X_p
\]
which is surjective on all closed points.
Since the source is irreducible, the underlying topological space
of $X_p$ is irreducible and $\dim X_p\leq n$.
Notice that $Y_q$ is a closed subvariety of $X_p$ of dimension $n$.
Consequently, $\dim X_p=n$, and the embedding $Y_q\hookrightarrow X_p$
identifies their underlying topological spaces:
\[
|Y_q|=|X_p|.
\]

This fiberwise argument implies that
$\operatorname{Spec}(\mu)\colon Y\longrightarrow X$ is surjective
on all closed points: every closed point of $X$ lies over a closed
point $q$ of $\operatorname{Spec}R_{-1}$, and the argument applies
to every such $q$.
Thus $\ker\mu$ is contained in every maximal ideal of
$S'_{-1}(\Sigma)\otimes_{C_{\mathcal P}}R_{-1}$.
Since this is a finitely generated $\C$-algebra, the Nullstellensatz
implies that $\ker\mu$ is contained in its nilradical, which is zero
because the algebra is reduced. Hence $\mu$ is injective.
\end{proof}

Using $\mu$, we define the homomorphism
$\Phi=\alpha\circ\mu^{-1}$ from
$\mathcal A^{0'}_{-1}(\Gamma)$ to $\mathcal A^{0'}_\xi(\Gamma)$.
If we can show $\Phi=\operatorname{Fr}_p$, then we can deduce the commutative diagram.
We will verify the identity on all the generators
$Q^{\vec\ell}$ and $E^{\vec k}$.
For $\Phi=\operatorname{Fr}_p$ on $Q^{\vec\ell}$,
this follows directly from the definition of $\alpha$.
Now we begin to show they are equal for these $E^{\vec k}$,
$\vec k\in\Lambda$.

% Manuscript page 15
Let \(R'_\xi\) be the subring of \(C'\) generated by these \(Q^{p\ell}\)
for \(\ell\in L_Q\) and the inverses of all the central denominators
used in the definition of \(C'\). The maps defining \(\alpha\) both take values
in \(C'\) by Lemma~\ref{lem:center-image}. Since $E^k$ is invertible,
the image \(\Phi(E^k)\) is a unit in the commutative algebra
\(C'=R'_\xi[E^{p\Lambda}]\). In the lexicographic order, the greatest
and least exponents add under multiplication, because \(R'_\xi\)
is a domain. Applying this to a unit and its inverse shows that each
has a single exponent. Thus
\[\begingroup
   \Phi(E^k)=E^{\chi(k)}a_k,\qquad
   \chi(k)\in p\Lambda,\qquad a_k\in(R'_\xi)^\times .
\endgroup\]
% Transcription note: The degree-map glyph in $\chi(\vec k)$ is read as $\chi$; manuscript page 15.
We now begin to determine the $\chi(\vec k)$.
For this we need the compatibility of $\Phi$ with the Dehn twist.

\begin{lemma}\label{lem:dehn-twist-extension}
For $e\in\mathcal E$, let $\alpha_e$ be the corresponding curve in the pants decomposition.
For a multicurve $\gamma$, denote by $t_{\alpha_e}\gamma$ the full positive
Dehn twist of $\gamma$ along $\alpha_e$.
Then it acts naturally on the skein algebra as an algebra automorphism.
It can be extended to $D_{e,A}$, an algebra automorphism of
$\mathcal A_A^0(\Gamma)$, in a way compatible with $\sigma_A$, that is,
\[
D_{e,A}\circ\sigma_A=\sigma_A\circ t_{\alpha_e},
\]
with $D_{e,A}$ defined by
\[
D_{e,A}(Q^{\vec\ell})=Q^{\vec\ell},
\qquad
D_{e,A}(E^{\vec k})=(-1)^{k_e}A^{k_e^2+2k_e}E^{\vec k}Q_e^{2k_e}.
\]
\end{lemma}
\begin{proof}
% Statement and proof transcribed from "CamScanner+29-10-2026+16.04.pdf".
Since $\alpha_e$ bounds a meridian disc in the handlebody, the Dehn twist
$t_{\alpha_e}$ extends to a diffeomorphism of the handlebody, which we
denote by $\widetilde t_{\alpha_e}$.

The embedding $\sigma_A(\gamma)$ is defined using the action of the curve
operator on the skein module of the handlebody. But on the handlebody,
we have, for every coloured trivalent graph $\varphi_c$,
\begin{equation}\tag{*}\label{eq:dehn-twist-naturality}
\widetilde t_{\alpha_e}\bigl(T^\gamma\varphi_c\bigr)
=T^{t_{\alpha_e}\gamma}\bigl(\widetilde t_{\alpha_e}\varphi_c\bigr),
\end{equation}
and, using the property of Jones--Wenzl projectors, we always have
\[
\widetilde t_{\alpha_e}\varphi_c=\theta_{c_e}\varphi_c,
\]
where the scalar $\theta_k$ is defined by
\[
\theta_k=(-1)^kA^{k(k+2)}.
\]
From formula~\eqref{eq:dehn-twist-naturality}, we know that
\[
T^{t_{\alpha_e}\gamma}
=\widetilde t_{\alpha_e}T^\gamma\widetilde t_{\alpha_e}^{-1}.
\]
Thus, using, for a generic colouring $c$,
\[
T^\gamma\varphi_c
=\sum_kF_k^\gamma(A^{c_1},\ldots,A^{c_n})\varphi_{c+k},
\]
we obtain
\[
\begin{aligned}
T^{t_{\alpha_e}\gamma}\varphi_c
&=\widetilde t_{\alpha_e}
  \bigl(T^\gamma\widetilde t_{\alpha_e}^{-1}\varphi_c\bigr)\\
&=\widetilde t_{\alpha_e}
  \bigl(T^\gamma(\theta_{c_e}^{-1}\varphi_c)\bigr)\\
&=\sum_k\widetilde t_{\alpha_e}
  \bigl(\theta_{c_e}^{-1}F_k^\gamma(A^{c_1},\ldots,A^{c_n})
  \varphi_{c+k}\bigr)\\
&=\sum_k\theta_{c_e+k_e}\theta_{c_e}^{-1}
  F_k^\gamma(A^{c_1},\ldots,A^{c_n})\varphi_{c+k},
\end{aligned}
\]
where
\[
\theta_{c_e+k_e}\theta_{c_e}^{-1}
=(-1)^{k_e}A^{k_e(k_e+2)}(A^{c_e})^{2k_e}.
\]
Thus, by the definition of $\sigma_A$, we conclude that
\[
F_k^{t_{\alpha_e}\gamma}(A,Q_1,\ldots,Q_n)
=(-1)^{k_e}A^{k_e(k_e+2)}Q_e^{2k_e}
 F_k^\gamma(A,Q_1,\ldots,Q_n),
\]
and the expression for $\sigma_A(t_{\alpha_e}\gamma)$ is
\[
\begin{aligned}
\sigma_A(t_{\alpha_e}\gamma)
&=\sum_k(-1)^{k_e}A^{k_e(k_e+2)}E^kQ_e^{2k_e}
  F_k^\gamma(A,Q_1,\ldots,Q_n)\\
&=D_{e,A}\left(\sum_kE^kF_k^\gamma(A,Q_1,\ldots,Q_n)\right)\\
&=D_{e,A}\bigl(\sigma_A(\gamma)\bigr),
\end{aligned}
\]
concluding the proof of the lemma.
\end{proof}
With this lemma, and our definition of $\Phi$ as $\alpha\circ\mu^{-1}$,
we obtain the following relation. For every simple closed curve $\gamma$,
\[
\begin{aligned}
\Phi\bigl(D_{e,-1}(\sigma_{-1}(\gamma))\bigr)
&=\Phi\bigl(\sigma_{-1}(t_{\alpha_e}\gamma)\bigr)\\
&=\alpha\circ\mu^{-1}\circ\sigma_{-1}(t_{\alpha_e}\gamma)\\
&=\sigma_\xi\bigl(T_p(t_{\alpha_e}\gamma)\bigr)\\
&=\sigma_\xi\bigl(t_{\alpha_e}T_p(\gamma)\bigr)\\
&=D_{e,\xi}\sigma_\xi\bigl(T_p(\gamma)\bigr)\\
&=D_{e,\xi}\circ\Phi\bigl(\sigma_{-1}(\gamma)\bigr).
\end{aligned}
\]

% Manuscript page 16
Also, both $D_{e,-1}$ and $D_{e,\xi}$ fix the $Q$-variables.
As the image of the skein algebra and the coefficient ring generate the
localized torus by Lemma~\ref{lem:classical-base-change}, we have obtained
\[
\Phi\circ D_{e,-1}=D_{e,\xi}\circ\Phi.
\]
Applying this to $E^{\vec k}$,
\[
\begin{aligned}
\Phi\circ D_{e,-1}(E^{\vec k})
&=\Phi\bigl((-1)^{k_e}(-1)^{k_e^2+2k_e}E^{\vec k}Q_e^{2k_e}\bigr)\\
&={E^{\chi(\vec k)}}a_{\vec k}Q_e^{2pk_e}.
\end{aligned}
\]
% Transcription uncertainty: the exponent on this E is overwritten in the scan.
\[
\begin{aligned}
D_{e,\xi}\circ\Phi(E^{\vec k})
&=D_{e,\xi}\bigl({E^{\chi(\vec k)}}a_{\vec k}\bigr)\\
&=(-1)^{\chi(\vec k)_e}
  \xi^{\chi(\vec k)_e^2+2\chi(\vec k)_e}
  E^{\chi(\vec k)}Q_e^{2\chi(\vec k)_e}a_{\vec k}.
\end{aligned}
\]
By comparing two sides, we deduce the powers of $Q_e$ must be equal,
thus $\chi(\vec k)_e=p\cdot k_e$.
Since this works for all $e$, we know
\[
\chi(\vec k)=p\cdot\vec k.
\]
Due to $E^{p\vec k}$ is in the center, from
$\Phi(E^{\vec k_1+\vec k_2})=\Phi(E^{\vec k_1})\Phi(E^{\vec k_2})$
we deduce
\[
\begin{aligned}
E^{p(\vec k_1+\vec k_2)}a_{\vec k_1+\vec k_2}
&=E^{p\vec k_1}a_{\vec k_1}E^{p\vec k_2}a_{\vec k_2}\\
&=E^{p(\vec k_1+\vec k_2)}a_{\vec k_1}a_{\vec k_2}.
\end{aligned}
\]
Thus \(k\mapsto a_k\) is a homomorphism
\(\Lambda\to(R'_\xi)^\times\).
For concluding $\Phi=\operatorname{Fr}_p$, we only need to show
$a_{\vec k}=1$ for every $\vec k\in\Lambda$.

Since
\[
\Phi(\sigma_{-1}(\gamma))
=\sigma_\xi\circ\operatorname{Ch}_p(\gamma)
=T_p(\sigma_\xi(\gamma)),
\]
we can take $\gamma$ to be some simple curves to determine
$a_{\vec k}$.

% Manuscript page 17
For $\vec k\in\Lambda$, with $k_e=\{0,1\}$ for every $e\in\mathcal E$,
then as before we can find a multicurve $\gamma$ with
$i(\alpha_e,\gamma)=k_e$, and its twist parameters are all zeros. 
Up to replacing $\gamma$ by one of its connected component, and modifier correspondingly $k$, 
we may suppose that $\gamma$ is a simple closed curve on the surface $\Sigma$.
Then
\[
\sigma_\xi(\gamma)
=\sum_{\mu\in I_\mu}E^{\vec k_\mu}
 F_{\vec k_\mu}^{\gamma}(\xi,Q_1,\ldots,Q_n).
\]
For $\mu_0=\{1,\ldots,1\}$, we have shown in Lemma~\ref{lem:leading-coefficient} that $F_{\vec k_{\mu_0}}^\gamma$ is of the form $\xi^m Q^l$.

This $T_p(\sigma_\xi(\gamma))$ is in the center, thus lying in the subalgebra
$\bigoplus E^{p\vec k}R_\xi$.
Because $p$ is odd, $T_p$ is a polynomial with only nonzero terms in odd
degrees. Thus we cannot have $E^0$ terms in $R_\xi$ in the expression of
$\sigma_\xi(\gamma)$.
So it must take the form
\[
T_p(\sigma_\xi(\gamma))
=\sum_{\mu\in I_\mu}
 \bigl(E^{\vec k_\mu}F_{\vec k_\mu}^{\gamma}(\xi,Q_1,\ldots,Q_n)\bigr)^p.
\]
% The additional p in the inner exponent is retained from the manuscript.
Thus
\[
\Phi(\sigma_{-1}(\gamma))
=\sum_{\mu\in I_\mu}
 \bigl(E^{\vec k_\mu}F_{\vec k_\mu}^{\gamma}(\xi,Q_1,\ldots,Q_n)\bigr)^p.
\]
But we also have $\Phi(E^{\vec k_\mu})=E^{p\vec k_\mu}a_{\vec k_\mu}$, thus
\[
\begin{aligned}
\Phi(\sigma_{-1}(\gamma))
&=\Phi\left(\sum_{\mu\in I_\mu}E^{\vec k_\mu}
 F_{\vec k_\mu}^{\gamma}(-1,Q_1,\ldots,Q_n)\right)\\
&=\sum_{\mu\in I_\mu}E^{p\vec k_\mu}a_{\vec k_\mu}
 F_{\vec k_\mu}^{\gamma}(-1,Q_1^p,\ldots,Q_n^p).
\end{aligned}
\]
By comparing the leading term corresponding to $\mu_0$, using
$F_{\vec k_{\mu_0}}^\gamma$ is just a Q-monomial, a straightforward computation gives $a_{\vec k}=1$.

% Transcribed from "CamScanner+30-10-2026+16.07.pdf", pages 1--2.
We then apply a similar comparison to two types of specific curves.
The first type is the curve $\gamma$ in the one-cycle case
(see the picture preceding Lemma~\ref{lem:local-one-cycle-expansion}).
Recall from the earlier computation that we have
\[
\sigma_A(\gamma)=E_e+E_e^{-1}F,
\]
with
\[
\begin{aligned}
F(A,Q_e,Q_f)
={}&U(A^2Q_e^2Q_f)U(Q_e^2Q_f^{-1})\\
&\quad\cdot U(A^2Q_e^2)^{-1}U(Q_e^2)^{-1}.
\end{aligned}
\]
Then, using the definition of $\Phi$,
\[
\begin{aligned}
\Phi\bigl(\sigma_{-1}(\gamma)\bigr)
&=\sigma_\xi\bigl(T_p(\gamma)\bigr)
 =T_p\bigl(\sigma_\xi(\gamma)\bigr)\\
&=T_p(E_e+E_e^{-1}F)\\
&=E_e^p+(E_e^{-1}F)^p.
\end{aligned}
\]
We obtain the last equality for the same reason as before, using the fact
that $T_p(\sigma_\xi(\gamma))$ is central. But we also have
$\Phi(E^{\vec k})=E^{p\vec k}a_{\vec k}$, thus
\[
\begin{aligned}
\Phi\bigl(\sigma_{-1}(\gamma)\bigr)
&=\Phi(E_e)+\Phi\bigl(E_e^{-1}F(-1,Q_e,Q_f)\bigr)\\
&=E_e^pa_{E_e}
  +E_e^{-p}a_{E_e^{-1}}F(-1,Q_e^p,Q_f^p).
\end{aligned}
\]
Comparing the coefficients of the $E_e^p$ term, we get $a_{E_e}=1$.
Since $a_{E_e^{-1}}=(a_{E_e})^{-1}$, it also equals $1$.

The second situation is the curve $\gamma$ in the edge-separating case.
Recall that, in this case, we have
(Lemma~\ref{lem:local-separating-expansion})
\[
\sigma_A(\gamma)=E_c^2G_2+G_0+E_c^{-2}G_{-2}.
\]
By the same argument,
\[
\Phi\bigl(\sigma_{-1}(\gamma)\bigr)
=(E_c^2G_2)^p+\cdots+(E_c^{-2}G_{-2})^p,
\]
and
\[
\begin{aligned}
\Phi\bigl(\sigma_{-1}(\gamma)\bigr)
={}&E_c^{2p}a_{E_c^2}G_2(-1,Q^p)+\cdots\\
&\quad+E_c^{-2p}a_{E_c^{-2}}G_{-2}(-1,Q^p).
\end{aligned}
\]
% The crossed-out degree-zero terms are represented by \cdots,
% as confirmed by the author.
By comparing the leading terms, in order to show $a_{E_c^2}=1$,
we only need to prove the following lemma.

\begin{lemma}\label{lem:separating-edge-norm}
At a primitive $2p$-th root of unity $\xi$, we have
\[
(E_c^2G_2)^p=E_c^{2p}G_2(-1,Q^p).
\]
\end{lemma}
\begin{proof}
Recall that the expression for $G_2$ is
\[
G_2=-U(Q_{d_1}Q_{d_4}Q_c^{-1})U(Q_{d_2}Q_{d_3}Q_c^{-1}).
\]
Using the commutation relations between the $E$- and $Q$-variables,
we have
\[
\begin{aligned}
(E_c^2G_2)^p
&=E_c^{2p}\prod_{j=0}^{p-1}
  G_2(\xi,Q_{d_1},Q_{d_2},Q_{d_3},Q_{d_4},\xi^{2j}Q_c)\\
&=(-1)^pE_c^{2p}\prod_{j=0}^{p-1}
  U(\xi^{-2j}Q_{d_1}Q_{d_4}Q_c^{-1})
  U(\xi^{-2j}Q_{d_2}Q_{d_3}Q_c^{-1})\\
&=-E_c^{2p}
  U(Q_{d_1}^pQ_{d_4}^pQ_c^{-p})
  U(Q_{d_2}^pQ_{d_3}^pQ_c^{-p})\\
&=E_c^{2p}G_2(-1,Q_{d_1}^p,\ldots,Q_{d_4}^p,Q_c^p).
\end{aligned}
\]
We used Lemma~\ref{lem:cyclic-product} in the computation.
\end{proof}

Thus we have concluded that $a_{E^{\vec k}}=1$ for $\vec k\in\Lambda$
with $k_e\in\{0,1\}$, that $a_{E_e}=1$ for loop edges $e$, and that
$a_{E_c^2}=1$ for non-loop edges $c$.
Since these elements generate the lattice $\Lambda$, we conclude that
$a_{E^{\vec k}}=1$ for all $\vec k\in\Lambda$.
Thus we have $\Phi=\operatorname{Fr}_p$, finishing the proof of the
commutativity
\[
\operatorname{Fr}_p\circ\sigma_{-1}
=\sigma_\xi\circ\operatorname{Ch}_p.
\]

\section{Base change to the localized quantum torus}
\label{sec:base-change}

In this section, we will prove the following isomorphism.

\begin{theorem}\label{thm:central-base-change2}
\[
S'_\xi(\Sigma)\otimes_{Z',\,\sigma_\xi|_{Z'}}C'
 \cong\mathcal A^{0\prime}_\xi(\Gamma).
\]
\end{theorem}

% Manuscript page 6
Before proving this, we start with several properties concerning this
\(\sigma_\xi|_{Z'}\).

\begin{lemma}\label{lem:etale-center}
\(\sigma_\xi|_{Z'}\colon Z'\longrightarrow C'\) is an étale morphism, with the induced map
\(\operatorname{Spec} C'\longrightarrow\operatorname{Spec} Z'\)
surjective.
\end{lemma}\begin{proof}
By Lemma~\ref{lem:classical-base-change}, the map
\[
\operatorname{Fr}_p\circ\mu\colon
S'_{-1}(\Sigma)\otimes_{C_{\mathcal P}}R_{-1}
\xrightarrow{\sim} C'
\]
is an isomorphism. Moreover,
Theorem~\ref{thm:chebyshev-frobenius} gives
\[
(\operatorname{Fr}_p\circ\mu)(s\otimes1)
=\sigma_\xi(\operatorname{Ch}_p(s))
\qquad\text{for every }s\in S'_{-1}(\Sigma).
\]
Thus, under this isomorphism and
$\operatorname{Ch}_p\colon S'_{-1}(\Sigma)\xrightarrow{\sim}Z'$,
the homomorphism $\sigma_\xi|_{Z'}$ identifies with
\[
S'_{-1}(\Sigma)\longrightarrow
S'_{-1}(\Sigma)\otimes_{C_{\mathcal P}}R_{-1},
\qquad s\longmapsto s\otimes1.
\]
This is the base change of
$C_{\mathcal P}\to R_{-1}$, which is étale by
Lemma~\ref{lem:spectral-etale}. Hence $\sigma_\xi|_{Z'}$
is étale. The induced morphism on spectra is also
surjective, since surjectivity is preserved under
base change.
\end{proof}

\begin{lemma}\label{lem:skein-torsion-free}
As a \(Z'\)-module, \(S'_\xi\) has no torsion.
\end{lemma}
\begin{proof}
By \cite[Theorem~2]{PS19}, $S_\xi(\Sigma)$ has no zero
divisors. Its central localization $S'_\xi(\Sigma)$
therefore also has no zero divisors.
Consequently, if $z\in Z'\setminus\{0\}$ and
$x\in S'_\xi(\Sigma)$ satisfy $zx=0$, then $x=0$.
Thus $S'_\xi(\Sigma)$ is torsion-free over $Z'$.
\end{proof}
Thus
\[
S_\xi\hookrightarrow S'_\xi\hookrightarrow
S'_\xi\otimes_{Z'}\operatorname{Frac} Z',
\]

Since \(C'\) is étale over \(Z'\), and \(C'\) has no zero divisor,
thus we know
\begin{lemma}\label{lem:base-change-torsion-free}
\(S'_\xi\otimes_{Z'} C'\), as a \(C'\)-module, has no torsion.
\end{lemma}
\begin{proof}
The rings $Z'$ and $C'$ are integral domains. By
Lemma~\ref{lem:etale-center}, the homomorphism
$Z'\to C'$ is étale, hence flat. Moreover,
$S'_\xi(\Sigma)$ is torsion-free over $Z'$ by
Lemma~\ref{lem:skein-torsion-free}.
Therefore, \cite[Lemma~15.22.4, Tag~0AXM]{Stacks}
implies that $S'_\xi(\Sigma)\otimes_{Z'}C'$
is torsion-free over $C'$.
\end{proof}

\begin{proof}[Proof of Theorem~\ref{thm:central-base-change2}]

Lemma~\ref{lem:base-change-torsion-free} gives
\[
S'_\xi\otimes_{Z'}C'\hookrightarrow
S'_\xi\otimes_{Z'}\operatorname{Frac}(C').
\]

% Manuscript page 7
By Frohman--L\^e--Kania-Bartoszy\'nska~\cite[Theorems~2.6 and~5.1]{FKBL19}, \(S_\xi\) is an Azumaya algebra
over a Zariski open set of the center, thus its generic fiber
\(S'_\xi\otimes_{Z'}\operatorname{Frac} Z'\) is a central simple algebra.
So does
\[
S'_\xi\otimes_{Z'}\operatorname{Frac} Z'
 \otimes_{\operatorname{Frac} Z'}\operatorname{Frac} C'
 = S'_\xi\otimes_{Z'}\operatorname{Frac} C'.
\]
Other side, the quantum torus is also an Azumaya algebra over its center,
so \(\mathcal A^{0'}_\xi(\Gamma)\otimes_{C'}\operatorname{Frac} C'\)
is also a central simple algebra.

We have already defined
\(\sigma_\xi\colon S'_\xi\longrightarrow\mathcal A^{0'}_\xi(\Gamma)\),
for \(C'\), it is already a subalgebra of \(\mathcal A^{0'}_\xi(\Gamma)\).
So we can define naturally
\[
\varphi\colon S'_\xi\otimes_{Z',\,\sigma_\xi|_{Z'}} C'
\longrightarrow\mathcal A^{0'}_\xi(\Gamma),
 \qquad s\otimes c\longmapsto\sigma_\xi(s)c.
\]
We will prove that \(\varphi\) is an isomorphism.

For injectivity, we use the generic fiber. Due to they are modules over
center without torsions, we have
\[
\begin{tikzcd}[column sep=large,row sep=large]
S'_\xi\otimes_{Z'} C' \arrow[r,"\varphi"] \arrow[d,hook]
& \mathcal A^{0'}_\xi(\Gamma) \arrow[d,hook] \\
S'_\xi\otimes_{Z'}\operatorname{Frac} C'
\arrow[r,"\varphi^{\mathrm{gen}}"]
& \mathcal A^{0'}_\xi(\Gamma)\otimes_{C'}\operatorname{Frac} C'
\end{tikzcd}
\]
To prove injectivity of \(\varphi\), we only need to check
\(\varphi^{\mathrm{gen}}\) is injective.
But both \(S'_\xi\otimes_{Z'}\operatorname{Frac} C'\) and
\(\mathcal A^{0'}_\xi(\Gamma)\otimes_{C'}\operatorname{Frac} C'\) are central simple algebras, and
\(\varphi^{\mathrm{gen}}\) is non-trivial by our construction, thus
\(\varphi^{\mathrm{gen}}\) is injective.

% Transcribed from "CamScanner+30-10-2026+22.45.pdf", pages 1--2.
For surjectivity, recall that $\mathcal A^{0'}_\xi(\Gamma)$ is the
localization of
\[
\begin{gathered}
\C[E^{\vec k}Q^{\vec\ell}\mid\vec k\in\Lambda,\ \vec\ell\in L_Q],\\
Q^{\vec\ell}E^{\vec k}
 =\xi^{\vec\ell\cdot\vec k}E^{\vec k}Q^{\vec\ell},
\end{gathered}
\]
obtained by adding the inverses of $U(Q_e^{2p})$ and
$\sigma_\xi(\Delta(e_1,e_2,e_3))$.
Both these elements are in the image and are already invertible in
$S'_\xi(\Sigma)\otimes_{Z'}C'$.
Thus, to prove surjectivity, we only need to show that all elements
of the form $Q^{\vec\ell}$ and $E^{\vec k}$ are in the image.

For elements of the form $Q^{\vec\ell}$, since the lattice $L_Q$ is
generated by $pL_Q$ and $2\Z^{\mathcal E}$, and $Q^{pL_Q}$ is in the
image by definition of the $C'$ factor, it remains to show that
all $Q_e^{\pm2}$ are in the image.
By Lemma~\ref{lem:q-square-recovery}, we have
\[
\begin{aligned}
Q_e^2
 &=-\xi^{-2}\frac{Q_e^{2p}\alpha_e+T_{p-1}(\alpha_e)}
                       {Q_e^{2p}-Q_e^{-2p}},\\
Q_e^{-2}
 &=\xi^2\frac{Q_e^{-2p}\alpha_e+T_{p-1}(\alpha_e)}
                    {Q_e^{2p}-Q_e^{-2p}}.
\end{aligned}
\]
All the terms on the right-hand side are already in the image.
This implies that all the terms $Q^{\vec\ell}$, $\vec\ell\in L_Q$,
are in the image.

For elements of the form $E^{\vec k}$, we also have that $\Lambda$
is generated by $p\Lambda$ and $2\Z^{\mathcal E}$.
All terms of the form $E^{p\vec k}$ are already in the image by
definition. Thus it only remains to show that the terms
$E_e^{\pm2}$ are in the image.

If $\alpha_e$ is a loop edge in the trivalent graph, then we use
the computation in Lemma~\ref{lem:local-one-cycle-recovery}.
Specializing at $A=\xi$, we get an expression for $E_e^{\pm1}$
in terms of elements in the image. Thus $E_e^{\pm1}$ are contained
in the image.

If $\alpha_c$ is a non-loop edge, then, using the computation in
Lemma~\ref{lem:local-separating-recovery}, for the same reason,
$E_c^{\pm2}$ are contained in the image.

Combining these together, we conclude that $\varphi$ is surjective,
thus finishing the proof that $\varphi$ is an isomorphism.
\end{proof}

\begin{corollary}\label{cor:specialized-injectivity}
The specialized homomorphism
\[
\sigma_\xi:S_\xi(\Sigma)\longrightarrow\mathcal A^0_\xi(\Gamma)
\]
is injective.
\end{corollary}

\begin{proof}
By Lemma~\ref{lem:etale-center}, the homomorphism
$Z'\to C'$ is étale and induces a surjection on spectra.
It is therefore faithfully flat, so the canonical map
\[
S'_\xi(\Sigma)\longrightarrow
S'_\xi(\Sigma)\otimes_{Z'}C',
\qquad s\longmapsto s\otimes1,
\]
is injective. Composing it with the isomorphism
$\varphi$ of Theorem~\ref{thm:central-base-change2}
gives the localized homomorphism
\[
\sigma'_\xi:S'_\xi(\Sigma)
\longrightarrow\mathcal A^{0'}_\xi(\Gamma),
\]
which is consequently injective.

Moreover, $S_\xi(\Sigma)$ is a domain
by~\cite[Theorem~2]{PS19}, so its localization map
$S_\xi(\Sigma)\to S'_\xi(\Sigma)$ is injective.
Thus the composite
\[
S_\xi(\Sigma)\longrightarrow S'_\xi(\Sigma)
\xrightarrow{\sigma'_\xi}\mathcal A^{0'}_\xi(\Gamma)
\]
is injective. Since this composite factors through
$\sigma_\xi$, the latter is injective.
\end{proof}

The preceding isomorphism also gives an extension of each irreducible
representation with classical shadow in \(U_{\mathcal P}\). The
additional choice is a lift of its central character to the finite
\'etale cover.
\begin{corollary}\label{cor:extension-of-representations}
Let
$\rho:S_\xi(\Sigma)\to\operatorname{End}_{\C}(V)$
be an irreducible finite-dimensional representation whose classical
shadow belongs to $U_{\mathcal P}$. Then there exists a representation
\[
\widetilde\rho:\mathcal A^0_\xi(\Gamma)
\longrightarrow\operatorname{End}_{\C}(V)
\]
such that $\widetilde\rho\circ\sigma_\xi=\rho$.
Moreover, $\widetilde\rho$ is irreducible.
\end{corollary}

\begin{proof}
By Schur's lemma, the center $Z$ acts through a character
$\chi_\rho:Z\to\C$.
Since the classical shadow of $\rho$ belongs to $U_{\mathcal P}$,
this character is nonzero on all the central elements inverted
in $Z'$. Consequently, $\rho$ and $\chi_\rho$ extend to
\[
\rho':S'_\xi(\Sigma)\longrightarrow\operatorname{End}_{\C}(V),
\qquad
\chi_\rho':Z'\longrightarrow\C.
\]

By Lemma~\ref{lem:etale-center}, the morphism
$\operatorname{Spec}C'\to\operatorname{Spec}Z'$ is étale and
surjective. Choosing a closed point in the fiber over $\chi_\rho'$
gives a character $\widetilde\chi:C'\to\C$ satisfying
\[
\widetilde\chi\circ\sigma_\xi|_{Z'}=\chi_\rho'.
\]
Here the residue field is $\C$, since the fiber is of finite type
over the algebraically closed field $\C$.

The formula
\[
\Psi:S'_\xi(\Sigma)\otimes_{Z'}C'
\longrightarrow\operatorname{End}_{\C}(V),
\qquad
\Psi(s\otimes c)=\widetilde\chi(c)\rho'(s),
\]
defines an algebra homomorphism. Indeed, the two actions agree
on $Z'$, since
\[
\rho'(z)=\chi_\rho'(z)\operatorname{Id}_V
=\widetilde\chi(\sigma_\xi(z))\operatorname{Id}_V
\qquad (z\in Z').
\]

Using the isomorphism $\varphi$ of
Theorem~\ref{thm:central-base-change2}, define
\[
\widetilde\rho'
=\Psi\circ\varphi^{-1}:
\mathcal A^{0'}_\xi(\Gamma)
\longrightarrow\operatorname{End}_{\C}(V).
\]
Its restriction $\widetilde\rho$ to $\mathcal A^0_\xi(\Gamma)$
satisfies
\[
\widetilde\rho(\sigma_\xi(s))
=\Psi(s\otimes1)
=\rho(s)
\qquad (s\in S_\xi(\Sigma)).
\]
Finally, every subspace invariant under $\widetilde\rho$
is invariant under $\rho$. Hence $\widetilde\rho$ is irreducible.
\end{proof}

For a fixed lift $\widetilde\chi$ of the central character,
the extension to $\mathcal A^{0'}_\xi(\Gamma)$ is unique:
under $\varphi$, its actions on the two factors
$S'_\xi(\Sigma)$ and $C'$ are prescribed by $\rho'$ and
$\widetilde\chi$, respectively.

%\clearpage
% LaSectionBrauer.pdf, p. 1
\section{The Brauer class of the skein algebra}
\label{sec:brauer-skein}

The isomorphism of Theorem~\ref{thm:central-base-change2} allows us
to compute the Brauer class of the skein algebra by pulling it back
to the torus. We will first show that this class has order exactly
$p$. We will then construct a single element in $K_2(\C(X(\Sigma)))$,
independent of the pants decomposition and of the root of unity,
whose reduction modulo $p$ will determine the Brauer class of the
skein algebra at roots of unity. This last step will be developed
in the following sections.

For a closed surface $\Sigma$ of genus $g\geq 2$, we have $n=3g-3$.
Using the same notation as in the previous sections, we have the
induced morphism
\[
 \operatorname{Spec}\sigma_{-1}\colon
 V_{\mathcal P}=\operatorname{Spec} C'
 \longrightarrow U_{\mathcal P}=\operatorname{Spec} Z'.
\]
The corresponding fields of fractions are
\[
 \begin{aligned}
 F&=\operatorname{Frac} Z'=\C(X(\Sigma)),\\
 K&=\operatorname{Frac} C'
 =\C(Q^{\vec\ell}E^{\vec k}\mid\vec\ell\in L_Q,\ \vec k\in\Lambda),
 \end{aligned}
\]
where $L_Q$ in the exponent lattice of Section~1.
We will also consider the field obtained from $K$ by adjoining
the variables $Q_i$ and $E_j$, which we will denote by
\[
 L=\C(Q_1,\ldots,Q_n,E_1,\ldots,E_n).
\]
We have the field inclusions
\[
 \begin{tikzcd}
 F\arrow[r,hook,"\sigma_{-1}"] & K\arrow[r,hook,"\iota"] & L.
 \end{tikzcd}
\]

\begin{lemma}\label{lem:br-cover}
The morphism $\operatorname{Spec}\sigma_{-1}$ is finite \'etale of
degree $2^m$ for some $m\in\Z_{>0}$, and the field extension $L/K$
is also of degree $2^{m'}$ for some $m'\in\Z_{>0}$. Pullback by
$\operatorname{Spec}\sigma_{-1}$ and restriction along $\iota$ are
injective on the subgroups of elements of odd order in the corresponding
Brauer groups. In particular, the subgroup of elements of odd order
in $\operatorname{Br}(U_{\mathcal P})$ injects into $\operatorname{Br}(K)$
and $\operatorname{Br}(L)$.
\end{lemma}

% LaSectionBrauer.pdf, p. 2
\begin{proof}
We have shown in Lemma~\ref{lem:etale-center} that
$\operatorname{Spec}\sigma_{-1}\colon V_{\mathcal P}\to U_{\mathcal P}$
is \'etale and that it is obtained by base change from the finite
\'etale extension $C_{\mathcal P}\subset R_{-1}$
(Lemmas~\ref{lem:spectral-etale} and~\ref{lem:classical-base-change}).
As in the proof of Lemma~\ref{lem:spectral-etale}, $R_{-1}$ is obtained
from $C_{\mathcal P}$ by first adjoining roots of
\[
 x_i^2+\alpha_i x_i+1=0
\]
and then adjoining square roots of units. Here the $\alpha_i$ represent
the curves of the pants decomposition $\mathcal P$ in $S_{-1}(\Sigma)$.
Thus $\operatorname{Spec}\sigma_{-1}$ is a finite \'etale map of degree
$2^m$ for some $m$.

For the extension $L/K$, using the fact that all the $Q_i^2$ and $E_j^2$
are in $K$, we conclude that $[L:K]=2^{m'}$ for some $m'$.

As an open subset of the algebraic torus, $V_{\mathcal P}$ is smooth.
Since $U_{\mathcal P}$ is open in the character variety and consists
of characters of irreducible representations, $U_{\mathcal P}$ is also
smooth~\cite[\S1.1]{br-KK}. Thus their Brauer groups inject into those
of their function fields~\cite[IV, Corollary~2.6]{br-Milne}.

For a finite extension of fields $K/F$, we have two maps
\[
 \begin{aligned}
 \operatorname{cor}_{K/F}&\colon\operatorname{Br}(K)\longrightarrow
 \operatorname{Br}(F),\\
 \operatorname{res}_{K/F}&\colon\operatorname{Br}(F)\longrightarrow
 \operatorname{Br}(K)
 \end{aligned}
\]
that satisfy
\[
 \operatorname{cor}_{K/F}\circ\operatorname{res}_{K/F}
 =[K:F]\operatorname{id}_{\operatorname{Br}(F)}
\]
by~\cite[Proposition~4.2.10 and \S4.4]{br-GS}.
Thus, since $[K:F]=2^m$, restriction is injective on the subgroup
of elements of odd order. The same argument applies to $L/K$.
Combining these results, we conclude that the subgroup of elements
of odd order in $\operatorname{Br}(U_{\mathcal P})$ injects into
$\operatorname{Br}(K)$ and $\operatorname{Br}(L)$.
\end{proof}

% LaSectionBrauer.pdf, p. 3
Since the skein algebra $S_\xi(\Sigma)$ is an Azumaya algebra over
the irreducible locus of the character variety~\cite[Theorem~1.2 and
Corollary~2.25]{br-KK}, its restriction to $U_{\mathcal P}$ is also
an Azumaya algebra. Denote by $[S'_\xi(\Sigma)]$ its Brauer class
in $\operatorname{Br}(U_{\mathcal P})$.

Since it is \'etale locally a bundle of matrix algebras
$M_{p^n}(\C)$ (see~\cite[(1)]{br-KK} and~\cite[Theorem~6.1]{br-FKL}),
we automatically have
\[
 p^n[S'_\xi(\Sigma)]=0\quad\text{in }\operatorname{Br}(U_{\mathcal P})
\]
by~\cite[IV, Proposition~2.7]{br-Milne}. In particular, it is an
element of odd order. By Lemma~\ref{lem:br-cover}, we can use the
injection of the odd-order subgroup into $\operatorname{Br}(K)$
to study this class.

In this paragraph, let $N$ be any positive integer. When the field
$F$ contains all $N$-th roots of unity, the Merkurjev--Suslin
theorem~\cite{br-MS} gives an isomorphism
\[
 K_2(F)/N\simeq\operatorname{Br}(F)[N].
\]
This isomorphism identifies $K_2(F)/NK_2(F)$ with the subgroup of
$N$-torsion elements in $\operatorname{Br}(F)$. It is not canonical.
It depends on the choice of a primitive $N$-th root of unity $\omega$.
After fixing this primitive $N$-th root of unity $\omega$, the
isomorphism is obtained by sending the Steinberg symbol $\{x,y\}$
to the Brauer class of the cyclic algebra $(x,y)_\omega$
\cite[\S2.5, Theorem~4.6.6 and Proposition~4.7.1]{br-GS}, defined by
\[
 (x,y)_\omega\mathrel{:=}
 F\langle X,Y\rangle/\langle X^N-x,\ Y^N-y,\ XY-\omega YX\rangle.
\]
Now we consider the field $K$. Since it contains $\C$, it contains
all roots of unity. Thus $\operatorname{Br}(K)[N]$ is described by
$K_2(K)/N$.

% LaSectionBrauer.pdf, p. 4
\begin{proposition}\label{prop:br-period}
The Brauer class $[S'_\xi(\Sigma)]\in\operatorname{Br}(U_{\mathcal P})$
has order $p$, and
\[
 (\operatorname{Spec}\sigma_{-1})^*[S'_\xi(\Sigma)]
 =[\mathcal A^{0\prime}_\xi(\Gamma)]\in\operatorname{Br}(V_{\mathcal P}).
\]
Fix the primitive $p$-th root of unity $\xi^4$. Then the class
$[\mathcal A^{0\prime}_\xi(\Gamma)]$ in
$\operatorname{Br}(V_{\mathcal P})\hookrightarrow\operatorname{Br}(K)$
is described by
\[
 \sum_{i=1}^{n}[(Q_i^2,E_i^2)_{\xi^4}],
\]
with $Q_i^2,E_i^2\in K$.
\end{proposition}

\begin{proof}
By Theorem~\ref{thm:central-base-change2}, we have shown that
\[
 (\operatorname{Spec}\sigma_{-1})^*S'_\xi(\Sigma)
 \cong\mathcal A^{0\prime}_\xi(\Gamma).
\]
By naturality, we have
\[
 (\operatorname{Spec}\sigma_{-1})^*[S'_\xi(\Sigma)]
 =[\mathcal A^{0\prime}_\xi(\Gamma)].
\]
We use $Q^{\vec\ell}$ and $E^{\vec k}$ to denote elements of $K$,
and $\widehat Q^{\vec\ell}$ and $\widehat E^{\vec k}$ to denote
elements of $\mathcal A^{0\prime}_\xi(\Gamma)$.
Write $x_i=Q_i^2$ and $y_i=E_i^2$. Then, by sending
\[
 X_i\longmapsto\widehat Q_i^2,\qquad
 Y_i\longmapsto\widehat E_i^2,
\]
The central identification by $\operatorname{Fr}_p$ gives
$\widehat Q_i^{2p}=x_i$ and $\widehat E_i^{2p}=y_i$ in the generic
fiber. The relation
$\widehat Q_i^2\widehat E_j^2
=\xi^{4\delta_{ij}}\widehat E_j^2\widehat Q_i^2$
therefore defines a unital homomorphism from the tensor product below.
It is injective because its source is simple. Both sides have
dimension $p^{2n}$ over $K$, by Theorem~\ref{thm:central-base-change2}
for the target. Thus we obtain an isomorphism
\[
 \bigotimes_{i=1}^{n}(x_i,y_i)_{\xi^4}
 \xrightarrow{\ \cong\ }\mathcal A^{0\prime}_\xi(\Gamma)\otimes_{C'}K.
\]
Thus we have
\[
 [\mathcal A^{0\prime}_\xi(\Gamma)]
 =\left[\bigotimes_{i=1}^n(x_i,y_i)_{\xi^4}\right]
 =\sum_{i=1}^n[(x_i,y_i)_{\xi^4}].
\]
Since $p^n[S'_\xi(\Sigma)]=0$ and the map
\[
 \operatorname{Br}(U_{\mathcal P})
 \xrightarrow{(\operatorname{Spec}\sigma_{-1})^*}
 \operatorname{Br}(V_{\mathcal P})\hookrightarrow\operatorname{Br}(K)
\]
is injective on the subgroup of elements of odd order, the
% LaSectionBrauer.pdf, p. 5
order of $[S'_\xi(\Sigma)]$ is given by the order of
\[
 \sum_{i=1}^n[(x_i,y_i)_{\xi^4}].
\]

It is clear that this element is a $p$-torsion, because each term in the sum is a $p$-torsion. 
To determine the order of the sum, restrict it to $L$.
Its corresponding class in $K_2(L)/p$ is
$4\sum_i\{Q_i,E_i\}$. By using the tame symbol, its residue
at $Q_1=0$ is the class of $E_1^{-4}$ in
$\kappa(Q_1)^\times/\kappa(Q_1)^{\times p}$.
If $r[S'_\xi(\Sigma)]=0$, then we must have $E_1^{-4r}$ is a $p$-th power in $L$.
But $E_1^{-4r}$ is a $p$-th power in $L$ if and only if $p\mid 4r$, hence $p\mid r$ since
$p$ is odd. This proves the assertion.
% Suggested justification for the order of the sum (scan, p. 5).
% The order of the individual summands alone does not determine it.
% To see that the sum itself has order $p$, restrict to $L$. Under the
% Merkurjev--Suslin isomorphism, its image corresponds to
% $4\sum_i\{Q_i,E_i\}$ in $K_2(L)/p$. By~\eqref{dec-tame-symbol},
% the tame symbol at $Q_1=0$ gives the class of $E_1^{-4}$ in
% $\kappa(Q_1)^\times/\kappa(Q_1)^{\times p}$. If the $r$-th power
% of $E_1^{-4}$ is a $p$-th power, taking the valuation at $E_1=0$
% gives $p\mid 4r$, hence $p\mid r$ since $p$ is odd. The sum is
% killed by $p$ and therefore has order exactly $p$. The same
% computation at $Q_i=0$ applies to the $i$-th summand.
\end{proof}

This proposition gives us an explicit description of the Brauer class
of the skein algebra in $\operatorname{Br}(K)[p]$. For every odd $p$,
fix a primitive $p$-th root of unity $\omega=\xi^4$. We have the following
commutative diagram.
\[
 \begin{tikzcd}[column sep=large,row sep=large]
   \operatorname{Br}(F)[p] \arrow[r,hook]
       &\operatorname{Br}(K)[p]\\
   K_2(F)/p \arrow[u,"\sim"] \arrow[r,hook]
       &K_2(K)/p \arrow[u,"\sim"]
 \end{tikzcd}
\]
A natural question is whether we can find a class in $K_2(F)$,
independent of the pants decomposition and of $\xi$, such that,
after reduction modulo $p$, it gives the Brauer class of the skein
algebra $S'_\xi(\Sigma)$. Using the injectivity of the horizontal maps
and Proposition~\ref{prop:br-period}, this is equivalent to finding
a class in $K_2(F)$ such that its image in $K_2(K)/p$ is always
\[
 \sum_{i=1}^n\{x_i,y_i\}.
\]
Now we will describe the construction of this class, and we will
justify in the following sections that it actually gives the correct
class.

% LaSectionBrauer.pdf, p. 6
For a representation $\rho$ of the surface group
\[
 \rho\colon\pi_1(\Sigma,x_0)\longrightarrow\mathrm{SL}_d(F),
\]
denote by $\iota_d$ the inclusion
$\mathrm{SL}_d(F)\hookrightarrow\mathrm{SL}(F)$. Then we have
\[
 H_2(\pi_1(\Sigma,x_0),\Z)
 \xrightarrow{\rho_*}H_2(\mathrm{SL}_d(F),\Z)
 \xrightarrow{\iota_{d*}}H_2(\mathrm{SL}(F),\Z)
 \simeq K_2(F)
\]
by \cite[Theorem~III.5.5]{Weibel}. This gives a class
$\eta_\rho=(\iota_d\circ\rho)_*[\Sigma]$ in $K_2(F)$, where
$[\Sigma]$ is the generator of $H_2(\pi_1(\Sigma,x_0),\Z)$
corresponding to the orientation.

Over the field $F=\C(X(\Sigma))$, we cannot in general define a
tautological representation into $\mathrm{SL}_2(F)$ for which the
trace of each element equals the corresponding trace function. But we can define
a representation into a quaternion algebra over $F$.
Choose a realization of the tautological representation
\[
 \rho\colon\pi_1(\Sigma,x_0)\longrightarrow\mathrm{SL}_2(\overline F).
\]
Then
\[
 A=\operatorname{span}_F\{\rho(\gamma)\mid\gamma\in\pi_1(\Sigma,x_0)\}
\]
is a quaternion algebra over $F$ \cite[\S3.1, Proposition~3.3 and the paragraph following its proof]{dec-Marche}.
In particular, it is a four-dimensional vector space over $F$.
The homomorphism
$\rho_A\colon\pi_1(\Sigma,x_0)\longrightarrow A^\times$
induces an action
\[
 \lambda\colon\pi_1(\Sigma,x_0)\longrightarrow\mathrm{SL}(A)
\]
by left multiplication on the $F$-vector space $A$. Then
$\eta_\Sigma\mathrel{:=}(\iota_4\circ\lambda)_*[\Sigma]$ gives a class
in $K_2(F)$.
% LaSectionBrauer.pdf, p. 7
This gives an intrinsically defined class in $K_2(F)$.

Over the field $K$, we can define the tautological representation
\[
 \rho_{\mathrm{taut}}\colon\pi_1(\Sigma,x_0)\longrightarrow\mathrm{SL}_2(K)
\]
satisfying $\operatorname{tr}\rho_{\mathrm{taut}}(\gamma)=t_\gamma$,
where $t_\gamma$ is the trace function viewed in $K$
(see~\cite[proof of Proposition~3.3]{dec-Marche}).
This also gives a class
$\eta_{\mathrm{taut}}=(\iota_2\circ\rho_{\mathrm{taut}})_*[\Sigma]$.
These two classes are related in the following way.

\begin{proposition}\label{prop:br-descent}
Denote by $\operatorname{res}_{K/F}\colon K_2(F)\to K_2(K)$ the map
on $K_2$ induced by the inclusion $F\hookrightarrow K$.
Then the classes satisfy
\[
 \operatorname{res}_{K/F}\eta_\Sigma=2\eta_{\mathrm{taut}}.
\]
\end{proposition}
\begin{proof}
By naturality, the class $\operatorname{res}_{K/F}\eta_\Sigma$ is
defined by the representation
\[
 \lambda_K\colon\pi_1(\Sigma,x_0)\longrightarrow\mathrm{SL}(A\otimes_F K).
\]
% The scan reads SL_2(K) for the split algebra. The matrix algebra is M_2(K).
But since the tautological representation exists over $K$,
$A\otimes_F K\simeq M_2(K)$. The representation $\lambda_K$ acts
by left multiplication, so
$\lambda_K\simeq\rho_{\mathrm{taut}}\oplus\rho_{\mathrm{taut}}$.
Thus we have
\[
 \operatorname{res}_{K/F}\eta_\Sigma
    =\eta_{\rho_{\mathrm{taut}}\oplus\rho_{\mathrm{taut}}}
       \quad\text{in }K_2(K).
\]
By \cite[III, Proposition~5.6 and Corollary~5.6.2]{Weibel}, we have
\[
 \eta_{\rho_{\mathrm{taut}}\oplus\rho_{\mathrm{taut}}}
 =2\eta_{\mathrm{taut}}.\qedhere
\]
\end{proof}

% LaSectionBrauer.pdf, p. 8
The main result will be the following theorem.

\begin{theorem}\label{thm:br-skein}
For every odd integer $p>1$ and every primitive $2p$-th root of unity $\xi$,
under the identification
\[
 \operatorname{Br}(F)[p]\simeq K_2(F)/pK_2(F)
\]
induced by the primitive $p$-th root of unity $\omega=\xi^4$,
the Brauer class of the skein algebra is given by
\[
 [S'_\xi(\Sigma)]=\frac12\eta_\Sigma.
\]
Here multiplication by $2$ is invertible on $K_2(F)/pK_2(F)$
since $p$ is odd.
\end{theorem}
\begin{proof}
We will prove this theorem assuming Corollary~\ref{dec-taut-twice},
which will be proved in Section~\ref{dec-sec-annihilation}. After
extending scalars from $\Q$ to $\C$, this gives the identity
\[
 2\eta_{\mathrm{taut}}=8\sum_{i=1}^{n}\{Q_i,E_i\}
    \quad\text{in }K_2(L).
\]
Using the commutative diagram
\[
 \begin{tikzcd}[column sep=large,row sep=large]
 \operatorname{Br}(F)[p] \arrow[r,hook] &
 \operatorname{Br}(K)[p] \arrow[r,hook] &
 \operatorname{Br}(L)[p]\\
 K_2(F)/p \arrow[u,"\sim"'] \arrow[r,hook] &
 K_2(K)/p \arrow[u,"\sim"'] \arrow[r,hook] &
 K_2(L)/p \arrow[u,"\sim"']
 \end{tikzcd}
\]
we see that we only need to show that the image of
$[S'_\xi(\Sigma)]$ in $\operatorname{Br}(L)[p]$ is identified with
the image of $\frac12\eta_\Sigma$ in $K_2(L)/p$.
By the identity in Corollary~\ref{dec-taut-twice} and
Proposition~\ref{prop:br-descent}, the image of $\eta_\Sigma$ in
$K_2(L)/p$ is
\[
 2\eta_{\mathrm{taut}}=8\sum_{i=1}^{n}\{Q_i,E_i\}.
\]

% LaSectionBrauer.pdf, p. 9
By Proposition~\ref{prop:br-period}, the image of $[S'_\xi(\Sigma)]$
in $\operatorname{Br}(L)[p]$ is
\[
 \sum_{i=1}^{n}[(Q_i^2,E_i^2)_{\xi^4}],
\]
which is identified with the sum of symbols
\[
 \sum_{i=1}^{n}\{Q_i^2,E_i^2\}=4\sum_{i=1}^{n}\{Q_i,E_i\}.
\]
Thus
\[
 [S'_\xi(\Sigma)]=\frac12\eta_\Sigma
 \quad\text{in }\operatorname{Br}(L)[p]\simeq K_2(L)/p.
\]
Restriction to $L$ is injective on this subgroup by Lemma~\ref{lem:br-cover}, since
$[L:F]$ is a power of two. This proves the equality over $F$.
\end{proof}

%\clearpage
% Transcription of the 40-page manuscript of 3 December 2026.
% CamScanner 03-12-2026 23.43, manuscript page 1.
% The scan begins directly with the following paragraph; this section title
% identifies the start of the new part in the existing continuous manuscript.
\section{The twist along the curves of the pants decomposition}
\label{dec-twist}

Start with a representation $\rho$ of the fundamental group
$\pi_1(\Sigma,x_0)$ of a surface with base point $x_0$, and fix a simple
closed curve $\gamma$ on $\Sigma$. We will describe how to twist along
$\gamma$. This is the twist flow described by Goldman
in~\cite[\S4]{Goldman86}.

Consider the following local picture around $\gamma$.
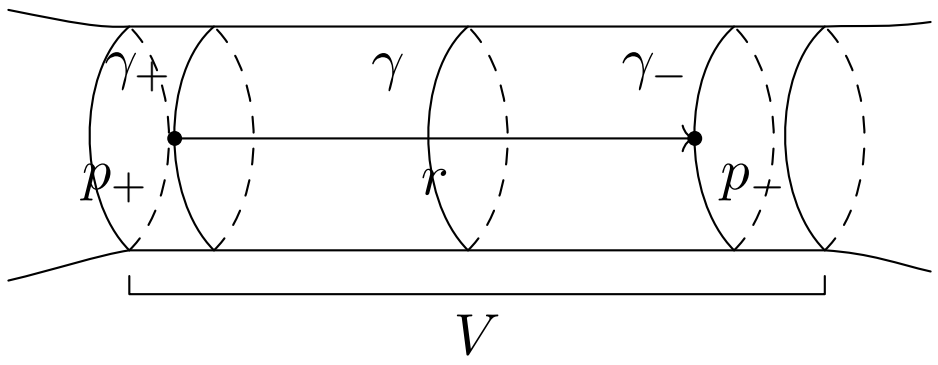
\begin{center}
\begin{tikzpicture}[x=1cm,y=1cm,line cap=round,line join=round]
  \draw (-.8,.85) .. controls (-.35,.76) and (-.2,.73) .. (0,.74)
        -- (4.6,.74) .. controls (4.9,.75) and (5,.73) .. (5.3,.77);
  \draw (-.8,-.94) .. controls (-.5,-.87) and (-.2,-.77) .. (0,-.74)
        -- (4.6,-.74) .. controls (4.91,-.76) and (5.08,-.83) .. (5.3,-.88);
  \foreach \x in {0,.56,2.24,4.0,4.6}{
    \draw (\x,.74) .. controls +( -.35,-.3) and +(-.35,.35) .. (\x,-.74);
    \draw[dashed] (\x,-.74) .. controls +(.35,.34) and +(.35,-.34) .. (\x,.74);
  }
  \coordinate (plus) at (.30,0);
  \coordinate (minus) at (3.74,0);
  \draw[->] (plus) -- (minus) node[midway,below=2pt] {$r$};
  \fill (plus) circle (1.4pt) node[below left=1pt] {$p_+$};
  \fill (minus) circle (1.4pt) node[below right=1pt] {$p_-$};
  \node at (.06,.44) {$\gamma_+$};
  \node at (1.71,.44) {$\gamma$};
  \node at (3.48,.44) {$\gamma_-$};
  \draw (0,-.91) -- (0,-1.03) -- (4.6,-1.03) -- (4.6,-.91);
  \node[below] at (2.3,-1.03) {$V$};
\end{tikzpicture}
\end{center}
Let $V$ be a collar neighborhood of $\gamma$ and let
$U=\Sigma\setminus\gamma$. Fix two base points $p_+$ and $p_-$, one in
each of the two connected components of $U\cap V$. 

Orient the core $\gamma$ and both parallel copies in the same direction.
We use coordinates $(x,y)\in(\mathbb R/\Z)\times[-1,1]$ in the collar,
oriented by $dx\wedge dy$, with $\gamma$ directed by increasing $x$.
Take $p_+$ on the side $y<0$, $p_-$ on the side $y>0$, and let $r$
cross from $p_+$ to $p_-$ in the direction of increasing $y$.
The corresponding sides of the cut surface have induced boundary
orientations $-\gamma$ and $+\gamma$, respectively.
We can use the
groupoid version of the van Kampen theorem~\cite{RBrown67} to write the
following pushout diagram, where $B=\{p_+,p_-\}$ is the set of base
points:
\[
\begin{tikzcd}
\pi_1(U\cap V,B) \arrow[r]\arrow[d] & \pi_1(U,B)\arrow[d]\\
\pi_1(V,B)\arrow[r] & \pi_1(\Sigma,B).
\end{tikzcd}
\]
Fix an arc $r$ as in the picture and suppose, without loss of generality,
that $p_+=x_0$. Given a representation
$\rho:\pi_1(\Sigma,x_0)\to\mathrm{SL}_2(K)$, we can always extend
it to a representation of the groupoid $\pi_1(\Sigma,B)$, whose
elements are homotopy classes of arcs from $p$ to $q$, with $p,q\in B$.

% Manuscript page 2.
To do this, fix the arc $r$ from $p_+$ to $p_-$. For any arc in
$\pi_1(\Sigma,B)$, attach $r$ or $r^{-1}$ at each end equal to $p_-$
so as to obtain a loop based at $p_+=x_0$. This gives a map
$\pi_1(\Sigma,B)\to\pi_1(\Sigma,p_+)$. We also denote by $\rho$
the extension of $\rho$ to $\pi_1(\Sigma,B)$ via the arc $r$.
It is clear that $\rho(r)=\operatorname{Id}$.

As a groupoid, $\pi_1(\Sigma,B)$ is generated by $\pi_1(U,B)$ and
$\pi_1(V,B)$. Suppose that, after conjugation, $\rho(\gamma_+)$ is
diagonal with eigenvalues $q$ and $q^{-1}$, where $q\ne1$ and
$\gamma_+$ is as in the picture. Then
\[
\rho(\gamma_-)=\rho(r^{-1}\gamma_+r)=\rho(\gamma_+)
               =\begin{pmatrix}q&0\\0&q^{-1}\end{pmatrix}.
\]
% Scan p.2: the inner loop is written gamma_-, retained literally here.
% With the stated left-to-right convention and r:p_+ -> p_-,
% this concatenation would require gamma_+ in the middle.
% The scan also writes P once for the base-point set in the twist formula;
% B is used throughout for the set already defined in the pushout.
For a parameter $s\in K^\times$, we define the twist of $\rho$ with parameter $s\in K^\times$
along $\gamma$ to be the representation $\mathcal F_s^\gamma\rho$
given by
\[
\begin{aligned}
(\mathcal F_s^\gamma\rho)(\delta)&=\rho(\delta)
          &&\text{for all }\delta\in\pi_1(U,B),\\
(\mathcal F_s^\gamma\rho)(r)&=
          \begin{pmatrix}s&0\\0&s^{-1}\end{pmatrix}.
\end{aligned}
\]
The pushout diagram then gives a representation of $\pi_1(\Sigma,B)$.
Restricting to $\pi_1(\Sigma,p_+)$ gives a representation of this
group. All these operations are described up to global conjugation of the
representation.

% Manuscript page 3.
This is essentially the twist flow described by Goldman
in~\cite[Theorems~4.5 and~4.7]{Goldman86}. We slightly modify the
description because we want to make local computations in the
neighborhood of the curves in the pants decomposition. Distinct curves
in the pants decomposition are disjoint, so the twists along them
commute.

We will consider the field $K=\operatorname{Frac}(\mathcal A^{0'}_{-1}(\Gamma))$
and the finite extension $L$ of $K$ obtained by adjoining all the
$Q_e^{\pm1}$ and $E_e^{\pm1}$. The extension $L/K$ has degree $2^m$
for some $m$. For the tautological representation
\[
\rho_{\mathrm{taut}}:\pi_1(\Sigma,x_0)\longrightarrow\mathrm{SL}_2(K),
\]
the matrix $\rho_{\mathrm{taut}}(\alpha_e)$ is conjugate to
$\left(\begin{smallmatrix}Q_e^2&0\\0&Q_e^{-2}\end{smallmatrix}\right)$.
We denote by $\mathcal F_s^e\rho_{\mathrm{taut}}$ the twist applied to
$\rho_{\mathrm{taut}}$ with the convention that
$\rho_{\mathrm{taut}}(\alpha_e)$ is conjugated to
$\left(\begin{smallmatrix}Q_e^2&0\\0&Q_e^{-2}\end{smallmatrix}\right)$
in this order, and that $\alpha_e$ has the orientation used for the
Dehn--Thurston coordinates. This does not change the eigenvalues or the
traces of any of the $\alpha_e\in\mathcal P$. We can similarly define
\[
\mathcal F_{s_1,\ldots,s_n}^{\mathcal P}\rho_{\mathrm{taut}}
  =\mathcal F_{s_1}^{1}\mathcal F_{s_2}^{2}\cdots
    \mathcal F_{s_n}^{n}\rho_{\mathrm{taut}}.
\]
Since the curves $\alpha_e\in\mathcal P$, $1\le e\le n$, are disjoint,
this is independent of the order.

We will now give an explicit description of
$\operatorname{tr}((\mathcal F_{s_1,\ldots,s_n}^{\mathcal P}
\rho_{\mathrm{taut}})(\gamma))$ for every simple closed curve $\gamma$.
Treat $s_1,\ldots,s_n$ as $n$ independent variables.

% Manuscript page 4.
From the definition, it is clear that, for every element $\delta$, the
matrix $(\mathcal F_{s_1,\ldots,s_n}^{\mathcal P}\rho_{\mathrm{taut}})(\delta)$
can always be written as a product of matrices
$\left(\begin{smallmatrix}s_i&0\\0&s_i^{-1}\end{smallmatrix}\right)$
and matrices in $\mathrm{SL}_2(K)$. Thus its trace is always a Laurent
polynomial in the variables $s_i$. We will determine its coefficients.

\begin{proposition}\label{dec-twist-trace}
For the representation $\mathcal F_{s_1,\ldots,s_n}^{\mathcal P}
\rho_{\mathrm{taut}}$, the trace of a simple closed curve $\gamma$
is given by the formula
\[
-\operatorname{tr}\bigl((\mathcal F_{s_1,\ldots,s_n}^{\mathcal P}
 \rho_{\mathrm{taut}})(\gamma)\bigr)
=\sum_{\vec k}s^{\vec k}E^{\vec k}F^\gamma_{\vec k}(-1,Q_1,\ldots,Q_n),
\qquad s^{\vec k}=\prod_e s_e^{k_e}.
\]
\end{proposition}
\begin{proof}
We start with the observation that, on setting $s_e=Q_e^2$, the resulting
representation $\mathcal F_{Q_e^2}^e\rho_{\mathrm{taut}}$ is exactly
the representation precomposed with the full Dehn twist along the curve
$\alpha_e$. Represent the positive twist by $(x,y)\mapsto(x+f(y),y)$, where $f$
is zero on the side of $p_+$ away from the core and one on the side
of $p_-$ away from the core, with the transition supported between
the two marked points. Indeed, a full Dehn twist does not change the elements of
$\pi_1(U,B)$. It only changes elements of $\pi_1(V,B)$, and $r$ is sent
to the following arc,
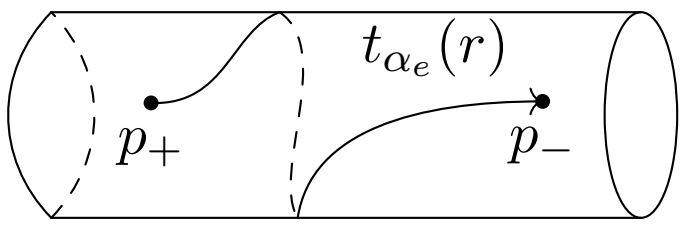
\begin{center}
\begin{tikzpicture}[x=1cm,y=1cm,line cap=round,line join=round]
  \draw (0,.68) -- (3.9,.68) (0,-.68) -- (3.9,-.68);
  \draw (0,.68) .. controls (-.38,.29) and (-.38,-.29) .. (0,-.68);
  \draw[dashed] (0,-.68) .. controls (.38,-.29) and (.38,.29) .. (0,.68);
  \draw (3.9,0) ellipse [x radius=.24,y radius=.68];
  \draw (0.66,.08) .. controls (1.16,.06) and (1.19,.56) .. (1.51,.68);
  \draw[dashed] (1.51,.68) .. controls (1.88,.43) and (1.45,-.39) .. (1.63,-.68);
  \draw[->] (1.63,-.68) .. controls (1.72,-.10) and (2.42,.09) .. (3.25,.09);
  \fill (.66,.08) circle (1.4pt) node[below=1pt] {$p_+$};
  \fill (3.25,.09) circle (1.4pt) node[below=1pt] {$p_-$};
  \node[above] at (2.54,.12) {$t_{\alpha_e}(r)$};
\end{tikzpicture}
\end{center}
whose image is also
$\left(\begin{smallmatrix}Q_e^2&0\\0&Q_e^{-2}\end{smallmatrix}\right)$.
Thus
\[
\mathcal F_{Q_e^2}^e\rho_{\mathrm{taut}}
=\rho_{\mathrm{taut}}\circ t_{\alpha_e}.
\]

% Manuscript page 5.
For the tautological representation $\rho_{\mathrm{taut}}$, we have
\[
-\operatorname{tr}\rho_{\mathrm{taut}}(\gamma)=\sigma_{-1}(\gamma)
\qquad\text{for every simple closed curve }\gamma.
\]
Moreover,
\[
-\operatorname{tr}\bigl((\rho_{\mathrm{taut}}\circ t_{\alpha_e})(\gamma)\bigr)
 =\sigma_{-1}(t_{\alpha_e}(\gamma))
 =D_{e,-1}\bigl(\sigma_{-1}(\gamma)\bigr)
\]
by Lemma~\ref{lem:dehn-twist-extension}. Thus for the full Dehn twist along
$\alpha_e$, which gives $\mathcal F_{Q_e^2}^e\rho_{\mathrm{taut}}$ here,
the trace satisfies
\[
\begin{aligned}
-\operatorname{tr}\bigl((\mathcal F_{Q_e^2}^e\rho_{\mathrm{taut}})(\gamma)\bigr)
 &=D_{e,-1}\bigl(\sigma_{-1}(\gamma)\bigr)\\
 &=\sum_{\vec k}E^{\vec k}Q_e^{2k_e}
        F^\gamma_{\vec k}(-1,Q_1,\ldots,Q_n).
\end{aligned}
\]
Similarly, $\mathcal F_{Q_e^{2m}}^e$ corresponds to $t_{\alpha_e}^m$,
and we can take multitwists along the curves of the pants decomposition.
We thus obtain
\[
\begin{aligned}
 &-\operatorname{tr}\bigl((\mathcal F^{\mathcal P}_{Q_1^{2m_1},\ldots,Q_n^{2m_n}}
                      \rho_{\mathrm{taut}})(\gamma)\bigr)\\
 &\qquad=\sum_{\vec k}\left(\prod_e(Q_e^{2m_e})^{k_e}\right)
       E^{\vec k} F^\gamma_{\vec k}(-1,Q_1,\ldots,Q_n)
\end{aligned}
\]
for all $m_e\in\Z$, $e=1,\ldots,n$. Thus the Laurent polynomial
in the variables $s_e$ with coefficients in $K$ given by
\[
\sum_{\vec k}s^{\vec k}E^{\vec k}F^\gamma_{\vec k}(-1,Q_1,\ldots,Q_n)
\]
equals the Laurent polynomial given by
$-\operatorname{tr}((\mathcal F^{\mathcal P}_{s_1,\ldots,s_n}
\rho_{\mathrm{taut}})(\gamma))$ at all values of the form
$s_e=Q_e^{2m_e}$.

For any $m_1,\ldots,m_{n-1}\in\Z$, set $s_e=Q_e^{2m_e}$ for
$e=1,\ldots,n-1$, and keep $s_n$ as a formal variable. We then have
two Laurent polynomials,
\[
\begin{gathered}
-\operatorname{tr}\bigl((\mathcal F^{\mathcal P}_{Q_1^{2m_1},\ldots,
 Q_{n-1}^{2m_{n-1}},s_n}\rho_{\mathrm{taut}})(\gamma)\bigr),\\
\sum_{\vec k}s_n^{k_n}\left(\prod_{e=1}^{n-1}(Q_e^{2m_e})^{k_e}\right)
    E^{\vec k}F^\gamma_{\vec k}(-1,Q_1,\ldots,Q_n),
\end{gathered}
\]
% Manuscript page 6.
which coincide at $Q_n^{2m}$ for every $m\in\Z$. Thus the coefficients
of each power of $s_n$ on the two sides must coincide. In
$-\operatorname{tr}((\mathcal F^{\mathcal P}_{s_1,\ldots,s_{n-1},s_n}
\rho_{\mathrm{taut}})(\gamma))$, these coefficients have only $n-1$
variables and coincide with those on the other side at all
$s_i=Q_i^{2m_i}$, $i=1,\ldots,n-1$. We can therefore use the same
argument. By induction we conclude that
\[
-\operatorname{tr}\bigl((\mathcal F^{\mathcal P}_{s_1,\ldots,s_n}
\rho_{\mathrm{taut}})(\gamma)\bigr)
=\sum_{\vec k}s^{\vec k}E^{\vec k}F^\gamma_{\vec k}(-1,Q_1,\ldots,Q_n).
\qedhere
\]
\end{proof}

Now consider the field extension $L$ of $K$ of degree $2^m$, for some
$m$, obtained by adjoining all the $Q_i$ and $E_j$. Thus $L$ is simply
$\C(Q_1,\ldots,Q_n,E_1,\ldots,E_n)$. Using the inclusion
$K\hookrightarrow L$, we can regard $\rho_{\mathrm{taut}}$ as a
representation in $\mathrm{SL}_2(L)$. Setting $s_i=E_i^{-1}$ gives
\[
\begin{aligned}
-\operatorname{tr}\bigl((\mathcal F^{\mathcal P}_{E_1^{-1},\ldots,E_n^{-1}}
                  \rho_{\mathrm{taut}})(\gamma)\bigr)
 &=\sum_{\vec k}E^{-\vec k}E^{\vec k}F^\gamma_{\vec k}(-1,Q_1,\ldots,Q_n)\\
 &=\sum_{\vec k}F^\gamma_{\vec k}(-1,Q_1,\ldots,Q_n).
\end{aligned}
\]
We denote this representation
$\mathcal F^{\mathcal P}_{E_1^{-1},\ldots,E_n^{-1}}\rho_{\mathrm{taut}}$
by $\rho_{\mathrm{unit}}$. By the definition of $\sigma_A$, for every
simple closed curve $\gamma$ the terms $F^\gamma_{\vec k}(-1,Q_1,\ldots,Q_n)$
belong to
\[
R_{\mathrm{unit}}
  =\Z[Q_1^{\pm1},\ldots,Q_n^{\pm1}]
   \bigl[(Q_i^2-Q_i^{-2})^{-1}\mid 1\le i\le n\bigr].
\]
Thus the trace of $\rho_{\mathrm{unit}}(\gamma)$ belongs to
$R_{\mathrm{unit}}$ for every simple closed curve $\gamma$.

% Manuscript page 7.
Because the loops represented by simple closed curves generate
$\pi_1(\Sigma_g,x_0)$, the trace of any element under a representation
into $\mathrm{SL}_2$ can be written as a polynomial in the traces of these
simple loops, we have
\begin{equation}\label{dec-integral-traces}
\operatorname{tr}\rho_{\mathrm{unit}}(g)\in R_{\mathrm{unit}}
\qquad\text{for all }g\in\pi_1(\Sigma_g,x_0).
\end{equation}
In fact, $\rho_{\mathrm{unit}}$ is conjugate to a representation of
$\pi_1(\Sigma_g,x_0)$ into $\mathrm{SL}_2(\Q(Q_1,\ldots,Q_n))$, where
$\Q(Q_1,\ldots,Q_n)\subseteq L$, since the eigenvalues of
$\rho_{\mathrm{unit}}(\alpha_e)$ already belong to this field;
see~\cite[Corollary~3.2.4]{MR03}.

Denote $M=\Q(Q_1,\ldots,Q_n)$ and $N=M(E_1,\ldots,E_n)$, then the class $\eta_{\mathrm{unit}}$ can
be realised as a class in $K_2(M)$. Similarly, the class $\eta_{\mathrm{taut}}$ can be realised in $K_2(N)$.
% The scan explicitly uses C in the definition of L on p.6 and Q for the
% field of definition of rho_unit here. The two coefficient fields are
% retained; the arithmetic calculation later uses the rational model.

\section{The \texorpdfstring{$K_2$}{K2} of a field, the Moore cocycle, and group homology}
\label{dec-group-homology}
In this section, we will recall basic facts about the $K_2$ of a field
and assign to each representation of the fundamental group of an
oriented surface in $\mathrm{SL}_2(F)$ a class in $K_2(F)$.
To compute this class, we will use the pairing between the class in
group homology and the Moore cocycle. Let $\eta_{\mathrm{taut}}$ and
$\eta_{\mathrm{unit}}$ be the classes in $K_2(L)$ associated to
$\rho_{\mathrm{taut}}$ and $\rho_{\mathrm{unit}}$. The main result of
this section will be an explicit expression for their difference,
\[
\eta_{\mathrm{taut}}-\eta_{\mathrm{unit}}
   =4\sum_{e=1}^{n}\{Q_e,E_e\},
\]
which will follow from local computations of
$\eta_\rho-\eta_{\mathcal F_s^e\rho}$, where the two classes are
associated to $\rho$ and $\mathcal F_s^e\rho$, respectively.

% Manuscript page 8.
The group $K_2(F)$ of a field $F$ is defined by
$H_2(\mathrm{SL}(F),\Z)$~\cite[Theorem~III.5.5]{Weibel}.
Given a representation $\rho$ of $\pi_1(\Sigma)$ into $\mathrm{SL}_2(F)$,
the canonical inclusion $\iota:\mathrm{SL}_2(F)\hookrightarrow
\mathrm{SL}(F)$, which sends
\[
\begin{pmatrix}a&b\\ c&d\end{pmatrix}
\quad\text{to}\quad
\begin{pmatrix}a&b&&&\\ c&d&&&\\ &&1&&\\ &&&1&\\ &&&&\ddots\end{pmatrix},
\]
induces, together with $\rho$, the following maps on group homology:
\[
H_2(\pi_1(\Sigma),\Z)\xrightarrow{\rho_*}H_2(\mathrm{SL}_2(F),\Z)
\xrightarrow{\iota_*}H_2(\mathrm{SL}(F),\Z).
\]
Let $[\Sigma]$ be the generator of $H_2(\pi_1(\Sigma),\Z)\simeq\Z$
consistent with the orientation of the surface. We can then associate
to the representation $\rho$ a class in $K_2(F)$, denoted by
\[
\eta_\rho=\iota_*\rho_*[\Sigma].
\]

The homology group $H_2(G,\Z)$ of a group $G$ is computed by the reduced
normalized bar complex. We briefly recall its definition.
For a discrete group $G$, denote by $C_*(G,\Z)$ the reduced normalized
bar complex with integral coefficients. In degree zero,
$C_0(G,\Z)=\Z[\,]$ is isomorphic to $\Z$ and is generated by the empty
bar. For $n\ge1$, $C_n(G,\Z)$ is the free abelian group on the symbols
$[g_1|\cdots|g_n]$ with $g_i\in G\setminus\{1\}$. By convention, any
bar of positive length containing the identity represents zero.

% Manuscript page 9.
The differential $\partial_n:C_n(G,\Z)\to C_{n-1}(G,\Z)$ is defined
by $\partial_1=0$ and, for $n\ge2$, by
\[
\begin{aligned}
\partial[g_1|\cdots|g_n]
={}&[g_2|\cdots|g_n]\\
 &+\sum_{i=1}^{n-1}(-1)^i
      [g_1|\cdots|g_i g_{i+1}|\cdots|g_n]\\
 &+(-1)^n[g_1|\cdots|g_{n-1}].
\end{aligned}
\]
A homomorphism $\rho:G\to G'$ induces a chain map
$\rho_*:C_*(G)\to C_*(G')$ by applying $\rho$ to each entry.
In degree two the differential acts by
\[
\partial[g|h]=[h]-[gh]+[g].
\]

Since our closed oriented surface $\Sigma$ is a classifying space for
$\pi_1(\Sigma,x_0)$, its homology groups are isomorphic to the homology
groups of the discrete group $\pi_1(\Sigma,x_0)$. Fix a base point $x_0$
of $\Sigma$. For each $p\in\Sigma$, choose a path $\gamma_p$ from
$x_0$ to $p$. Here paths are composed from left to right.

Let $\sigma:\Delta^n\to\Sigma$ be a singular simplex with ordered vertices
$P_0,P_1,\ldots,P_n$, and denote by $e_{ij}$ the oriented edge from $P_i$
to $P_j$. Set
\[
g_{ij}=[\gamma_{P_i}e_{ij}\gamma_{P_j}^{-1}]\in\pi_1(\Sigma,x_0).
\]
Then the chain map
$\Phi:C_*^{\mathrm{sing}}(\Sigma,\Z)\to C_*(\pi_1(\Sigma,x_0),\Z)$
defined by sending $\sigma$ to $[g_{01}|g_{12}|\cdots|g_{n-1,n}]$
% Manuscript page 10.
is compatible with the differential, that is,
$\partial\circ\Phi=\Phi\circ\partial_{\mathrm{sing}}$. Moreover,
$\Phi_*$ induces an isomorphism on homology, and this isomorphism is
independent of the choice of these paths.

Using this isomorphism
$\Phi_*:H_2(\Sigma,\Z)\xrightarrow{\sim}H_2(\pi_1(\Sigma,x_0),\Z)$,
denote by $[\Sigma]_{\mathrm{sing}}$ the fundamental class in
$H_2(\Sigma,\Z)$ consistent with the orientation. Then the fundamental
class in $H_2(\pi_1(\Sigma,x_0),\Z)$ is given by
$[\Sigma]=\Phi_*([\Sigma]_{\mathrm{sing}})$.
For a decomposition along common boundary circles choose compatible
relative fundamental chains $z_U,z_V$ with
$\partial z_U=-\partial z_V$ in the singular chain complex of $\Sigma$.
Their sum represents $[\Sigma]_{\mathrm{sing}}$.
Hence $\Phi_\# z_U+\Phi_\# z_V$ represents $[\Sigma]$ in the group
bar complex.
% The scan uses Phi_* here on the chain representatives.
This will be useful for later computations.

For a triangle $\sigma:\Delta^2\to\Sigma$,
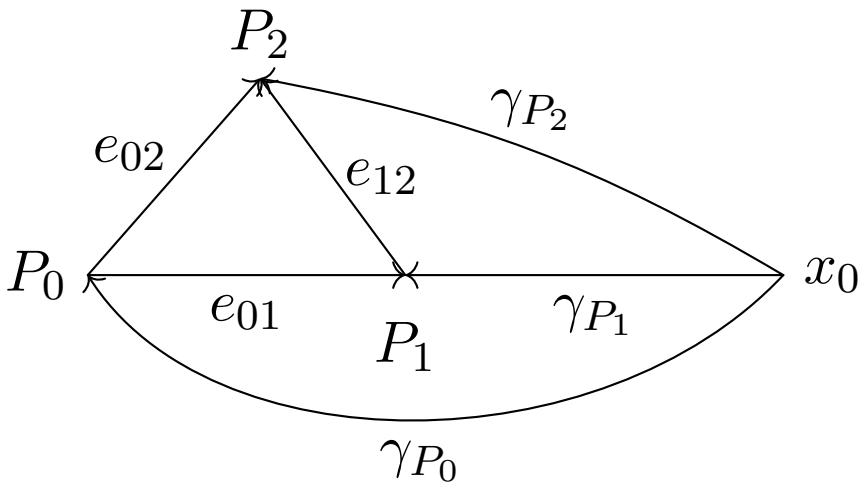
\begin{center}
\begin{tikzpicture}[x=1cm,y=1cm,line cap=round,line join=round]
  \coordinate (p0) at (0,0);
  \coordinate (p1) at (2.1,0);
  \coordinate (p2) at (1.14,1.3);
  \coordinate (x0) at (4.6,0);
  \draw[->] (p0) -- node[below] {$e_{01}$} (p1);
  \draw[->] (p1) -- node[right,inner sep=2pt] {$e_{12}$} (p2);
  \draw[->] (p0) -- node[above left,inner sep=1pt] {$e_{02}$} (p2);
  \draw[->] (x0) -- node[below] {$\gamma_{P_1}$} (p1);
  \draw[->] (x0) to[bend right=10] node[above] {$\gamma_{P_2}$} (p2);
  \draw[->] (x0) .. controls (3.4,-1.28) and (.8,-1.28) ..
              node[pos=.49,below] {$\gamma_{P_0}$} (p0);
  \node[left] at (p0) {$P_0$};
  \node[below=5pt] at (p1) {$P_1$};
  \node[above] at (p2) {$P_2$};
  \node[right] at (x0) {$x_0$};
\end{tikzpicture}
\end{center}
we have defined its image to be $\Phi(\sigma)=[g_{01}|g_{12}]$.

% CamScanner, 3 December 2026, p. 11.
Similarly, for a polygon, a straightforward computation using the
triangulation below gives the sum
\[
 [g_{01}\mid g_{12}]+[g_{01}g_{12}\mid g_{23}]
 +\cdots+[g_{01}\cdots g_{n-2,n-1}\mid g_{n-1,n}].
\]
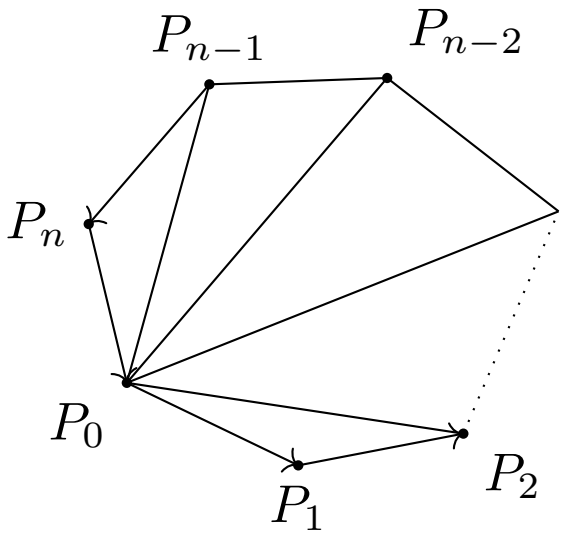
\begin{center}
\begin{tikzpicture}[scale=.84, every node/.style={font=\small}]
\coordinate (p0) at (0,0); \coordinate (p1) at (1.35,-.65);
\coordinate (p2) at (2.65,-.4); \coordinate (pk) at (3.4,1.35);
\coordinate (pm2) at (2.05,2.4); \coordinate (pm1) at (.65,2.35);
\coordinate (pn) at (-.3,1.25);
\draw[->] (p0)--(p1); \draw[->] (p1)--(p2);
\draw[dotted] (p2)--(pk); \draw (pk)--(pm2)--(pm1);
\draw[->] (pm1)--(pn); \draw[->] (pn)--(p0);
\foreach \v in {p2,pk,pm2,pm1} {\draw (p0)--(\v);}
\foreach \v/\lab/\pos in {p0/P_0/below left,p1/P_1/below,p2/P_2/below right,
 pm2/P_{n-2}/above right,pm1/P_{n-1}/above,pn/P_n/left}
 {\fill (\v) circle (1.15pt) node[\pos] {$\lab$};}
\end{tikzpicture}
\end{center}

\begin{figure}[htbp]
\centering
\begin{tikzpicture}[scale=.88, every node/.style={font=\small},line join=round]
\def\decGraph{(-2,0) .. controls (-2.75,1.2) and (-4.65,.85) .. (-4.65,0)
 .. controls (-4.65,-.95) and (-2.75,-1.2) .. (-2,0)
 --(2,0) .. controls (2.75,1.2) and (4.65,.85) .. (4.65,0)
 .. controls (4.65,-.95) and (2.75,-1.2) .. (2,0)
 (0,0)--(0,-1.75) .. controls (-1.25,-2.5) and (-1.2,-3.65) .. (0,-3.65)
 .. controls (1.2,-3.65) and (1.25,-2.5) .. (0,-1.75)}
\draw[line width=12.8pt,line cap=round] \decGraph;
\draw[white,line width=11.4pt,line cap=round] \decGraph;
\draw[line width=.55pt] \decGraph;
\foreach \x in {-1.45,-.75,.75,1.45}
 {\draw (\x,.235) .. controls (\x-.11,.13) and (\x-.11,-.13) .. (\x,-.235);}
\foreach \y in {-.57,-1.13}
 {\draw (-.23,\y) .. controls (-.1,\y-.1) and (.1,\y-.1) .. (.23,\y);}
\foreach \x/\y/\ang in {-4.45/.42/-30,-4.45/-.42/30,4.45/.42/30,4.45/-.42/-30,-.46/-3.56/-20,.46/-3.56/20}
 {\begin{scope}[shift={(\x,\y)},rotate=\ang]\draw (-.24,0) to[bend left=12] (.24,0);\end{scope}}
\foreach \x/\y/\lab/\pos in {-2/0/p_1/below left,0/0/p_2/above,2/0/p_3/below right,0/-1.75/p_4/below right,-4.65/0/c_1/left,-1.1/0/c_2/above,1.1/0/c_3/above,4.65/0/c_4/right,0/-.85/c_5/right,0/-3.65/c_6/below}
 {\fill (\x,\y) circle (1.25pt) node[\pos=8pt,fill=white,inner sep=.7pt] {$\lab$};}
\end{tikzpicture}
\caption{The trivalent graph $\Gamma$ with one vertex $p_i$ in each pair
of pants and one vertex $c_j$ in each collar.}\label{dec-fig-pants-collars}
\end{figure}
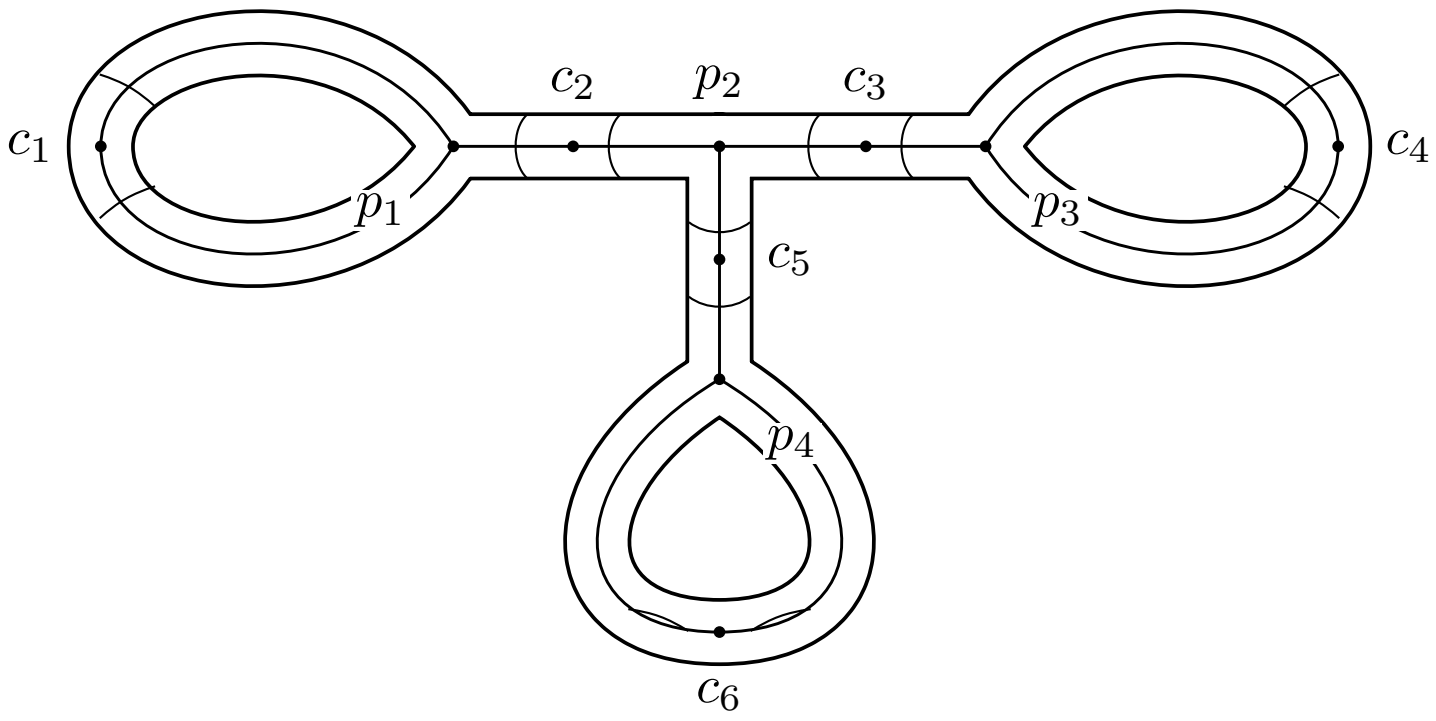

With the fixed trivalent graph $\Gamma$ embedded in $\Sigma$, we can
decompose the surface $\Sigma$ as the union of pairs of pants and collars,
as in Figure~\ref{dec-fig-pants-collars}.
Here we put a vertex in each pair of pants and each collar, denoted by
$p_i$ and $c_j$, respectively. This gives a description of the
fundamental class by taking the sum of the singular chains of the pieces.

% CamScanner, p. 12. The two macros draw the surfaces on pp. 12--17.
\newcommand{\decPantsShape}{%
\draw (-1.45,1.12) .. controls (-.48,.8) and (.35,.52) .. (1.24,.53);
\draw (1.24,-.53) .. controls (.2,-.54) and (-.45,-.84) .. (-1.45,-1.12);
\draw (-1.45,.49) .. controls (-.56,.36) and (-.56,-.36) .. (-1.45,-.49);
\draw (-1.45,1.12) .. controls (-1.77,1.04) and (-1.77,.57) .. (-1.45,.49);
\draw[dashed] (-1.45,.49) .. controls (-1.22,.55) and (-1.22,1.04) .. (-1.45,1.12);
\draw (-1.45,-.49) .. controls (-1.77,-.57) and (-1.77,-1.04) .. (-1.45,-1.12);
\draw[dashed] (-1.45,-1.12) .. controls (-1.22,-1.04) and (-1.22,-.57) .. (-1.45,-.49);
\draw (1.24,0) ellipse [x radius=.18,y radius=.53];}
\newcommand{\decCollarShape}{%
\draw (0,.5)--(2.4,.5) (0,-.5)--(2.4,-.5);
\draw (0,.5) .. controls (-.25,.4) and (-.25,-.4) .. (0,-.5);
\draw[dashed] (0,-.5) .. controls (.23,-.4) and (.23,.4) .. (0,.5);
\draw (2.4,0) ellipse [x radius=.18,y radius=.5];}
For each piece, the singular chain is given by the corresponding polygon
below.
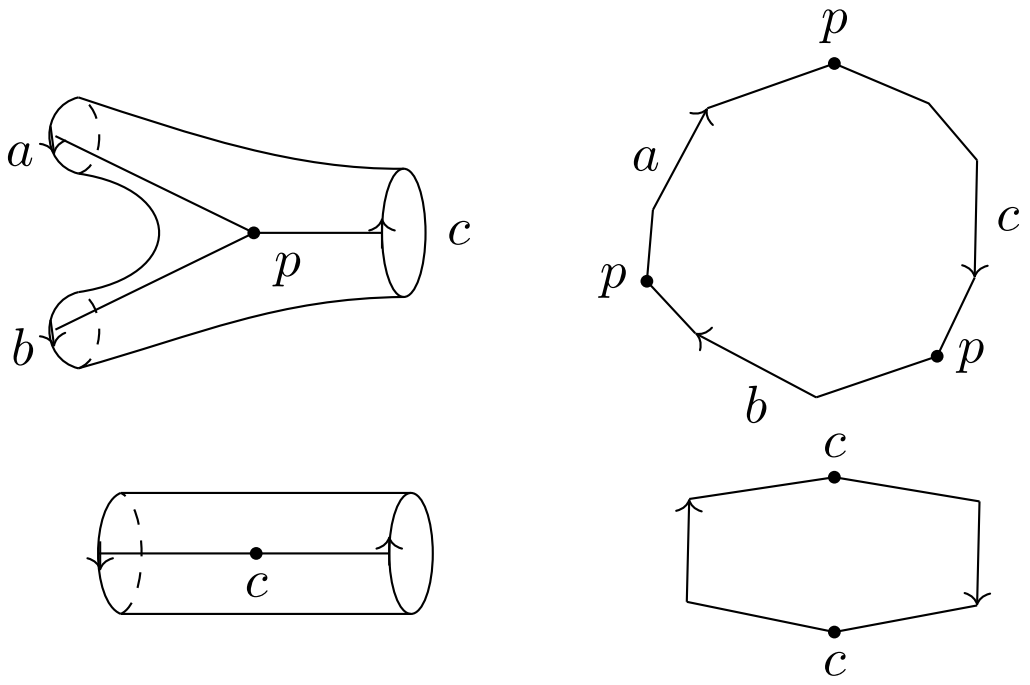
\begin{center}
\begin{tikzpicture}[scale=.8, every node/.style={font=\small}]
\begin{scope}\decPantsShape
\draw (-1.64,.8)--(0,0)--(1.06,0) (0,0)--(-1.64,-.8);
\fill (0,0) circle (1.5pt) node[below right] {$p$};
\draw[->] (-1.68,.88)--(-1.65,.65) node[left] {$a$};
\draw[->] (-1.68,-.72)--(-1.65,-.94) node[left] {$b$};
\draw[->] (1.06,-.13)--(1.06,.12); \node[right] at (1.43,0) {$c$};
\end{scope}
\begin{scope}[xshift=4.8cm]
\draw (0,1.4)--(.78,1.07)--(1.18,.6);
\draw[->] (1.18,.6)--(1.16,-.37) node[midway,right] {$c$};
\draw (1.16,-.37)--(.85,-1.02)--(-.15,-1.36);
\draw[->] (-.15,-1.36)--(-1.15,-.83) node[midway,below] {$b$};
\draw (-1.15,-.83)--(-1.55,-.4)--(-1.5,.19);
\draw[->] (-1.5,.19)--(-1.05,1.03) node[midway,left] {$a$};
\draw (-1.05,1.03)--(0,1.4);
\foreach \x/\y/\pos in {0/1.4/above,.85/-1.02/right,-1.55/-.4/left}
 {\fill (\x,\y) circle (1.5pt) node[\pos] {$p$};}
\end{scope}
\begin{scope}[shift={(-1.1,-2.65)}]\decCollarShape
\draw (-.18,0)--(2.22,0);\fill (1.12,0) circle (1.5pt) node[below] {$c$};
\draw[->] (-.17,.1)--(-.17,-.14);\draw[->] (2.22,-.1)--(2.22,.14);
\end{scope}
\begin{scope}[shift={(4.8,-2.65)}]
\draw (-1.2,.45)--(0,.63)--(1.2,.43);
\draw[->] (1.2,.43)--(1.18,-.43);
\draw (1.18,-.43)--(0,-.65)--(-1.22,-.4);
\draw[->] (-1.22,-.4)--(-1.2,.45);
\fill (0,.63) circle (1.5pt) node[above] {$c$};
\fill (0,-.65) circle (1.5pt) node[below] {$c$};
\end{scope}
\end{tikzpicture}
\end{center}

At the chain level, the fundamental class in
$H_2^{\mathrm{sing}}(\Sigma,\Z)$ is represented by the sum of the
singular chains of these polygons. We want to use this decomposition to
obtain a decomposition of the fundamental class in
$H_2(\pi_1(\Sigma,x_0),\Z)$. To do this, we need to specify paths
from the base point to the vertices of these polygons. We observe that
all the vertices are points on the trivalent graph $\Gamma$.
Without loss of generality, we can assume that the base point is also
on the trivalent graph. Fix a spanning tree of the trivalent graph.

% CamScanner, p. 13.
This spanning tree determines a path from $x_0$ to each vertex of
these polygons. There are three types of vertices. The first are the
points $p_i$ that are already vertices of the graph $\Gamma$. We choose
$\gamma_{p_i}$ to be the path from $x_0$ to $p_i$ in the spanning tree.
The second are the vertices $v$ lying on loops parallel to curves in
the pants decomposition. Each such loop is adjacent to a collar and a
pair of pants. Denote by $p_i$ the vertex in this pair of pants. Then
the path $\gamma_v$ from $x_0$ to $v$ is the composition of
$\gamma_{p_i}$ with the arc highlighted below.
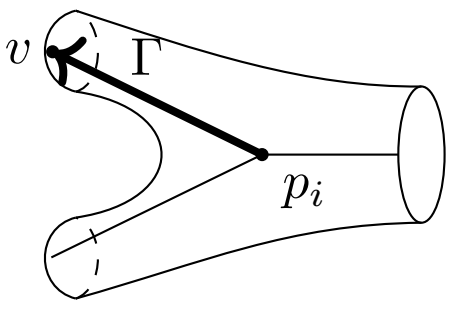
\begin{center}
\begin{tikzpicture}[scale=.85,every node/.style={font=\small}]
\decPantsShape
\draw (-1.64,-.8)--(0,0)--(1.06,0);
\draw[line width=1.5pt,->] (0,0)--(-1.63,.8) node[pos=.55,above] {$\Gamma$};
\fill (0,0) circle (1.45pt) node[below right] {$p_i$};
\fill (-1.63,.8) circle (1.45pt) node[left] {$v$};
\end{tikzpicture}
\end{center}
The third type consists of the vertices $c_j$ inside the collars. We
fix one end of the collar and pick the arc in $\Gamma$ connecting $v$
and $c_j$, as below. Then $\gamma_{c_j}$ is the composition of
$\gamma_v$ with this arc.
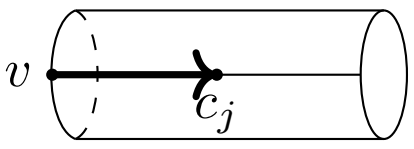
\begin{center}
\begin{tikzpicture}[scale=.85,every node/.style={font=\small}]
\decCollarShape\draw (-.18,0)--(2.22,0);
\draw[line width=1.35pt,->] (-.18,0)--(1.1,0);
\fill (-.18,0) circle (1.35pt) node[left] {$v$};
\fill (1.1,0) circle (1.35pt) node[below] {$c_j$};
\end{tikzpicture}
\end{center}
With these choices fixed, we can now send these singular chains on
the surface to bar chains in $C_2(\pi_1(\Sigma,x_0),\Z)$.

% CamScanner, p. 14.
We can now write the bar chains corresponding to the pairs of pants and
collars. For a pair of pants, take the following orientations and
notation for the vertices. On the singular-chain side, we consider the
following decomposition.
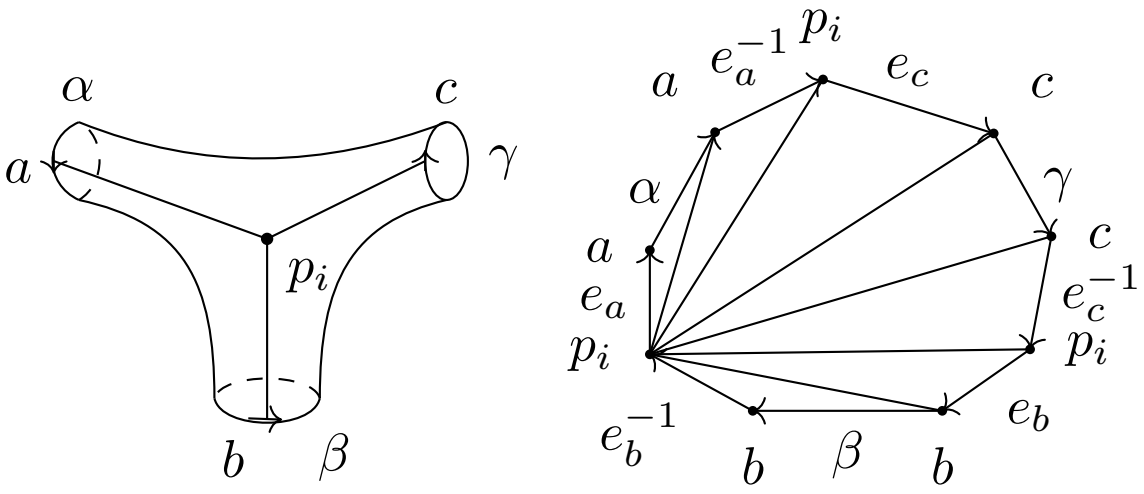
\begin{center}
\begin{tikzpicture}[scale=.83,every node/.style={font=\small}]
\begin{scope}[shift={(-2.3,.15)}]
\draw (-1.5,1.05) .. controls (-.5,.65) and (.45,.68) .. (1.43,1.05);
\draw (-1.5,.43) .. controls (-.66,.25) and (-.42,-.22) .. (-.42,-1.15);
\draw (.42,-1.15) .. controls (.42,-.22) and (.67,.25) .. (1.43,.43);
\draw (-1.5,1.05) .. controls (-1.78,.93) and (-1.78,.56) .. (-1.5,.43);
\draw[dashed] (-1.5,.43) .. controls (-1.28,.56) and (-1.28,.94) .. (-1.5,1.05);
\draw (1.43,.74) ellipse [x radius=.17,y radius=.31];
\draw (-.42,-1.15) .. controls (-.36,-1.41) and (.36,-1.41) .. (.42,-1.15);
\draw[dashed] (.42,-1.15) .. controls (.36,-.94) and (-.36,-.94) .. (-.42,-1.15);
\draw (-1.7,.74)--(0,.12)--(1.26,.74) (0,.12)--(0,-1.32);
\draw[->] (-1.7,.82)--(-1.7,.64);\draw[->] (1.26,.66)--(1.26,.83);
\draw[->] (-.15,-1.31)--(.12,-1.32);
\fill (0,.12) circle (1.4pt) node[below right] {$p_i$};
\node[left] at (-1.71,.66) {$a$}; \node[above] at (-1.51,1.06) {$\alpha$};
\node[above] at (1.42,1.04) {$c$}; \node[right] at (1.6,.73) {$\gamma$};
\node[below left] at (-.02,-1.32) {$b$}; \node[below right] at (.24,-1.27) {$\beta$};
\end{scope}
\begin{scope}[shift={(2.4,.15)}]
\coordinate (i0) at (-1.65,-.8); \coordinate (a0) at (-1.65,.03);
\coordinate (a1) at (-1.13,.97); \coordinate (i1) at (-.27,1.39);
\coordinate (c0) at (1.09,.96); \coordinate (c1) at (1.55,.14);
\coordinate (i2) at (1.38,-.76); \coordinate (b0) at (.68,-1.25);
\coordinate (b1) at (-.83,-1.25);
\foreach \v in {a1,i1,c0,c1,i2,b0} {\draw[thin] (i0)--(\v);}
\draw[->] (i0)--(a0) node[midway,left] {$e_a$};
\draw[->] (a0)--(a1) node[midway,left] {$\alpha$};
\draw[->] (a1)--(i1) node[pos=.40,above=1pt,xshift=-1.5pt] {$e_a^{-1}$};
\draw[->] (i1)--(c0) node[midway,above] {$e_c$};
\draw[->] (c0)--(c1) node[midway,right] {$\gamma$};
\draw[->] (c1)--(i2) node[midway,right] {$e_c^{-1}$};
\draw[->] (i2)--(b0) node[midway,below right] {$e_b$};
\draw[->] (b0)--(b1) node[midway,below] {$\beta$};
\draw[->] (b1)--(i0) node[midway,below left] {$e_b^{-1}$};
\foreach \v/\lab/\pos in {i0/p_i/left,a0/a/left,a1/a/above left,i1/p_i/above,c0/c/above right,c1/c/right,i2/p_i/right,b0/b/below,b1/b/below}
 {\fill (\v) circle (1.1pt) node[\pos=3pt] {$\lab$};}
\end{scope}
\end{tikzpicture}
\end{center}
The sum of triangles is
\[
 \Delta_{p_i a a}+\Delta_{p_i a p_i}+\Delta_{p_i p_i c}
 +\Delta_{p_i c c}+\Delta_{p_i c p_i}+\Delta_{p_i p_i b}
 +\Delta_{p_i b b}.
\]
Write $S_{p_i}$ for this sum. Its boundary is
\[\begingroup
 \partial S_{p_i}
 =e_a+[\alpha]+e_a^{-1}+e_c+[\gamma]+e_c^{-1}
   +e_b+[\beta]-e_b.
\endgroup\]
% Scan p. 14: the written boundary puts beta in the c-group and gamma
% in the b-group, whereas the drawing labels the c-loop gamma and the
% b-loop beta. The displayed sum and the drawing each follow the scan.
In order to cancel the terms $[e_a]+[e_a^{-1}]$ and
$[e_c]+[e_c^{-1}]$, we subtract two degenerate simplices $\Delta_a$ and
$\Delta_c$, given below. Write $[pp]$ for the constant edge at $p$.
\[
\begin{aligned}
 \Delta_a &: \quad e_0=e_2=p_i \;\text{\rule[.5ex]{1cm}{.4pt}}\;e_1=a,
 &\partial\Delta_a&=[e_a]+[e_a^{-1}]-[aa],\\
 \Delta_c &: \quad e_0=e_2=p_i \;\text{\rule[.5ex]{1cm}{.4pt}}\;e_1=c,
 &\partial\Delta_c&=[e_c]+[e_c^{-1}]-[cc].
\end{aligned}
\]
% Scan pp. 14--15: the drawn repeated vertex is p_i, although the written
% boundaries use the constant edges [aa] and [cc]. Both readings are retained.
Let $\Delta_{\mathrm{cst},x}$ denote the constant $2$-simplex at $x$.
Then $\partial\Delta_{\mathrm{cst},x}=[xx]-[xx]+[xx]=[xx]$.

% CamScanner, p. 15.
We verify that
\[
 C_{p_i}^{\mathrm{sing}}= S_{p_i} -\Delta_a-\Delta_c-\Delta_{\mathrm{cst},a}-\Delta_{\mathrm{cst},c}
\]
satisfies
$\partial C_{p_i}^{\mathrm{sing}}=[\alpha]+[\beta]+[\gamma]$.
Now consider the image of $C_{p_i}^{\mathrm{sing}}$ under the chain map
\[
 \Phi_\#\colon C_2^{\mathrm{sing}}(\Sigma,\Z)
 \longrightarrow C_2(\pi_1(\Sigma,x_0),\Z)
\]
induced by the paths chosen above. A straightforward computation gives
\[
\begin{aligned}
 \Phi_\#(C_{p_i}^{\mathrm{sing}})
  ={}&[\widetilde e_a\mid\widetilde\alpha]
     +[\widetilde e_a\widetilde\alpha\mid\widetilde e_a^{-1}]
     +[\widetilde e_a\widetilde\alpha\widetilde e_a^{-1}\mid\widetilde e_c]\\
   &+[\widetilde e_a\widetilde\alpha\widetilde e_a^{-1}\widetilde e_c
       \mid\widetilde\gamma]
     +[\widetilde e_a\widetilde\alpha\widetilde e_a^{-1}\widetilde e_c
          \widetilde\gamma\mid\widetilde e_c^{-1}]\\
   &+\cdots+
     [\widetilde e_a\widetilde\alpha\widetilde e_a^{-1}\widetilde e_c
       \widetilde\gamma\widetilde e_c^{-1}\widetilde e_b\mid\widetilde\beta]\\
   &-[\widetilde e_a\mid\widetilde e_a^{-1}]
    -[\widetilde e_c\mid\widetilde e_c^{-1}].
\end{aligned}
\]
% The final term of this display reads [e_a | e_c^{-1}] on p. 15.
Here, for an arc $e$ from $x$ to $y$, $\widetilde e$ is the loop
$\gamma_x e\gamma_y^{-1}$. By our choice,
$\widetilde e_a=\widetilde e_b=\widetilde e_c=1\in\pi_1(\Sigma,x_0)$,
and all bars containing $1$ are zero. Thus
\[
 \Phi_\#(C_{p_i}^{\mathrm{sing}})
  =[\widetilde\alpha\mid\widetilde\gamma]
    +[\widetilde\alpha\widetilde\gamma\mid\widetilde\beta].
\]
Here $\widetilde\alpha\widetilde\gamma\widetilde\beta=1$.

For a collar, we use the following picture.
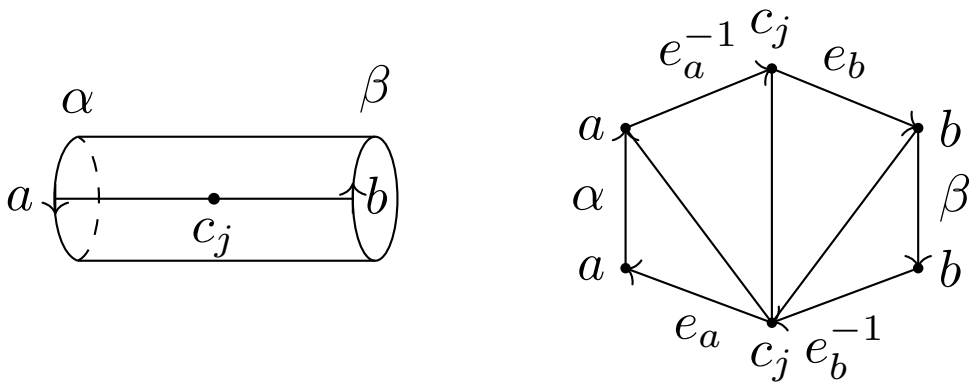
\begin{center}
\begin{tikzpicture}[scale=.82,every node/.style={font=\small}]
\begin{scope}[xshift=-1.4cm]\decCollarShape
\draw (-.18,0)--(2.22,0);\fill (1.1,0) circle (1.35pt) node[below] {$c_j$};
\draw[->] (-.18,.12)--(-.18,-.13);\draw[->] (2.22,-.12)--(2.22,.13);
\node[left] at (-.19,0) {$a$};\node[above] at (0,.53) {$\alpha$};
\node at (2.41,.03) {$b$};\node[above] at (2.4,.53) {$\beta$};
\end{scope}
\begin{scope}[xshift=4.2cm]
\coordinate (C) at (0,-1);\coordinate (D) at (0,1.05);
\coordinate (a) at (-1.18,-.56);\coordinate (aa) at (-1.18,.57);
\coordinate (b) at (1.18,-.56);\coordinate (bb) at (1.18,.57);
\foreach \v in {aa,D,bb} {\draw (C)--(\v);}
\draw[->] (C)--(a) node[midway,below] {$e_a$};
\draw[->] (a)--(aa) node[midway,left] {$\alpha$};
\draw[->] (aa)--(D) node[midway,above] {$e_a^{-1}$};
\draw[->] (D)--(bb) node[midway,above] {$e_b$};
\draw[->] (bb)--(b) node[midway,right] {$\beta$};
\draw[->] (b)--(C) node[midway,below] {$e_b^{-1}$};
\foreach \v/\lab/\pos in {C/c_j/below,D/c_j/above,a/a/left,aa/a/left,bb/b/right,b/b/right}
 {\fill (\v) circle (1.2pt) node[\pos] {$\lab$};}
\end{scope}
\end{tikzpicture}
\end{center}
Using the same construction, we pick the singular chain
\[
 C_{c_j}^{\mathrm{sing}}=
 \Delta_{c_j a a}+\Delta_{c_j a c_j}+\Delta_{c_j c_j b}
 +\Delta_{c_j b b}-\Delta_a-\Delta_{\mathrm{cst},a},
\]
with $\Delta_a$ given by the folded triangle
$e_0=e_2=c_j, e_1=a$.

% CamScanner, p. 16.
Then $\partial C_{c_j}^{\mathrm{sing}}=[\alpha]+[\beta]$.
To compute $\Phi_\# C_{c_j}^{\mathrm{sing}}$, there are two
possibilities. If the spanning tree passes through this collar,
then the local picture is as follows.
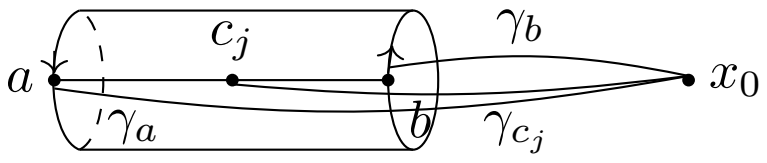
\begin{center}
\begin{tikzpicture}[every node/.style={font=\small},scale=.92]
\decCollarShape
\draw (-.18,0)--(2.22,0);
\draw (4.38,.03) to[bend right=10] (2.22,.09);
\draw (4.38,.03) to[bend left=6] (1.1,-.03);
\draw (4.38,.03) to[bend left=9] (-.18,-.06);
\foreach \x/\lab/\pos in {-.18/a/left,1.1/c_j/above,2.22/b/below right,4.38/x_0/right}
 {\fill (\x,0) circle (1.3pt) node[\pos] {$\lab$};}
\node[above] at (3.17,.12) {$\gamma_b$};
\node[below] at (3.15,-.08) {$\gamma_{c_j}$};
\node[below] at (.39,-.07) {$\gamma_a$};
\draw[->] (-.18,.21)--(-.18,.05);\draw[->] (2.22,.05)--(2.25,.25);
\end{tikzpicture}
\end{center}
We have $\widetilde e_a=\widetilde e_b=1$. Thus
$\Phi_\# C_{c_j}^{\mathrm{sing}}=[\widetilde\alpha\mid\widetilde\beta]$,
and here $\widetilde\alpha\widetilde\beta=1$.

If the spanning tree does not intersect this collar, then the
corresponding curve in the pants decomposition is necessarily
nonseparating. Without loss of generality, suppose that $\gamma_{c_j}$
is chosen as below.
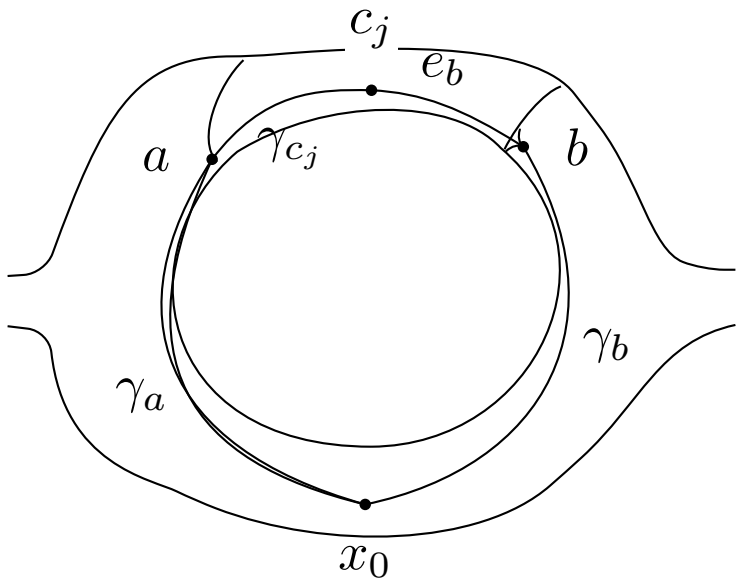
\begin{center}
\begin{tikzpicture}[scale=.83,every node/.style={font=\small}]
\draw[rounded corners] (-2.9,.05)--(-2.6,.07) .. controls (-2.15,1.3) and (-1.9,1.8) .. (-.95,1.8)
 .. controls (.32,1.91) and (1.32,1.88) .. (1.72,1.37)
 .. controls (2.13,.82) and (2.23,.26) .. (2.64,.1)--(2.9,.1);
\draw[rounded corners] (-2.9,-.35)--(-2.57,-.39) .. controls (-2.45,-1.46) and (-1.75,-1.57) .. (-1.4,-1.74)
 .. controls (-.35,-2.14) and (.86,-2.11) .. (1.55,-1.51)
 .. controls (2.15,-.96) and (2.29,-.47) .. (2.9,-.34);
\draw (0,-1.31) .. controls (-1.75,-1.31) and (-1.96,.28) .. (-1.07,1.04)
 .. controls (-.36,1.48) and (.65,1.48) .. (1.03,1.07)
 .. controls (2.03,.22) and (1.32,-1.3) .. (0,-1.31);
\draw (-1.23,.96) .. controls (-1.4,1.13) and (-1.22,1.58) .. (-1.02,1.77);
\draw (1.06,1.06) .. controls (1.17,1.28) and (1.38,1.52) .. (1.51,1.56);
\draw (-.05,-1.77) .. controls (-1.46,-1.43) and (-2.02,-.64) .. (-1.27,.98)
 node[pos=.49,left] {$\gamma_a$};
\draw (-.05,-1.77) .. controls (-1.69,-1.31) and (-2.07,-.24) .. (-1.27,.98)
 .. controls (-.86,1.52) and (-.44,1.54) .. (0,1.53);
\draw (-.05,-1.77) .. controls (1.39,-1.47) and (2.03,-.31) .. (1.21,1.08)
 node[pos=.58,right] {$\gamma_b$};
\draw[->] (0,1.53) .. controls (.4,1.51) and (.72,1.39) .. (1.21,1.08) node[midway,above] {$e_b$};
\foreach \x/\y/\lab/\pos in {-.05/-1.77/x_0/below,-1.27/.98/a/left,0/1.53/c_j/above,1.21/1.08/b/right}
 {\fill (\x,\y) circle (1.3pt) node[\pos=7pt,fill=white,inner sep=.7pt] {$\lab$};}
\node[below] at (-.64,1.39) {$\gamma_{c_j}$};
\end{tikzpicture}
\end{center}
Then $\widetilde e_a=1$, and the chain is
\[
 \Phi_\# C_{c_j}^{\mathrm{sing}}
 =[\widetilde\alpha\mid\widetilde e_b]
  +[\widetilde\alpha\widetilde e_b\mid\widetilde\beta].
\]
We also have the relation
$\widetilde\beta=\widetilde e_b^{-1}\widetilde\alpha^{-1}\widetilde e_b$.

% CamScanner, p. 17.
Now set
\[
 C_\Sigma^{\mathrm{sing}}=
 \sum_{i=1}^{2g-2}C_{p_i}^{\mathrm{sing}}
 -\sum_{j=1}^{3g-3}C_{c_j}^{\mathrm{sing}}.
\]
Each pair of pants $P_i$ has the same orientation as the surface, and
each collar $C_j$ has the opposite orientation, as in the figure below.
Then $\partial C_\Sigma^{\mathrm{sing}}=0$, and this gives the
fundamental class $[\Sigma]_{\mathrm{sing}}$ in $H_2(\Sigma,\Z)$.
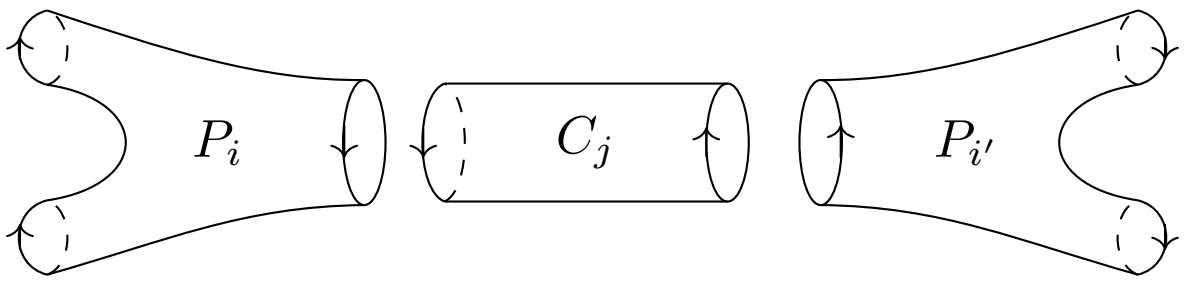
\begin{center}
\begin{tikzpicture}[scale=.78,every node/.style={font=\small}]
\begin{scope}[xshift=-3.3cm]
\decPantsShape
\draw[->] (-1.68,.7)--(-1.68,.9);\draw[->] (-1.68,-.91)--(-1.68,-.69);
\draw[->] (1.07,.15)--(1.07,-.13);\node at (0,0) {$P_i$};
\end{scope}
\begin{scope}[xshift=-1.38cm]\decCollarShape
\draw[->] (-.18,.12)--(-.18,-.13);\draw[->] (2.22,-.12)--(2.22,.13);
\node at (1.2,0) {$C_j$};\end{scope}
\begin{scope}[shift={(3.05,0)},xscale=-1]\decPantsShape
\draw[->] (-1.68,.9)--(-1.68,.7);\draw[->] (-1.68,-.69)--(-1.68,-.91);
\draw[->] (1.07,-.13)--(1.07,.15);\node at (0,0) {$P_{i'}$};
\end{scope}
\end{tikzpicture}
\end{center}
We will use $\Phi_\# C_\Sigma^{\mathrm{sing}}$ as an explicit
representative of $[\Sigma]\in H_2(\pi_1(\Sigma,x_0),\Z)$ in later
computations.

We need a two-step passage
\[
 H_2(\pi_1(\Sigma,x_0),\Z)
 \xrightarrow{\rho_*}H_2(\mathrm{SL}_2(F),\Z)
 \xrightarrow{\iota_*}H_2(\mathrm{SL}(F),\Z)\cong K_2(F).
\]
The first step is induced by the chain map
$\rho_\#([g\mid h])=[\rho(g)\mid\rho(h)]$.
The second step sends $H_2(\mathrm{SL}_2(F),\Z)$ to $K_2(F)$,
which has a presentation by Steinberg symbols~\cite[III.6.1]{Weibel}.

% CamScanner, p. 18.
In fact, the map $\iota_*\colon H_2(\mathrm{SL}_2(F),\Z)\to K_2(F)$
is described by the Moore cocycle~\cite[\S9]{Moore68}. This cocycle
can be thought of as a map from $C_2(\mathrm{SL}_2(F),\Z)$ to $K_2(F)$
that descends to $H_2(\mathrm{SL}_2(F),\Z)$. For $g\in\mathrm{SL}_2(F)$,
set
\[
 x(g)=
 \begin{cases}
  g_{21},&g_{21}\ne0,\\
  g_{22},&g_{21}=0.
 \end{cases}
\]
Write
\begin{equation}\label{dec-moore-cocycle}
 \mu(g,h)=\left\{\frac{x(gh)}{x(h)},\frac{x(gh)}{x(g)}\right\}.
\end{equation}
With this choice, $\iota_*$ is described by
\[
 \mu_*\colon\left[\sum_i n_i[g_i\mid h_i]\right]
 \longmapsto\sum_i n_i\mu(g_i,h_i).
\]
With this machinery, we can compute
$\eta_\rho:=\iota_*\rho_*[\Sigma]$.

\begin{lemma}\label{dec-conjugation-homotopy}
Conjugation in a group $G$ acts trivially on $H_2(G,\Z)$.
At the chain level, for $s\in G$, denote by $(\operatorname{Ad}_s)_\#$
the action
\[
 (\operatorname{Ad}_s)_\#([g\mid h])
  =[sgs^{-1}\mid shs^{-1}].
\]
Then $(\operatorname{Ad}_s)_\#-\mathrm{id}=\partial H+H\partial$,
with the homotopy $H$ given on $C_1(G,\Z)$ by
\[
 H[g]=[sgs^{-1}\mid s]-[s\mid g].
\]
\end{lemma}
\begin{proof}
See~\cite[proof of Lemma~5.4]{Dupont01} for the bar homotopy
for inner conjugation.
\end{proof}
Now we can compute the difference between $\eta_{\mathcal F_s^\gamma\rho}$
and $\eta_\rho$.

% CamScanner, p. 19.
\begin{lemma}\label{dec-twist-variation}
Fix an oriented simple closed curve $\gamma$ on the surface $\Sigma$.
Denote by $\eta_\rho$ and $\eta_{\mathcal F_s^\gamma\rho}$ the classes
in $K_2(F)$ associated to the representations $\rho$ and
$\mathcal F_s^\gamma\rho$ of $\pi_1(\Sigma,x_0)$ in
$\mathrm{SL}_2(F)$, respectively. Suppose that $\rho(\gamma)$ has
eigenvalues $q,q^{-1}\in F^\times$ with $q^2\ne1$, and take $s\in F^\times$,
and the twist flow acts by $s$ on the $q$-eigenspace and by $s^{-1}$ on the
$q^{-1}$-eigenspace when crossing in the direction of $r$.
Then
\[
 \eta_{\mathcal F_s^\gamma\rho}-\eta_\rho=2\{q,s\}.
\]
\end{lemma}
% Scan p. 19 writes q ne 1. Distinct eigenvalues would require q^2 ne 1.
\begin{proof}
We divide the proof into two cases according to whether $\gamma$ is
separating or nonseparating.

When $\gamma$ is separating, as discussed above, we can find a chain
$C_\Sigma=C_1+C_2$ resulting from
$\Sigma\setminus\gamma=\Sigma_1\sqcup\Sigma_2$, with
$\partial C_1=-[\gamma]$ and $\partial C_2=[\gamma]$.
Suppose that the twist fixes the representation on $\pi_1(\Sigma_1)$
and acts by conjugation on $\pi_1(\Sigma_2)$. Using the fact that
conjugation induces the identity on $H_2$, we may further suppose that
\[
 \rho(\widetilde\gamma)=\begin{pmatrix}q&0\\0&q^{-1}\end{pmatrix},
\]
where $\widetilde\gamma$ is the loop $\gamma$ based at $x_0$ using a
path as above. Then the conjugating matrix is
$S=\left(\begin{smallmatrix}s&0\\0&s^{-1}\end{smallmatrix}\right)$.
Thus
\[
\begin{aligned}
 \eta_\rho&=\mu\bigl(\rho_\#(C_1)+\rho_\#(C_2)\bigr),\\
 \eta_{\mathcal F_s^\gamma\rho}
  &=\mu\bigl(\rho_\#(C_1)
                +(\operatorname{Ad}_S)_\#\rho_\#(C_2)\bigr)\\
  &=\mu\bigl(\rho_\#(C_1)+\rho_\#(C_2)
     +\partial H(\rho_\#(C_2))+H(\partial\rho_\#(C_2))\bigr).
\end{aligned}
\]
Since $\mu$ descends to homology, $\mu(\partial c)=0$ for every
$3$-chain $c$. Thus
\[
\begin{aligned}
 \eta_{\mathcal F_s^\gamma\rho}-\eta_\rho
 &=\mu\bigl(\partial H(\rho_\#(C_2))+H(\partial\rho_\#(C_2))\bigr)\\
 &=\mu\bigl(H(\rho_\#(\partial C_2))\bigr)
  =\mu\bigl(H(\rho_\#([\widetilde\gamma]))\bigr)\\
 &=\mu\!\left(H\!\left[\begin{pmatrix}q&0\\0&q^{-1}\end{pmatrix}\right]\right)\\
 &=\mu\!\left(\begin{pmatrix}q&0\\0&q^{-1}\end{pmatrix},
              \begin{pmatrix}s&0\\0&s^{-1}\end{pmatrix}\right)
 -\mu\!\left(\begin{pmatrix}s&0\\0&s^{-1}\end{pmatrix},
              \begin{pmatrix}q&0\\0&q^{-1}\end{pmatrix}\right)\\
 &=2\{q,s\}.
\end{aligned}
\]

% CamScanner, p. 20. The proof continues on p. 21.
If $\gamma$ is nonseparating, we pick a compatible pants decomposition
$\mathcal P$ and a minimal spanning tree of the trivalent graph
$\Gamma$ dual to $\mathcal P$ that does not intersect $\gamma$.
Then $[\Sigma]$ is represented by
\[
 C_\Sigma=\sum_i\Phi_\# C_{p_i}^{\mathrm{sing}}
              -\sum_j\Phi_\# C_{c_j}^{\mathrm{sing}}.
\]
Suppose $C_1$ is the collar containing $\gamma$. All the elements in
the other terms of the bar chain $C_\Sigma$ are represented by loops
in $\pi_1(\Sigma\setminus\gamma,x_0)$, so they have the same image
under $\rho$ and $\mathcal F_s^\gamma\rho$. Thus we focus on the term
$\Phi_\# C_{c_1}^{\mathrm{sing}}$, which, by the argument above, is
\[
 [\widetilde\gamma\mid\widetilde e]
   +[\widetilde\gamma\widetilde e\mid\widetilde\beta],
 \qquad \widetilde\beta
   =\widetilde e^{-1}\widetilde\gamma^{-1}\widetilde e.
\]
Here $\widetilde e$ is a simple loop based at $x_0$ and intersects
$\gamma$ only once. Hence
\[
\begin{aligned}
 \eta_{\mathcal F_s^\gamma\rho}-\eta_\rho
 =\mu\bigl(&-[(\mathcal F_s^\gamma\rho)(\widetilde\gamma)
                  \mid(\mathcal F_s^\gamma\rho)(\widetilde e)]\\
           &-[(\mathcal F_s^\gamma\rho)(\widetilde\gamma\widetilde e)
                  \mid(\mathcal F_s^\gamma\rho)(\widetilde\beta)]\\
           &+[\rho(\widetilde\gamma)\mid\rho(\widetilde e)]
             +[\rho(\widetilde\gamma\widetilde e)\mid
               \rho(\widetilde\beta)]\bigr).
\end{aligned}
\]
Without loss of generality, assume that $\rho$ has already been
conjugated so that
$\rho(\widetilde\gamma)=
 \left(\begin{smallmatrix}q&0\\0&q^{-1}\end{smallmatrix}\right)$.
By the definition of the twist,
\[
 (\mathcal F_s^\gamma\rho)(\widetilde\gamma)=\rho(\widetilde\gamma),
 \qquad
 (\mathcal F_s^\gamma\rho)(\widetilde\beta)=\rho(\widetilde\beta),
 \qquad
 (\mathcal F_s^\gamma\rho)(\widetilde e)
   =\begin{pmatrix}s^{-1}&0\\0&s\end{pmatrix}\rho(\widetilde e).
\]
The inverse in $D(s^{-1})$ comes from traversing $r$ backwards.
The minus sign in front of the collar chain comes from its orientation. Write $D(x)$ for the diagonal matrix
$\left(\begin{smallmatrix}x&0\\0&x^{-1}\end{smallmatrix}\right)$,
and set $T=\rho(\widetilde e)$.

% CamScanner, 3 December 2026, p. 21. Continuation of the proof on p. 20.
Then the difference is
\[
\begin{aligned}
\mu\bigl(&-[D(q)\mid D(s^{-1})T]
 -[D(q)D(s^{-1})T\mid T^{-1}D(q^{-1})T] \\
 &+[D(q)\mid T]+[D(q)T\mid T^{-1}D(q^{-1})T]\bigr).
\end{aligned}
\]
Here
\[
 \mathcal F_s^\gamma\rho(\widetilde e)
 =\begin{pmatrix}s^{-1}&0\\0&s\end{pmatrix}\rho(\widetilde e),
\]
because, by our convention, $C^{\mathrm{sing}}_{c_j}$ is chosen to
represent the collar with the opposite orientation. Thus $\widetilde e$
is the dual curve of $\gamma$ that crosses $\gamma$ in the negative
direction, so the twist acts by
\[
 \begin{pmatrix}s^{-1}&0\\0&s\end{pmatrix}\rho(\widetilde e)
 \quad\text{instead of}\quad
 \rho(\widetilde e)\begin{pmatrix}s&0\\0&s^{-1}\end{pmatrix}.
\]
The difference of the two classes is therefore
\[
\begin{aligned}
\mu\bigl(&-[D(q)\mid D(s^{-1})T]
 -[D(q)D(s^{-1})T\mid T^{-1}D(q^{-1})T] \\
 &+[D(q)\mid T]+[D(q)T\mid T^{-1}D(q^{-1})T]\bigr).
\end{aligned}
\]
Write
\[
\begin{aligned}
 z={}&-[D(q)\mid D(s^{-1})T]
 -[D(q)D(s^{-1})T\mid T^{-1}D(q^{-1})T] \\
 &+[D(q)\mid T]+[D(q)T\mid T^{-1}D(q^{-1})T].
\end{aligned}
\]
For simplicity, write $A=D(q)$, $S=D(s^{-1})$, and $B=T^{-1}A^{-1}T$.
Then
\[
 z=-[A\mid ST]-[AST\mid B]+[A\mid T]+[AT\mid B].
\]
Set $W=[S\mid A\mid T]+[S\mid AT\mid B]-[A\mid S\mid T]$.
A straightforward calculation shows that
\[
 z=\partial W-[A\mid S]+[S\mid A].
\]
Thus
\[
\begin{aligned}
 \eta_{\mathcal F_s^\gamma\rho}-\eta_\rho
 &=\mu(z)=\mu\bigl(\partial W-[A\mid S]+[S\mid A]\bigr)\\
 &=-\mu\bigl([D(q)\mid D(s^{-1})]-[D(s^{-1})\mid D(q)]\bigr)\\
 &=-2\{q,s^{-1}\}=2\{q,s\}.\qedhere
\end{aligned}
\]
\end{proof}

% Scan p. 22
Since
$\rho_{\mathrm{unit}}=\mathcal F^{\mathcal P}_{E_1^{-1},\ldots,E_n^{-1}}
\rho_{\mathrm{taut}}$, applying Lemma~\ref{dec-twist-variation} to this
multitwist gives
\[
 \eta_{\mathrm{unit}}-\eta_{\mathrm{taut}}
 =\sum_{i=1}^{n}2\{Q_i^2,E_i^{-1}\}.
\]
All these computations hold over $N=\Q(Q_1,\ldots,Q_n,E_1,\ldots,E_n)$ for the rational models above,
and hence over $L$ by functoriality. We conclude the following.

\begin{corollary}\label{dec-cor-twist-difference}
The difference of the two classes $\eta_{\mathrm{taut}}$ and
$\eta_{\mathrm{unit}}$ in $K_2$ is
\[
 \eta_{\mathrm{taut}}-\eta_{\mathrm{unit}}
 =\sum_{i=1}^n4\{Q_i,E_i\}.
\]
\end{corollary}

The following lemma will be useful for later computations.
\begin{lemma}\label{dec-lem-conjugation-symbol}
Denote by $H_s$ the homotopy between the chain maps on
$C_*(\mathrm{SL}_2(F),\Z)$ satisfying
\[
 (\operatorname{Ad}_s)_*-\mathrm{id}=\partial H_s+H_s\partial,
 \qquad H_s([g])=[sgs^{-1}\mid s]-[s\mid g].
\]
Suppose $g$ is diagonalizable, with $g=uDu^{-1}$,
$D=\begin{pmatrix}q&0\\0&q^{-1}\end{pmatrix}$, and $q^2\ne1$.
Then $\mu(H_s([g]))$ can be written as $\{q,R(g,s)\}$ for some
$R(g,s)\in F^\times$.
\end{lemma}

\begin{proof}
For simplicity, write $h=sgs^{-1}$. Setting
\[
 W=[h\mid s\mid u]-[s\mid g\mid u]+[s\mid u\mid D],
\]
we have
\[
 \partial W=H_{su}([D])-H_u([D])-H_s([g]).
\]
Using the fact that $\mu(\partial W)=0$, we have
\[
 \mu(H_s([g]))=\mu\bigl(H_{su}([D])-H_u([D])\bigr).
\]
Thus we have reduced to the case where $g=D$ is diagonal.
Consider $H_u([D])=[uDu^{-1}\mid u]-[u\mid D]$. Write
\[
 u=\begin{pmatrix}a&b\\ c&d\end{pmatrix}.
\]
Then
\[
 uDu^{-1}=\begin{pmatrix}
  qad-q^{-1}bc &(q^{-1}-q)ab\\
  (q-q^{-1})cd &q^{-1}ad-qbc
 \end{pmatrix}.
\]
% Scan p. 23
By definition, we have
\[
\begin{aligned}
 \mu(H_u([D]))
 &=\left\{\frac{x(uD)}{x(u)},\frac{x(uD)}{x(uDu^{-1})}\right\}
   -\left\{\frac{x(uD)}{x(D)},\frac{x(uD)}{x(u)}\right\}\\
 &=\left\{\frac{x(uD)}{x(u)},\frac{x(uD)^2}{x(D)x(uDu^{-1})}\right\}.
\end{aligned}
\]
By hypothesis, $q-q^{-1}\ne0$. If $c\ne0$ and $d\ne0$, then
\[
 x(uD)=qc,\qquad x(D)=q^{-1},\qquad x(u)=c,\qquad
 x(uDu^{-1})=(q-q^{-1})cd.
\]
Hence
\[
 \mu(H_u([D]))=
 \left\{q,\frac{q^2c}{(1-q^{-2})d}\right\}
 =\left\{q,\frac{c}{(1-q^{-2})d}\right\}.
\]
If $c=0$, then $d\ne0$ and
\[
 x(uD)=q^{-1}d,\quad x(uDu^{-1})=q^{-1}ad-qbc=q^{-1}ad=q^{-1},
 \quad x(D)=q^{-1},\quad x(u)=d.
\]
Thus
\[
 \mu(H_u([D]))=\left\{q^{-1},\frac{q^{-2}d^2}{q^{-1}q^{-1}}\right\}
 =\{q^{-1},d^2\}=\{q,d^{-2}\}.
\]
If $d=0$, then $c\ne0$ and
\[
 x(uD)=qc,\qquad x(uDu^{-1})=-qbc=q,\qquad x(D)=q^{-1},\qquad x(u)=c.
\]
Thus
\[
 \mu(H_u([D]))=\left\{q,\frac{q^2c^2}{q^{-1}q}\right\}=\{q,c^2\}.
\]
We conclude that $\mu(H_u([D]))$ is always of the form
$\{q,R(D,u)\}$. Since
$\mu(H_s([g]))=\mu(H_{su}([D]))-\mu(H_u([D]))$, this proves the lemma.
\end{proof}

Recall that $\rho_{\mathrm{unit}}$ is a representation of
$\pi_1(\Sigma)$ that can be conjugated to a representation into
$\mathrm{SL}_2(\Q(Q_1,\ldots,Q_n))$. It sends the elements of
$\pi_1(\Sigma)$ represented by curves $\alpha_e$ of the pants
decomposition to matrices conjugate to
\[
 \begin{pmatrix}Q_e^2&0\\0&Q_e^{-2}\end{pmatrix}.
\]

% Scan p. 24
For the class $\eta_{\mathrm{unit}}$, we have the following computation.
\begin{lemma}\label{dec-lem-sum-symbols}
For $\rho_{\mathrm{unit}}:\pi_1(\Sigma)\to
\mathrm{SL}_2(\Q(Q_1,\ldots,Q_n))$ as above, the class
$\eta_{\mathrm{unit}}$ can be written in the form
\[
 \sum_{i=1}^n\{Q_i^2,R_i\},\qquad
 R_i\in\Q(Q_1,\ldots,Q_n)^\times .
\]
\end{lemma}
\begin{proof}
Write $\rho=\rho_{\mathrm{unit}}$ in its model over $M=\Q(Q_1,\ldots,Q_n)$.
The class $\eta_{\mathrm{unit}}$ is defined by
$\iota_*\rho_*([\Sigma])$ and can be calculated by
$\mu\bigl(\rho_\#\Phi_\#(C_\Sigma^{\mathrm{sing}})\bigr)$, where
\[
 C_\Sigma^{\mathrm{sing}}=\sum_{i=1}^{2g-2}C^{\mathrm{sing}}_{p_i}
 -\sum_{j=1}^{3g-3}C^{\mathrm{sing}}_{c_j}
\]
is the cycle we constructed above. We will show that the class in
$K_2$ given by each term is of the form $\sum_i\{Q_i^2,R_i\}$. Here, only the sum is required to be a cycle.

For a pair of pants $P_i$, we know from the discussion above that
$\Phi_\#(C^{\mathrm{sing}}_{p_i})$ is of the form
\[
 [\widetilde\alpha\mid\widetilde\gamma]
 +[\widetilde\alpha\widetilde\gamma\mid\widetilde\beta],
\]
where $\widetilde\alpha,\widetilde\beta,\widetilde\gamma$ are elements of
$\pi_1(\Sigma)$ representing boundary loops of $P_i$, and
$\widetilde\alpha\widetilde\gamma\widetilde\beta=1$.
By construction of $\rho_{\mathrm{unit}}$, the matrices
$\rho(\widetilde\alpha),\rho(\widetilde\gamma),\rho(\widetilde\beta)$
are diagonalizable with eigenvalues
$\{Q_i^2,Q_i^{-2}\},\{Q_j^2,Q_j^{-2}\},\{Q_k^2,Q_k^{-2}\}$,
respectively, with $1\le i,j,k\le n$. Its contribution is
\[
 \mu\bigl([\rho(\widetilde\alpha)\mid\rho(\widetilde\gamma)]
 +[\rho(\widetilde\alpha)\rho(\widetilde\gamma)\mid\rho(\widetilde\beta)]\bigr),
 \qquad
 \rho(\widetilde\alpha)\rho(\widetilde\gamma)\rho(\widetilde\beta)=I_2 .
\]
Write $A=\rho(\widetilde\alpha)$, $B=\rho(\widetilde\gamma)$ and
$C=\rho(\widetilde\beta)$. The evaluation to compute is
$\mu([A\mid B]+[AB\mid C])$.
Fix $S$ such that
\[
 SAS^{-1}=\begin{pmatrix}Q_i^2&0\\0&Q_i^{-2}\end{pmatrix}.
\]
% The handwritten p. 24 has E_i here. It uses Q_i both immediately
% above and at the start of the diagonal computation on p. 25.
Then, by $(\operatorname{Ad}_S)_\#-\mathrm{id}=H_S\partial+\partial H_S$,
% Scan p. 25
we have
\[
\begin{aligned}
 \mu([A\mid B]+[AB\mid C])
 ={}&\mu\bigl([SAS^{-1}\mid SBS^{-1}]
              +[SABS^{-1}\mid SCS^{-1}]\bigr)\\
    &-\mu(H_S([A]))-\mu(H_S([B]))-\mu(H_S([C])).
\end{aligned}
\]
By Lemma~\ref{dec-lem-conjugation-symbol}, we already know that terms
like $\mu(H_S([A]))$ have the form $\{Q_i^2,R_i\}$. Thus it remains
to compute the first term. This allows us to reduce to the case where
$A$ is diagonal. In this case,
\[
 A=\begin{pmatrix}Q_i^2&0\\0&Q_i^{-2}\end{pmatrix},\qquad
 B=\begin{pmatrix}a&b\\c&d\end{pmatrix},
 \qquad C=B^{-1}A^{-1}
 =\begin{pmatrix}Q_i^{-2}d&-Q_i^2 b\\-Q_i^{-2}c&Q_i^2a\end{pmatrix}
\]
and
\[
 AB=\begin{pmatrix}Q_i^2a&Q_i^2b\\Q_i^{-2}c&Q_i^{-2}d\end{pmatrix}.
\]
If $c\ne0$, then
\[
\begin{aligned}
 \mu([A\mid B])
 &=\left\{\frac{x(AB)}{x(B)},\frac{x(AB)}{x(A)}\right\}
 =\left\{\frac{Q_i^{-2}c}{c},\frac{Q_i^{-2}c}{Q_i^{-2}}\right\}\\
 &=\{Q_i^{-2},c\}=\{Q_i^2,c^{-1}\}.
\end{aligned}
\]
If $c=0$, then
\[
\begin{aligned}
 \mu([A\mid B])
 &=\left\{\frac{x(AB)}{x(B)},\frac{x(AB)}{x(A)}\right\}
 =\left\{\frac{Q_i^{-2}d}{d},\frac{Q_i^{-2}d}{Q_i^{-2}}\right\}\\
 &=\{Q_i^{-2},d\}=\{Q_i^2,d^{-1}\}.
\end{aligned}
\]
Thus $\mu([A\mid B])$ is always of the desired form.
Using $ABC=I_2$, the second term is $[C^{-1}\mid C]$.
For any $G=\left(\begin{smallmatrix}a&b\\ c&d\end{smallmatrix}\right)$
in $\mathrm{SL}_2(M)$, formula~\eqref{dec-moore-cocycle} gives
\[\begingroup
 \mu(G^{-1},G)=
 \begin{cases}
  \{c^{-1},-c^{-1}\}=0,&c\ne0,\\
  \{d^{-1},d\}=\{d,-1\},&c=0.
 \end{cases}
\endgroup\]
In the second case $d$ is an eigenvalue. Thus for any boundary
holonomy both $\mu(G^{-1},G)$ and $\mu(G,G^{-1})$ vanish, since
$\{w^2,-1\}=\{w,1\}=0$ and the eigenvalue is $Q_i^2$. Thus $\mu([C^{-1}\mid C])$ is also of the
form $\{Q_k^2,R_k\}$. This finishes the argument for
$\mu\bigl(\rho_\#\Phi_\#(C^{\mathrm{sing}}_{p_i})\bigr)$.

% Scan p. 26
We now consider the terms for the collars. If the chosen spanning tree
passes through this region, then, by the discussion above,
\[
 \Phi_\#(C^{\mathrm{sing}}_{c_j})
 =[\widetilde\alpha\mid\widetilde\alpha^{-1}].
\]
Then
$\rho_{\mathrm{unit}\,\#}\Phi_\#(C^{\mathrm{sing}}_{c_j})=[A\mid A^{-1}]$,
where $A=\rho_{\mathrm{unit}}(\widetilde\alpha)$. The same argument shows that this term is zero.

If the spanning tree does not pass through this collar region, then
\[
 \Phi_\#(C^{\mathrm{sing}}_{c_j})
 =[\widetilde\alpha\mid\widetilde e_b]
  +[\widetilde\alpha\widetilde e_b\mid\widetilde\beta],
 \qquad \widetilde\beta=\widetilde e_b^{-1}\widetilde\alpha^{-1}
                  \widetilde e_b.
\]
Write $A=\rho_{\mathrm{unit}}(\widetilde\alpha)$,
$T=\rho_{\mathrm{unit}}(\widetilde e_b)$, and
$B=\rho(\widetilde\beta)=T^{-1}A^{-1}T$. Then
\[
 \rho_{\mathrm{unit}\,\#}\Phi_\#(C^{\mathrm{sing}}_{c_j})
 =[A\mid T]+[AT\mid B].
\]
We can choose a $3$-chain such that
\[
\begin{aligned}
 &[A\mid T]+[AT\mid B]
  +\partial\bigl([A\mid T\mid B]-[A\mid A^{-1}\mid T]\bigr)\\
 &\qquad=[T\mid B]-[A^{-1}\mid T]+[A\mid A^{-1}]
 =-H_T([B])+[A\mid A^{-1}].
\end{aligned}
\]
Thus
\[
 \mu([A\mid T]+[AT\mid B])=-\mu(H_T([B]))+\mu([A\mid A^{-1}])=-\mu(H_T([B])).
\]
BBy Lemma~\ref{dec-lem-conjugation-symbol}, this has the
form $\{Q_j^2,R_j\}$. Combining these computations for each term, we conclude
that there exist $R_i\in\Q(Q_1,\ldots,Q_n)^\times$ such that
\[
 \eta_{\mathrm{unit}}=\sum_{i=1}^{n}\{Q_i^2,R_i\}.\qedhere
\]
\end{proof}

% Scan p. 27
\section{Annihilation of \texorpdfstring{$2\eta_{\mathrm{unit}}$}{twice the unit class}}
\label{dec-sec-annihilation}

In this section, we will show that the class $2\eta_{\mathrm{unit}}$
is zero. It then follows that
\[
 2\eta_{\mathrm{taut}}=\sum_{i=1}^{n}8\{Q_i,E_i\}.
\]
For the $K_2$ of rings, we have $K_2(F[x])=K_2(F)$ for a field $F$.
Here $\rho_{\mathrm{unit}}$ is a representation with all its traces in
\[
 \Z[Q_1^{\pm1},\ldots,Q_n^{\pm1}]
   \bigl[(Q_i^2-Q_i^{-2})^{-1}\mid 1\le i\le n\bigr].
\]
Thus the class $\eta_{\mathrm{unit}}$ associated to
$\rho_{\mathrm{unit}}$ should be quite integral. If we can show that the
residues of $\eta_{\mathrm{unit}}$ at places such as $Q_i^{-1}$ and
$(Q_i^2-Q_i^{-2})^{-1}$ are all trivial, then it comes from
\[
 K_2(\Z[Q_1,\ldots,Q_n])\cong K_2(\Z)\cong\Z/2,
\]
which is $2$-torsion. This is the intuition for why
$2\eta_{\mathrm{unit}}=0$. We will develop this strategy in this
section.

\subsection{The vanishing of \texorpdfstring{$\mathrm d\log\eta_{\mathrm{unit}}$}{d log of the unit class}}
\label{dec-subsec-dlog-unit}
We start by introducing the $\mathrm d\log$ map. Consider a field $F$
over $k$. We can define the following map by specifying the image of
each Steinberg symbol:
\[
\begin{aligned}
 \mathrm d\log:K_2(F)&\longrightarrow\Omega^2_{F/k},\\
 \{a,b\}&\longmapsto\frac{\mathrm da}{a}\wedge\frac{\mathrm db}{b}.
\end{aligned}
\]
The right-hand side is the second exterior power of the module of Kähler differentials, the algebraic
version of differential forms, given by
$\Omega^2_{F/k}=\bigwedge^2_F\Omega^1_{F/k}$.

Let $k=\Q$ or $k=\C$. We now describe Goldman's symplectic form at the generic point
of the $\mathrm{SL}_{2}(k)$-character variety. A matrix realization
of the generic character over $k(X(\Sigma))$ is not needed, instead we will use the quaternion algebra as in Section~\ref{sec:brauer-skein}.
For simplicity, write $F=k(X(\Sigma))$ and let
$\rho:\pi_1(\Sigma)\to\mathrm{SL}_2(\overline F)$ be a representation
satisfying $\operatorname{tr}(\rho(\gamma))=t_\gamma\in F$, where
$t_\gamma$ is the trace function for $\gamma$. Then
\[
 A=\operatorname{span}_F\{\rho(\gamma)\mid\gamma\in\pi_1(\Sigma)\}
\]
is an $F$-algebra of dimension four. The restrictions of the matrix
trace and determinant to $A$ give the $F$-valued functions
$\operatorname{Trd}$ and $\operatorname{Nrd}$, respectively.
Define $\mathrm{SL}_1(A)=\{a\in A\mid\operatorname{Nrd}(a)=1\}$.
Then we have a representation, also denoted by
$\rho:\pi_1(\Sigma)\to\mathrm{SL}_1(A)$, sending $\gamma$ to
$\rho(\gamma)\in A$. Define
\[
 V_\rho=\{a\in A\mid\operatorname{Trd}(a)=0\}.
\]
Then $V_\rho$ is a three-dimensional $F$-vector space. We also have
the action of $\pi_1(\Sigma)$ on $V_\rho$ by conjugation, given by
\[
 \gamma\cdot v=\rho(\gamma)v\rho(\gamma)^{-1}.
\]
There is also a natural bilinear form on $A$, denoted by $B_\rho$ and
defined by $B_\rho(v,w)=\operatorname{Trd}(vw)$.

\begin{lemma}\label{dec-lem-tangent}
There is a canonical $F$-linear isomorphism
\[
 \operatorname{Der}_k(F,F)\cong H^1(\pi_1(\Sigma),V_\rho).
\]
\end{lemma}
\begin{proof}
We refer to March\'e~\cite[Proposition~4.1]{dec-Marche} for the
identification.
\end{proof}

% Scan p. 29
We have the following alternating $2$-form on $H^1(\pi_1(\Sigma),V_\rho)$:
\[
 \omega_{\mathrm{SL}_2,\operatorname{Tr}}(u,v)
 =\bigl\langle B_{\rho *}(u\smile v),[\Sigma]\bigr\rangle .
\]
Here $u\smile v\in H^2(\pi_1(\Sigma),V_\rho\otimes_F V_\rho)$,
and $B_{\rho *}$ is the map
\[
 H^2(\pi_1(\Sigma),V_\rho\otimes_F V_\rho)
 \longrightarrow H^2(\pi_1(\Sigma),F)
\]
induced by $B_\rho$. We use $\langle\ ,\ \rangle$ to denote the pairing
between $H^2(\pi_1(\Sigma),F)$ and $H_2(\pi_1(\Sigma),F)$, with
$[\Sigma]$ the fundamental class. Using the identification
\[
 \Omega^2_{F/k}\cong\operatorname{Alt}^2_F(\operatorname{Der}_k(F,F),F),
\]
this gives a form
$\omega_{\mathrm{SL}_2,\operatorname{Tr}}\in\Omega^2_{F/k}$.

Over $\C$ this is the generic value of the Goldman form
\cite{intro-Goldman84}. Indeed, using a local matrix realization of
the irreducible character, the tangent cocycles below give the
usual cup pairing at every point. A change of frame changes their
classes only by the induced identification of adjoint modules.
From now on take $k=\Q$, and use $F,K,L$ for the version
of the two fields of Section~\ref{sec:brauer-skein} over $\mathrm{Q}$. Write
\[
 K=\operatorname{Frac}\mathcal A^0_{-1}(\Gamma)
   =\operatorname{Frac}\bigl(\Q[Q^{\vec p}E^{\vec k}
                                    \mid\vec p\in L,\ \vec k\in\Lambda]\bigr).
\]
We have the field inclusion $\sigma_{-1}:F\longrightarrow K$ induced by
$\sigma_{-1}:S_{-1}(\Sigma)\to\mathcal A^0_{-1}(\Gamma)$.
Since the tautological representation has a matrix representative
$\rho_{\mathrm{taut}}$, the $2$-form obtained by pullback along
$\operatorname{Spec}\sigma_{-1}:\operatorname{Spec}K\to\operatorname{Spec}F$
can be written as
\[
 (\operatorname{Spec}\sigma_{-1})^*
 \omega_{\mathrm{SL}_2,\operatorname{Tr}}(u,v)
 =\bigl\langle B_{\rho_{\mathrm{taut}}*}(u\smile v),[\Sigma]\bigr\rangle .
\]
By the calculation of Pappas~\cite[Proposition~2.3.1, (2.4.1) and
Remark~2.4.2]{dec-Pappas}, the right-hand side equals
$\mathrm d\log\eta_{\mathrm{taut}}$ evaluated on $(u,v)$.
Thus, to obtain an explicit expression for $\mathrm d\log\eta_{\mathrm{taut}}$,
we only need to compute
$(\operatorname{Spec}\sigma_{-1})^*\omega_{\mathrm{SL}_2,\operatorname{Tr}}(u,v)$.

% Scan p. 30
The map $\sigma_{-1}$ is the specialization at $A=-1$ of the map
\[
 \sigma_A:S_A(\Sigma)\longrightarrow\mathcal A^0(\Gamma).
\]
The algebra $S_A(\Sigma)$ is a deformation quantization of $X(\Sigma)$
with respect to the form
\[
 \omega_{\mathrm{skein}}=\tfrac12\omega_{\mathrm{SL}_2,\operatorname{Tr}}.
\]
We refer to
\cite[Theorem~1 and (3.11)]{dec-BFK} and
\cite[Proposition~5.7, proof, Step~1]{dec-FKBL25} for the skein
quantization. This means that the Poisson bracket induced by this
$2$-form is given by
\[
 \{f,g\}_{\omega_{\mathrm{skein}}}
 =\left.\frac{[\widetilde f,\widetilde g]}{A^2-1}\right|_{A=-1},
\]
where $[\widetilde f,\widetilde g]=\widetilde f\widetilde g-
\widetilde g\widetilde f$ and $\widetilde f,\widetilde g$ are two
elements that specialize to $f,g$ at $A=-1$. The right-hand side is
independent of the choice of lifts $\widetilde f,\widetilde g$.
Since $\sigma_A$ is an algebra homomorphism, we have
\[
 \{\sigma_{-1}(f),\sigma_{-1}(g)\}_{(\operatorname{Spec}\sigma_{-1})^*
                                  \omega_{\mathrm{skein}}}
 =\left.\frac{[\sigma_A(\widetilde f),\sigma_A(\widetilde g)]}{A^2-1}
   \right|_{A=-1}.
\]
On $\mathcal A^0(\Gamma)$ we also have
\[
 \{f,g\}_{\omega_{\mathrm{torus}}}
 =\left.\frac{[\widetilde f,\widetilde g]}{A^2-1}\right|_{A=-1},
 \qquad f,g\in\mathcal A^0_{-1}(\Gamma),
\]
with
\[
 \omega_{\mathrm{torus}}
 =\tfrac12\sum_{i=1}^{n}\mathrm d\log(Q_i^2)\wedge\mathrm d\log(E_i^2).
\]
Thus the Poisson bracket given by
$(\operatorname{Spec}\sigma_{-1})^*\omega_{\mathrm{skein}}$ agrees with
the bracket given by $\omega_{\mathrm{torus}}$ on all elements of
$\sigma_{-1}(F)\subset K$, which is a subfield of finite index in $K$.

% December manuscript, p. 31
Thus we can choose a transcendence basis of $K/\Q$ in $\sigma_{-1}(F)$.
Denote it by $\sigma_{-1}(f_1),\allowbreak\ldots,\allowbreak\sigma_{-1}(f_d)$, where $d=6g-6$
is the transcendence degree of $F$ and $K$ over $\Q$. Then
$\Omega^1_{K/\Q}$ is spanned over $K$ by the differentials
$d(\sigma_{-1}(f_i))$. A symplectic $2$-form is determined by its
corresponding Poisson bivector.

\smallskip\noindent\textbf{Definition.}
Let $F/k$ be a finitely generated field extension of characteristic zero,
and let $\omega\in\Omega^2_{F/k}$ be a closed, nondegenerate two-form.
Contraction with $\omega$ defines an $F$-linear isomorphism
\[
  \omega^\flat:\operatorname{Der}_k(F,F)\longrightarrow\Omega^1_{F/k},
  \qquad v\longmapsto\omega(v,-).
\]
For each $\alpha\in\Omega^1_{F/k}$, let $X_\alpha$ be the unique derivation
satisfying $\omega(X_\alpha,-)=-\alpha$. The Poisson bivector associated
with $\omega$ is the alternating $F$-bilinear form on $\Omega^1_{F/k}$
defined by
\[
  \pi_\omega(\alpha,\beta)=\beta(X_\alpha)=\omega(X_\alpha,X_\beta).
\]
By definition, $\pi_\omega(df,dg)=\{f,g\}_\omega$.
The preceding argument shows that
$\pi_{(\operatorname{Spec}\sigma_{-1})^*\omega_{\mathrm{skein}}}$
and $\pi_{\omega_{\mathrm{torus}}}$ agree on all pairs of basis elements
$d(\sigma_{-1}(f_i))$. The $K$-bilinearity of the Poisson bivectors
then gives
\[
  \pi_{(\operatorname{Spec}\sigma_{-1})^*\omega_{\mathrm{skein}}}
       =\pi_{\omega_{\mathrm{torus}}}.
\]
The nondegeneracy of the two forms implies that
\[
  (\operatorname{Spec}\sigma_{-1})^*\omega_{\mathrm{skein}}=\omega_{\mathrm{torus}}.
\]

% December manuscript, p. 32
Combining $d\log\eta_{\mathrm{taut}}
=(\operatorname{Spec}\sigma_{-1})^*\omega_{\mathrm{SL}_2,\operatorname{Tr}}$,
$\omega_{\mathrm{SL}_2,\operatorname{Tr}}=2\omega_{\mathrm{skein}}$,
and $(\operatorname{Spec}\sigma_{-1})^*\omega_{\mathrm{skein}}=\omega_{\mathrm{torus}}$,
we conclude that in $\Omega^2_{K/\Q}$ we have
\[
 d\log\eta_{\mathrm{taut}}=2\omega_{\mathrm{torus}}
      =\sum_{i=1}^{n}d\log(Q_i^2)\wedge d\log(E_i^2).
\]
Recalling the calculation in Corollary~\ref{dec-cor-twist-difference}, we have
\[
 d\log\eta_{\mathrm{taut}}=d\log\eta_{\mathrm{unit}}
      +\sum_{i=1}^{n}d\log(Q_i^2)\wedge d\log(E_i^2)
\]
in $\Omega^2_{L/\Q}$, where $L=\Q(Q_1,\ldots,Q_n,E_1,\ldots,E_n)$
is a finite extension of $K$. Thus $d\log\eta_{\mathrm{unit}}=0$ in
$\Omega^2_{L/\Q}$. Here $\eta_{\mathrm{unit}}$ is defined over
$K_2(\Q(Q^{\vec\ell}\mid\vec\ell\in L))$,
where the index $\vec\ell\in L$ ranges over the exponent lattice of
the first section.
Thus $d\log\eta_{\mathrm{unit}}$ is well defined in
\[
 \Omega^2_{\Q(Q^{\vec\ell}\mid\vec\ell\in L)/\Q}
 \lhook\joinrel\longrightarrow
 \Omega^2_{\Q(Q_1,\ldots,Q_n)/\Q}
 \lhook\joinrel\longrightarrow
 \Omega^2_{L/\Q}.
\]
All these maps are injective by the standard properties of Kähler
differentials in characteristic zero
\cite[\href{https://stacks.math.columbia.edu/tag/031U}{Algebra, \S10.158}]{Stacks},
since the differentials
$dQ_i$ are part of the basis $dQ_i,dE_j$ over $L$.
The calculation $d\log\eta_{\mathrm{unit}}=0$ in $\Omega^2_{L/\Q}$ then
implies
\begin{equation}\label{dec-dlog-zero}
 d\log\eta_{\mathrm{unit}}=0\qquad\text{in }\Omega^2_{\Q(Q_1,\ldots,Q_n)/\Q}.
\end{equation}

\subsection{The Bass--Tate exact sequence and induction}
In this part, we use the Bass--Tate exact sequence to reduce the number of
variables $Q_i$. Let $F$ be a field and let $T$ be an indeterminate.
The Bass--Tate exact sequence for $K_2(F(T))$
\cite[\S2]{BassTate} (see also \cite[III, Application~6.5.2]{Weibel}) gives
% December manuscript, p. 33
\begin{equation}\label{dec-bass-tate}
 0\longrightarrow K_2(F)\longrightarrow K_2(F(T))
 \xrightarrow{\bigoplus_P\partial_P}
 \bigoplus_{\substack{P\in F[T]\\P\ \text{monic irreducible}}}
     \kappa(P)^\times\longrightarrow 1.
\end{equation}
Here $\kappa(P)=F[T]/(P)$ is the residue field, and the residue map is given
by
\begin{equation}\label{dec-tame-symbol}
 \partial_P\{f,g\}
 =(-1)^{v(f)v(g)}\overline{\frac{f^{v(g)}}{g^{v(f)}}},
\end{equation}
where $v$ is the valuation determined by $(P)$. Thus, to show that a class
in $K_2(F(T))$ comes from $K_2(F)$, we only need to show that all its
residues equal $1$ in $\kappa(P)^\times$.

In our case the class is $\eta_{\mathrm{unit}}\in K_2(\Q(Q_1,\ldots,Q_n))$.
We take $F=\Q(Q_j\mid j\ne i)$ and $T=Q_i$.

\begin{lemma}\label{dec-residues}
For $F=\Q(Q_j\mid j\ne i)$, $T=Q_i$ and every irreducible polynomial $P\in F[T]$, the residue satisfies
\[
 \partial_P\eta_{\mathrm{unit}}=
 \begin{cases}
 1 & P\ne T^2+1,\\
 1\text{ or }-1 & P=T^2+1.
 \end{cases}
\]
In particular $\partial_P(2\eta_{\mathrm{unit}})=1$ for every monic
irreducible $P$.
\end{lemma}

\begin{proof}
By definition, $\eta_{\mathrm{unit}}$ is induced by the representation
$\rho_{\mathrm{unit}}$. For this representation the traces always take
values in
\[
 \Z[Q_j^{\pm1},(Q_j^4-1)^{-1}\mid 1\le j\le n]
\]
by the integral trace formula~\eqref{dec-integral-traces}.
For $P\ne T,T\pm1,T^2+1$, denote by $\mathcal O_P=F[T]_{(P)}$ the
localization at $(P)$. It is a local ring with maximal ideal
$\mathfrak m_P=P\mathcal O_P$ and fraction field $F(T)$. The elements
$T,T\pm1,T^2+1$ are coprime to $P$. Thus their inverses belong to
$\mathcal O_P^\times$. For $j\ne i$, the elements $Q_j,Q_j\pm1,Q_j^2+1$
already belong to $F^\times$, hence also to $\mathcal O_P^\times$.
It follows that the traces of $\rho_{\mathrm{unit}}$ belong to $\mathcal O_P$.
% December manuscript, p. 34
By Bass--Serre theory~\cite[I, \S6.5, Corollary~2, and II, \S1]{SerreTrees},
if all the traces of a representation of a finitely generated group in
$\mathrm{SL}_2(\operatorname{Frac}\mathcal O_P)$ belong to $\mathcal O_P$,
then the representation is conjugate to a representation into
$\mathrm{SL}_2(\mathcal O_P)$. This implies that $\eta_{\mathrm{taut}}$
comes from $K_2(\mathcal O_P)$, which means it is the image of $[\Sigma]$ under
% The text on p. 34 reads eta_taut, while its map and conclusion read eta_unit.
\[
 H_2(\pi_1\Sigma,\Z)\xrightarrow{(\rho_{\mathrm{unit}})_*}
 H_2(\mathrm{SL}_2(\mathcal O_P),\Z)
 \longrightarrow K_2(\mathcal O_P)\longrightarrow K_2(F(T)).
\]
For $K_2(\mathcal O_P)$ we have the exact sequence
\cite[V, Corollary~6.6.2]{Weibel}
\begin{equation}\label{dec-dvr-sequence}
 0\longrightarrow K_2(\mathcal O_P)
 \longrightarrow K_2(\operatorname{Frac}\mathcal O_P)
 \xrightarrow{\partial_P}\kappa(P)^\times\longrightarrow 1.
\end{equation}
Thus $\partial_P\eta_{\mathrm{unit}}=1$.

If $P=T+1$ or $T-1$, we know from Lemma~\ref{dec-lem-sum-symbols} that
\[
 \eta_{\mathrm{unit}}=\sum_{l=1}^n\{Q_l^2,R_l\}
 \qquad\text{for some }R_l\in F(T)^\times.
\]
Here $T=Q_i$, so $\overline{Q_i^2}=1$ in the residue field $\kappa(P)$,
and hence $v(Q_i^2)=0$.
For $j\ne i$, $Q_j^2$ belongs to $F^\times$, so we also have $v(Q_j^2)=0$.
% In the margin at p. 34, next to the correct reduction Q_i^2=1,
% the handwritten valuation of Q_i^2 appears as a circled 1.
% Author check: Q_i is a unit at P=T+1 and T-1, so its valuation is zero.
By the definition~\eqref{dec-tame-symbol}, we conclude that
\[
 \partial_P\eta_{\mathrm{unit}}=\prod_{l=1}^n
    (\overline{Q_l^2})^{v(R_l)}.
\]
To conclude that $\partial_P\eta_{\mathrm{unit}}=1$, we use the
compatibility between $\partial_P$ and the residue along $P$ for
Kähler differentials, with the convention
$\operatorname{res}_P(\alpha\wedge d\log P)=\bar\alpha$ for regular
$\alpha$ (cf.~\cite[\href{https://stacks.math.columbia.edu/tag/0FMW}
{de Rham Cohomology, Lemma~50.15.2}]{Stacks}, with the wedge factors
in the opposite order).
% December manuscript, p. 35
\[
\begin{tikzcd}[column sep=large]
 K_2(F(T)) \arrow[r,"d\log"] \arrow[d,"\partial_P"'] &
 \Omega^2_{F(T)/\Q}\arrow[d,"\operatorname{res}_P"]\\
 \kappa(P)^\times \arrow[r,"d\log"'] & \Omega^1_{\kappa(P)/\Q}.
\end{tikzcd}
\]
% The right arrow is used only on the logarithmic forms in the image of dlog.
% The order is res(alpha wedge dlog P)=bar(alpha) for this tame-symbol convention.
When $P=T\pm1$ we have $\kappa(P)=F$. By~\eqref{dec-dlog-zero},
\[
 d\log(\partial_P\eta_{\mathrm{unit}})
   =\operatorname{res}_P(d\log\eta_{\mathrm{unit}})=0.
\]
Using the product expression for $\partial_P\eta_{\mathrm{unit}}$, we have
\[
 0=d\log(\partial_P\eta_{\mathrm{unit}})
     =\sum_{l\ne i}2v(R_l)\frac{dQ_l}{Q_l}.
\]
Since the $dQ_l$ for $l\ne i$ form a basis of $\Omega^1_{\kappa(P)/\Q}$,
this implies $v(R_l)=0$ for $l\ne i$. Thus
$\partial_P\eta_{\mathrm{unit}}=(\overline{Q_i^2})^{v(R_i)}=1$.
For $P=T^2+1$, the argument is similar. We get
\[
 \partial_P\eta_{\mathrm{unit}}=\prod_{l=1}^n(\overline{Q_l^2})^{v(R_l)}.
\]
Here $\overline{Q_i^2}=-1$ in $\kappa(P)$. Using
$d\log(\partial_P\eta_{\mathrm{unit}})=0$, we have $v(R_l)=0$ for every
$l\ne i$. Thus
\[
 \partial_P\eta_{\mathrm{unit}}=(\overline{Q_i^2})^{v(R_i)}
                              =(-1)^{v(R_i)}.
\]

For $P=T$, we still have $d\log(\partial_P\eta_{\mathrm{unit}})=0$.
In this case the map is
$d\log:F^\times\longrightarrow\Omega^1_{F/\Q}$ with
$F=\Q(Q_l\mid l\ne i)$. For this particular field of characteristic zero, $d\log f=0$ implies all the partial derivatives of $f$ vanish, thus
$f\in\Q^\times$. Thus $\partial_P\eta_{\mathrm{unit}}\in\Q^\times$.
% December manuscript, p. 36
To conclude that $\partial_P\eta_{\mathrm{unit}}$ is $\pm1$ in this case,
we consider the following ring. For a prime number $\ell$, denote by
\[
 A_\ell=\Z[Q_1,\ldots,Q_n]_{(Q_i,\ell)}
\]
the localization at the prime $(Q_i,\ell)$. Its dimension is two by
the chain $(0)\subsetneq(Q_i)\subsetneq(Q_i,\ell)$ and Krull's height
theorem. Its maximal ideal has two generators, so it is regular.
Applying \cite[Tag~0EAX]{Stacks} to each Steinberg symbol and taking the sum,
we have the following identity
\begin{equation}\label{dec-reciprocity}
 \sum_{\substack{\mathfrak q\ \mathrm{prime}\\\operatorname{ht}(\mathfrak q)=1}}
 \operatorname{ord}_{A_\ell/\mathfrak q}
      (\partial_{\mathfrak q}\eta_{\mathrm{unit}})=0.
\end{equation}
For each height-one prime $\mathfrak q$ of $A_\ell$, the localization
$(A_\ell)_{\mathfrak q}$ is a discrete valuation ring, since $A_\ell$
is regular. Its residue field is
$\kappa(\mathfrak q)=\operatorname{Frac}(A_\ell/\mathfrak q)$.
Thus the tame symbol $\partial_{\mathfrak q}$ takes values in
$\kappa(\mathfrak q)^\times$.

To define the order appearing in~\eqref{dec-reciprocity}, put
$B=A_\ell/\mathfrak q$. This is a one-dimensional Noetherian local
domain, possibly singular. For $r\in\kappa(\mathfrak q)^\times$,
write $r=a/b$ with $a,b\in B\setminus\{0\}$ and set
\[
  \operatorname{ord}_{A_\ell/\mathfrak q}(r)
  = \operatorname{length}_B(B/aB)
    - \operatorname{length}_B(B/bB).
\]
We refer to \cite[Tag~02MD]{Stacks} for further details. Both lengths are finite and the length is additive under multiplication. Hence the
displayed formula is independent of the expression $r=a/b$ and defines
a homomorphism $\kappa(\mathfrak q)^\times\to\Z$.
In particular, $\operatorname{ord}_{A_\ell/\mathfrak q}(1)=0$.
% Author check, p. 36: this assertion is written for every q in the scan.
% For general q the cited lemma uses the order defined by lengths in a
% one-dimensional local domain; the quotient for q=(Q_i) is indeed a DVR.

For $\mathfrak q\ne(Q_i)$, $Q_i$ is invertible in $(A_\ell)_{\mathfrak q}$.
The elements $Q_i\pm1,Q_i^2+1$ are already invertible in $A_\ell$,
as are $Q_j,Q_j\pm1,Q_j^2+1$ for $j\ne i$. We conclude that the traces
of $\rho_{\mathrm{unit}}$ always lie in $(A_\ell)_{\mathfrak q}$.
Since the localization of a regular local domain at a height one prime is a discrete valuation ring, using the same tree argument and~\eqref{dec-dvr-sequence} for this local
ring gives $\partial_{\mathfrak q}\eta_{\mathrm{unit}}=1$ for every
$\mathfrak q\ne(Q_i)$. Thus~\eqref{dec-reciprocity} gives
\[
 \operatorname{ord}_{A_\ell/(Q_i)}
    (\partial_{(Q_i)}\eta_{\mathrm{unit}})=0.
\]

For the case $\mathfrak q=(Q_i)$, by compatibility, we have
% December manuscript, p. 37
\[
\begin{tikzcd}[column sep=huge]
 K_2(\operatorname{Frac}A_\ell)\arrow[r,"\partial_{\mathfrak q}"]
 \arrow[d,equal] & \operatorname{Frac}(A_\ell/\mathfrak q)^\times\arrow[d,equal]\\
 K_2(F(T))\arrow[r,"\partial_P"'] & \kappa(P)^\times
\end{tikzcd}
\]
with $P=T=Q_i$ and $\mathfrak q=(Q_i)$.
Indeed, successive localization gives
\[\begingroup
 (A_\ell)_{\mathfrak q}
   =\Z[Q_1,\ldots,Q_n]_{(Q_i)}=F[T]_{(T)}
\endgroup\]
inside $F(T)$. Thus the two tame symbols are defined by the same
valuation, and have the same residue field $\operatorname{Frac}(A_\ell/\mathfrak q)=
\Q(Q_j\mid j\ne i)=\kappa(P)$. Thus $\partial_{\mathfrak q}\eta_{\mathrm{unit}}
\in\Q^\times$ as well. 
%TAG
Denote
\[
  B=A_\ell/(Q_i)=\Z[Q_j\mid j\ne i]_{(\ell)}.
\]
This is a discrete valuation ring with uniformizer $\ell$. Each quotient
$\ell^kB/\ell^{k+1}B$ is isomorphic to $B/\ell B$, so
$\operatorname{length}_B(B/\ell^mB)=m$ for every $m\geq 0$.
It follows that $\operatorname{ord}_B(\ell)=1$. Since every integer
prime to $\ell$ is a unit in $B$, we obtain
\[
  \operatorname{ord}_B(r)=v_\ell(r)
  \qquad\text{for every }r\in\Q^\times.
\]
%TAG
Here the $v_\ell(r)$ is the $\ell-adic$ valuation of $r$. Thus
$\operatorname{ord}_{A_\ell/(Q_i)}(\partial_{(Q_i)}
\eta_{\mathrm{unit}})=0$ implies that the prime $\ell$ does not occur
as a factor of $\partial_{(Q_i)}\eta_{\mathrm{unit}}\in\Q^\times$.
Since this argument works for every $\ell$, we have
$\partial_{(Q_i)}\eta_{\mathrm{unit}}=\pm1$.

Using the expression $\eta_{\mathrm{unit}}=\sum_{j=1}^n\{Q_j^2,R_j\}$,
we know that in $K_2(F(T))$, $\eta_{\mathrm{unit}}$ is the square of
$\sum_{j=1}^n\{Q_j,R_j\}$ in multiplicative notation. Since $-1$ is
not the square of any element of $\Q(Q_j\mid j\ne i)$, it follows that
$\partial_{\mathfrak q}\eta_{\mathrm{unit}}=1$. We conclude that
$\partial_P\eta_{\mathrm{unit}}=1$ in this case as well.
\end{proof}

For $1\ge i\ge n$, denote $r_i=\partial_{Q_i^2+1}\eta_{\mathrm{unit}}\in\{\pm1\}$. Then the class
% Author check, p. 37: the scan defines r_i at Q_i. The correction term
% on the next line has its residue at Q_i^2+1. Both readings are retained.
\[
 \eta_0=\eta_{\mathrm{unit}}-\sum_{j=1}^n\{r_j,Q_j^2+1\}
\]
satisfies $\partial_P\eta_0=1$ for every irreducible polynomial $P\in F[T]$.
Since\[
 \partial_P\{r_i,Q_i^2+1\}=
  \begin{cases}
   1 & P\ne Q_i^2+1,\\
   r_i & P=Q_i^2+1,
  \end{cases}
\]
the residues of these $\{r_j,Q_j^2+1\}$ cancel out the residues of $\eta_{\mathrm{unit}}$ at $P=Q_j^2+1$, $1\ge j\ge n$.
% The first line reads 0 in the scan. The restatement on p. 38 reads 1.
Thus for the class $\eta_0$, for every $1\le i\le n$ and
% December manuscript, p. 38
every irreducible polynomial $P\in F[T]$, where $F=\Q(Q_j\mid j\ne i)$
and $T=Q_i$, we have
\begin{equation}\label{dec-eta0-all-residues}
 \partial_P\eta_0=1.
\end{equation}

\begin{proposition}\label{dec-rational}
The class $\eta_0$ belongs to
$K_2(\Q)\subseteq K_2(\Q(Q_1,\ldots,Q_n))$.
\end{proposition}
\begin{proof}
Put $F_m=\Q(Q_1,\ldots,Q_m)$. Suppose we have already shown that
$\eta_0\in K_2(F_m)$ for some $1\le m\le n$.
The Bass--Tate exact sequence gives
\[
 0\longrightarrow K_2(F_{m-1})\longrightarrow K_2(F_m)
 \xrightarrow{\bigoplus_P\partial_P}
 \bigoplus_{\substack{P\in F_{m-1}[Q_m]\\P\ \text{monic irreducible}}}
 \kappa(P)^\times\longrightarrow 1.
\]
Thus we only need to show that $\partial_P\eta_0=1$ for every irreducible
$P\in F_{m-1}[Q_m]$. This follows from the following commutative diagram.
Fix such a $P$, and let $F=\Q(Q_j\mid j\ne m)$ and $T=Q_m$. Denote by
$P_0$ the same polynomial in $F[Q_m]$. Then
\[
\begin{tikzcd}[column sep=large]
 K_2(F_m)\arrow[r,"\partial_P"]\arrow[d] &
 \kappa(P)^\times\arrow[d,hook]\\
 K_2(F(T))\arrow[r,"\partial_{P_0}"'] & \kappa(P_0)^\times.
\end{tikzcd}
\]
Here $P_0$ remains irreducible by Gauss's lemma, and $\kappa(P_0)$ is a purely transcendental extension of $\kappa(P)$,
so $\kappa(P)^\times\hookrightarrow\kappa(P_0)^\times=\kappa(P)(Q_{m+1},\ldots,Q_n)^\times$.
By~\eqref{dec-eta0-all-residues}, $\partial_{P_0}\eta_0=1$.
Thus $\partial_P\eta_0=1$ for every irreducible $P$. By exactness,
$\eta_0\in K_2(F_{m-1})$. Iterating this argument, we conclude that
$\eta_0\in K_2(F_0)=K_2(\Q)$.
\end{proof}

% December manuscript, p. 39
Furthermore, we can prove the following proposition.
\begin{proposition}\label{dec-integral}
The class $\eta_0$ belongs to $K_2(\Z)\subseteq K_2(\Q(Q_1,\ldots,Q_n))$.
\end{proposition}
\begin{proof}
The main tool in the proof is the exact sequence
\cite[III, Application~6.5.1]{Weibel}
\[
 0\longrightarrow K_2(\Z)\longrightarrow K_2(\Q)
 \xrightarrow{\bigoplus_\ell\partial_\ell}
 \bigoplus_{\ell\ \mathrm{prime}}\mathbb F_\ell^\times\longrightarrow 1 .
\]
To show that $\eta_0\in K_2(\Z)$, we only need to show that
$\partial_\ell\eta_0=1$ for every prime $\ell$.
In the bottom row below, $\partial_\ell$ denotes the tame symbol for
the discrete valuation ring $\Z[Q_1,\ldots,Q_n]_{(\ell)}$.
Its valuation restricts to $v_\ell$ on $\Q$, with the same uniformizer
$\ell$, so we have the commutative diagram
\[
\begin{tikzcd}[column sep=large]
 K_2(\Q)\arrow[r,"\partial_\ell"]\arrow[d] &
 \mathbb F_\ell^\times\arrow[d,hook]\\
 K_2(\Q(Q_1,\ldots,Q_n))\arrow[r,"\partial_\ell"'] &
 \mathbb F_\ell(Q_1,\ldots,Q_n)^\times,
\end{tikzcd}
\]
Since the right vertical map is injective, it suffices to show that $\partial_\ell\eta_0=1$ for every prime number
$\ell$ in the bottom row. Both $r_i$ and $Q_i^2+1$ are units
at $(\ell)$, including the case $\ell=2$, so
$\partial_\ell\{r_i,Q_i^2+1\}=1$.
Thus it remains to show that $\partial_\ell\eta_{\mathrm{unit}}=1$.
For every $i$, the elements $Q_i,Q_i\pm1,Q_i^2+1$ are invertible in the
local ring $\mathcal O_\ell=\Z[Q_1,\ldots,Q_n]_{(\ell)}$, so the traces
of $\rho_{\mathrm{unit}}$ always lie in this discrete valuation ring.
The representation is therefore conjugate to a representation into
$\mathrm{SL}_2(\mathcal O_\ell)$ by the Bass--Serre argument
\cite[I, \S6.5, and II, \S1]{SerreTrees}. We then conclude that
$\partial_\ell\eta_{\mathrm{unit}}=1$ from the exact sequence
\[
 0\longrightarrow K_2(\mathcal O_\ell)
 \longrightarrow K_2(\operatorname{Frac}\mathcal O_\ell)
 \xrightarrow{\partial_\ell}\mathbb F_\ell(Q_1,\ldots,Q_n)^\times
 \longrightarrow 1 .
\]
This gives $\partial_\ell\eta_0=1$ for every prime $\ell$.
Thus $\eta_0\in K_2(\Z)$.
\end{proof}

Since $K_2(\Z)\cong\Z/2\Z$ \cite[III, Example~5.2.2]{Weibel}, we have
$2\eta_0=0$. All the terms $\{r_i,Q_i^2+1\}$ are $2$-torsion. We have
proved the following theorem.
% December manuscript, p. 40
\begin{theorem}\label{dec-unit-two-torsion}
The class $\eta_{\mathrm{unit}}$ satisfies $2\eta_{\mathrm{unit}}=0$ in
$K_2(\Q(Q_1,\ldots,Q_n))$.
\end{theorem}

\begin{corollary}\label{dec-taut-twice}
The class $\eta_{\mathrm{taut}}$ satisfies
\[
 2\eta_{\mathrm{taut}}=8\sum_{i=1}^n\{Q_i,E_i\}
 \qquad\text{in }K_2\bigl(\Q(Q_i,E_j\mid 1\le i,j\le n)\bigr).
\]
\end{corollary}
\begin{proof}
By Corollary~\ref{dec-cor-twist-difference}, we have
\[
 \eta_{\mathrm{taut}}=\eta_{\mathrm{unit}}+\sum_{i=1}^n4\{Q_i,E_i\}.
\]
The corollary follows from $2\eta_{\mathrm{unit}}=0$.
\end{proof}

% Embedded bibliography. The first seven entries keep their original numbers.
% The references for the December manuscript follow them.
%\clearpage

\end{document}